\documentclass[reqno,11pt]{amsart}
\usepackage{amsmath,amssymb,latexsym,soul,cite,mathrsfs}
\usepackage{xcolor,enumitem,graphicx}
\usepackage[colorlinks=true,urlcolor=blue,
citecolor=red,linkcolor=blue,linktocpage,pdfpagelabels,
bookmarksnumbered,bookmarksopen]{hyperref}
\usepackage[english]{babel}
\usepackage[margin=1.3in,headheight=14pt]{geometry}
\usepackage[T1]{fontenc}
\usepackage{lmodern,microtype}
\usepackage{amsthm,mathtools}
\usepackage{tikz}
\usetikzlibrary{decorations.markings}
\usepackage{booktabs}

\numberwithin{equation}{section}

\makeatletter
\def\l@subsection{\@tocline{2}{0pt}{2.5pc}{5pc}{}}
\makeatother

\theoremstyle{plain}
\newtheorem{maintheorem}{Theorem}

\theoremstyle{remark}

\theoremstyle{plain}
\newtheorem{theoremletter}{Theorem}

\theoremstyle{plain}
\newtheorem{theorem}{Theorem}[section]
\newtheorem{proposition}[theorem]{Proposition}
\newtheorem{lemma}[theorem]{Lemma}
\newtheorem{corollary}[theorem]{Corollary}

\theoremstyle{definition}

\theoremstyle{remark}
\newtheorem{remark}[theorem]{Remark}

\newcommand{\R}{\mathbb R}

\newcommand{\N}{\mathbb N}

\newcommand{\ud}{\mathrm{d}}

\newif\ifshownotes \shownotestrue
\ifshownotes
  \newcommand{\JHA}[1]{{\color{blue}\textsf{[JHA: #1]}}}
  \newcommand{\ADT}[1]{{\color{teal}\textsf{[ADT: #1]}}}
  \newcommand{\JR}[1]{{\color{purple}\textsf{[JR: #1]}}}
  \newcommand{\JW}[1]{{\color{red!70!black}\textsf{[JW: #1]}}}
  \newcommand{\HY}[1]{{\color{orange!80!black}\textsf{[HY: #1]}}}
\else
  \newcommand{\JHA}[1]{}
  \newcommand{\ADT}[1]{}
  \newcommand{\JR}[1]{}
  \newcommand{\JW}[1]{}
  \newcommand{\HY}[1]{}
\fi

\newcommand{\Z}{\mathbb Z}
\newcommand{\e}{\mathrm e}
\newcommand{\ii}{\mathrm i}
\newcommand{\cE}{\mathcal E}

\newcommand{\ind}{\mathbf 1}
\newcommand{\sgn}{\operatorname{sgn}}

\newcommand{\sech}{\operatorname{sech}}

\setlist{leftmargin=*,topsep=4pt,itemsep=2pt}
\allowdisplaybreaks[2]
\renewcommand{\paragraph}[1]{\smallskip\noindent{\bf #1}\ }

\hypersetup{
  pdftitle={Classification of Delaunay-type singular solutions to higher-order fractional Yamabe equations},
  pdfauthor={Andrade, DelaTorre, K\"onig, Ratzkin, Wei, Yang}
}

\begin{document}

\title[Delaunay-type singular solutions to fractional Yamabe equations]{Classification of Delaunay-type singular solutions to higher-order fractional Yamabe equations}

\author[J.H.\ Andrade]{Jo\~ao Henrique Andrade}
\address{Jo\~ao Henrique Andrade: Institute of Mathematics and Statistics, University of S\~ao Paulo, S\~ao Paulo, Brazil}
\email{andradejh@ime.usp.br}

\author[A.\ DelaTorre]{Azahara DelaTorre}
\address{Azahara DelaTorre: Dipartimento di Matematica Guido Castelnuovo, Sapienza Universit\`a di Roma, Piazzale Aldo Moro 5, 00185 Roma, Italy}
\email{azahara.delatorrepedraza@uniroma1.it}

\author[T. K\"onig]{Tobias K\"onig}
\address{Tobias K\"onig: Institut f\"ur Mathematik, Goethe-Universit\"at Frankfurt,
60325 Frankfurt am Main, Germany}
\email{koenig@mathematik.uni-frankfurt.de}

\author[J.\ Ratzkin]{Jesse Ratzkin}
\address{Jesse Ratzkin: Department of Mathematics, Universit\"at W\"urzburg, 97070 W\"urzburg, Germany}
\email{jesse.ratzkin@uni-wuerzburg.de}

\author[J.\ Wei]{Juncheng Wei}
\address{Juncheng Wei: Department of Mathematics, Chinese University of Hong Kong, Shatin, N.T., Hong Kong}
\email{wei@math.cuhk.edu.hk}

\author[H.\ Yang]{Hui Yang}
\address{Hui Yang: School of Mathematical Sciences, Shanghai Jiao Tong University, Shanghai 200240, China}
\email{hui-yang@sjtu.edu.cn}

\subjclass[2020]{35R11, 35J30, 35B40, 45G05, 53C21, 34C25}
\keywords{Fractional Yamabe equation, critical Riesz equation, isolated singularities, Delaunay solutions, singular solutions, classification}

\date{}

\begin{abstract}
We classify all positive solutions of the critical fractional Yamabe equation
on the punctured Euclidean space
with a nonremovable singularity at the origin, in every dimension and for every order below half the dimension. Every such solution is either homogeneous or
of Delaunay type, with a nonconstant periodic profile in the
logarithmic radius. Up to translation, these periodic profiles
are uniquely parametrized by their normalized minimum.
At noninteger orders there is no
finite factorization into second-order differential operators.
For orders at least one, we first construct the entire family of
symmetric single-peaked periodic profiles by a comparison of
convolution kernels on a half-period. To establish the
classification at noninteger orders above one, we develop two rigidity arguments. The first combines exponential weights with a conserved alternating form to obtain local uniqueness up to translation at fixed energy. The second uses first contact with a periodic phase curve and a lattice interpolation argument based on the extrema of the periodic profile. The second argument also excludes nonperiodic solutions that approach a periodic orbit along a sequence of translations.
\end{abstract}

\maketitle
\enlargethispage{3\baselineskip}
\begin{center}
\footnotesize\linespread{1}\selectfont
\tableofcontents
\end{center}
\newpage

\section{Introduction}\label{sec:intro}

For an integer $m\geqslant1$ and $n>2m$, the flat polyharmonic Yamabe
equation is
\begin{equation}\label{eq:polyharmonic-background}\tag{$\mathcal Y_{m,n}$}
 (-\Delta)^m U=U^{\frac{n+2m}{n-2m}} .
\end{equation}
For $m=1$ this is the prescribed constant scalar-curvature equation. For $m=2$ it is
associated with the Paneitz--Branson operator and $Q$-curvature
\cite{Branson,Paneitz}. In general, $(-\Delta)^m$ is the flat
representative of the conformally covariant operator of Graham,
Jenne, Mason and Sparling \cite{GJMS}.
On $\R^n$ the positive solutions of \eqref{eq:polyharmonic-background}
are the standard bubbles, up to translation and dilation. This
classification is due to Caffarelli, Gidas and Spruck \cite{CGS} for
$m=1$, Lin \cite{Lin} for $m=2$, and Wei and Xu \cite{WX} for higher
orders. On $\R^n\setminus\{0\}$, a nonremovable singularity instead leads, for $m=1$, to profiles periodic in the logarithmic radius. These Fowler, or Delaunay-type, solutions appear in singular constant-scalar-curvature metrics \cite{Schoen} and in the asymptotic description of isolated singularities \cite{CGS,KMPS}. Frank and K\"onig \cite{FK} classified the fourth-order singular solutions by the minimum of the periodic profile and a translation, using the comparison results of van den Berg \cite{vdB}. Andrade and Wei \cite{AW} studied the sixth-order problem. K\"onig \cite{Koe} proved classification and nondegeneracy at every integer order, with the classification obtained through a sign-change argument for the factorized ordinary differential equation. Du and Yang \cite{DY} studied local estimates and symmetry for \eqref{eq:polyharmonic-background} with singular sets.

The fractional Yamabe equation arises by replacing the integer
order $m$ in \eqref{eq:polyharmonic-background} with a real $\sigma\in(0,n/2)$. Its geometric foundations are
closely related to the scattering theory of Graham and Zworski
\cite{GZ} and the conformal fractional Laplacian studied by
Chang and Gonz\'alez \cite{CG}. For $0<\sigma<1$, the extension
theorem of Caffarelli and Silvestre \cite{CS} provides a local
realization of the fractional Laplacian. In its dual formulation,
the problem on $\R^n$ leads to the critical Riesz integral equation
\[
 u(x)=\int_{\R^n}
 \frac{u(y)^{\frac{n+2\sigma}{n-2\sigma}}}
 {|x-y|^{n-2\sigma}}\,\ud y,
 \quad x\in\R^n,
\]
up to a normalization constant. Chen, Li and Ou \cite{CLO}
classified all positive regular solutions of this equation,
showing that they are precisely the standard bubbles, up to
translations and dilations. See also Li \cite{Li} for a proof
via the method of moving spheres. Jin, Li and Xiong
\cite{JLXnirenberg} developed a blow-up analysis and established
compactness results for the fractional Nirenberg problem. For solutions with isolated singularities, Caffarelli, Jin,
Sire and Xiong \cite{CJSX} established sharp local estimates
and asymptotic radial symmetry for $n\geqslant2$ and $0<\sigma<1$.
In the same range of orders, DelaTorre and Gonz\'alez \cite{DG}
derived a conserved Hamiltonian for the cylindrical equation,
and DelaTorre, del Pino, Gonz\'alez and Wei \cite{DDGW}
constructed Delaunay-type solutions by a variational approach
for $n\geqslant2+2\sigma$. For the full range $0<\sigma<n/2$,
Jin and Xiong \cite{JX} established sharp estimates and
asymptotic symmetry near isolated singularities and proved the existence of nonconstant periodic profiles for every sufficiently large prescribed period. Andrade, DelaTorre, do \'O, Ratzkin
and Wei \cite{ADdORW} obtained a classification for $n\geqslant3$
and $\sigma$ sufficiently close to one from below.
Subsequently, Jin, Liao and Xiong \cite{JLX} established
the complete classification for $n\geqslant2$ and $0<\sigma<1$,
with the family of periodic solutions parametrized by the
conserved Hamiltonian energy. For the related boundary Yamabe
problem, classification results were obtained by Jin, Liao and Xiong \cite{JLXboundary} and Bogo \cite{Bogo}.

\smallskip
\phantomsection\addcontentsline{toc}{subsection}{Setup}%
\noindent{\bf Setup.} Let $n\geqslant1$ and $0<\sigma<n/2$. We study positive solutions of
\begin{equation}\label{eq:fractional-background}\tag{$\mathcal Y_{\sigma,n}$}
 (-\Delta)^\sigma U=U^{\frac{n+2\sigma}{n-2\sigma}}
       \quad{\rm in}\quad \R^n\setminus\{0\}.
\end{equation}
We normalize $(-\Delta)^\sigma$
by the Fourier symbol $|\xi|^{2\sigma}$. When $\sigma=m$ is an integer, we
consider classical solutions in $\mathcal C^{2m}(\R^n\setminus\{0\})$.
For noninteger $\sigma$, we consider solutions in
$\mathcal C^\infty(\R^n\setminus\{0\})\cap L_\sigma(\R^n)$ satisfying
the equation in the distributional sense in $\R^n\setminus\{0\}$,
where
\[
 L_\sigma(\R^n)=
 \left\{U\in L^1_{{\rm loc}}(\R^n):
 \int_{\R^n}\frac{|U(x)|}{(1+|x|)^{n+2\sigma}}\,\ud x<\infty
 \right\}.
\]
We also consider positive continuous solutions of the associated
critical Riesz integral equation
\begin{equation}\label{eq:original}\tag{$\mathcal R_{\sigma,n}$}
 u(x)=\int_{\R^n}
 \frac{u(y)^{\frac{n+2\sigma}{n-2\sigma}}}
 {|x-y|^{n-2\sigma}}\,\ud y,
 \quad x\in\R^n\setminus\{0\}.
\end{equation}
In either formulation, the singularity at the origin is said to
be removable if the solution extends to a solution on all of
$\R^n$ in the corresponding regularity class specified above. For positive solutions with a nonremovable singularity at the origin,
Sec.~\ref{sec:basic} establishes the equivalence of \eqref{eq:original}
and \eqref{eq:fractional-background} under the rescaling
\begin{equation}\label{eq:rieszconstant}
 u=d_{n,\sigma}^{\frac{n-2\sigma}{4\sigma}}U,\quad
 d_{n,\sigma}=\frac{\Gamma((n-2\sigma)/2)}
 {2^{2\sigma}\pi^{n/2}\Gamma(\sigma)} .
\end{equation}
By the radial symmetry theorem of Chen, Li and Ou
\cite{CLOsingular}, every positive solution of \eqref{eq:original}
with a nonremovable singularity is radially symmetric
about the origin.
Writing $r=|x|$, we therefore use the Emden--Fowler substitution
\begin{equation}\label{eq:normalization}
 U(r)=\kappa_{n,\sigma}r^{-\frac{n-2\sigma}{2}}v(\log r),
 \quad u(r)=C_*r^{-\frac{n-2\sigma}{2}}v(\log r),
\end{equation}
where
\begin{equation}\label{eq:amplitude}
 \kappa_{n,\sigma}=
 \left(2^{2\sigma}\frac{\Gamma((n+2\sigma)/4)^2}
 {\Gamma((n-2\sigma)/4)^2}\right)^{\frac{n-2\sigma}{4\sigma}},
 \quad C_*=d_{n,\sigma}^{\frac{n-2\sigma}{4\sigma}}\kappa_{n,\sigma}.
\end{equation}
In the variable $t=\log r$, equation \eqref{eq:original} becomes
\begin{equation}\label{eq:cyl}\tag{$\mathcal C_{\sigma,n}$}
 v=K*v^{\frac{n+2\sigma}{n-2\sigma}}\quad{\rm on}\quad \R,
\end{equation}
where
\begin{equation}\label{eq:kernel}
 K(t)=C_*^{\frac{4\sigma}{n-2\sigma}}\int_{\mathbb S^{n-1}}
 \frac{\,\ud\omega}{[2(\cosh t-\omega_1)]^{(n-2\sigma)/2}} .
\end{equation}
For $n=1$ we use counting measure on $\mathbb S^0$.
Since $K$ is even, we may equally well take $t=-\log r$.

We call a positive continuous solution of \eqref{eq:cyl} a
\emph{profile} and the minimum of a periodic profile its \emph{neck size}.
The homogeneous solution corresponds to $v\equiv1$. Linearization
at this profile gives the fundamental period
\begin{equation}\label{eq:linearperiod}
 T_*=\frac{2\pi}{\omega_*},\quad
 \frac{n+2\sigma}{n-2\sigma}\widehat K(\omega_*)=1,\quad \omega_*>0,
\end{equation}
where $\widehat K(\xi)=\int_\R \e^{-\ii t\xi}K(t)\,\ud t$.
The uniqueness of $\omega_*$ follows from \eqref{eq:product}.

\smallskip
\phantomsection\addcontentsline{toc}{subsection}{Main result}%
\noindent{\bf Main result.} We are now ready to state our main result.

\begin{maintheorem}\label{thm:main}
Let $n\geqslant1$ and $0<\sigma<n/2$. Let $U\in \mathcal C^\infty(\R^n\setminus\{0\})$ with $U>0$ be a positive smooth solution of \eqref{eq:fractional-background}
with a nonremovable singularity at the origin. Then, exactly one of the following alternatives holds: either
\begin{equation}\label{eq:mainforms-hom}
 U(x)=\kappa_{n,\sigma}|x|^{-\frac{n-2\sigma}{2}}
\end{equation}
or
\begin{equation}\label{eq:mainforms}
 U(x)=\kappa_{n,\sigma}|x|^{-\frac{n-2\sigma}{2}}v_\varepsilon(-\log|x|+\tau),
       \quad 0<\varepsilon<1 .
\end{equation}
Here $v_\varepsilon$ is the unique positive
periodic profile satisfying \eqref{eq:cyl} with minimum
value $\varepsilon\in (0,1)$, achieved at $t=0$. This
profile is even, satisfies $v_\varepsilon'>0$ on
$(0,T_\varepsilon/2)$, and has precisely one nondegenerate minimum
and one nondegenerate maximum per least period $T_\varepsilon$.
The phase $\tau$ is unique modulo $T_\varepsilon$. Moreover,
\[
 \lim_{\varepsilon\nearrow1}\|v_\varepsilon-1\|_{\mathcal C^0(\R)}=0,\quad
 \lim_{\varepsilon\nearrow1}T_\varepsilon=\frac{2\pi}{\omega_*}
 \quad{\rm and}\quad
 \lim_{\varepsilon\searrow0}T_\varepsilon=\infty.
\]
The same classification holds for positive continuous solutions of
\eqref{eq:original} with a nonremovable singularity at the origin,
with $\kappa_{n,\sigma}$ replaced by $C_*$.
\end{maintheorem}

Two cases of Theorem~\ref{thm:main} are already known, and we use them as stated in the literature. The first one covers the integer orders.

\begin{theoremletter}[K\"onig~{\cite[Theorem~1.1]{Koe}}]\label{thm:A}
Let $1\leqslant m<n/2$ be an integer. Every positive solution of \eqref{eq:polyharmonic-background} in $\R^n\setminus\{0\}$ with a nonremovable singularity at the origin is homogeneous or of Delaunay type, and the periodic profiles are parametrized, up to translation, by their minimum.
\end{theoremletter}

The second one covers the orders below one in dimensions at least two.

\begin{theoremletter}[Jin, Liao and Xiong~{\cite[Theorem~1.1]{JLX}}]\label{thm:B}
Let $n\geqslant2$ and $0<\sigma<1$. Every positive solution of \eqref{eq:fractional-background} with a nonremovable singularity at the origin is homogeneous or of Delaunay type. In the normalization of Sec.~\ref{sec:jlxcase}, for each minimum $\varepsilon\in(0,1)$ there is exactly one periodic profile, up to translation; it is even and strictly increasing on a half-period.
\end{theoremletter}

The new cases of Theorem~\ref{thm:main} are therefore the noninteger orders $\sigma>1$ in every dimension $n>2\sigma$, and the orders $0<\sigma<1/2$ in dimension one. For these orders, we work directly with the convolution equation \eqref{eq:cyl}.

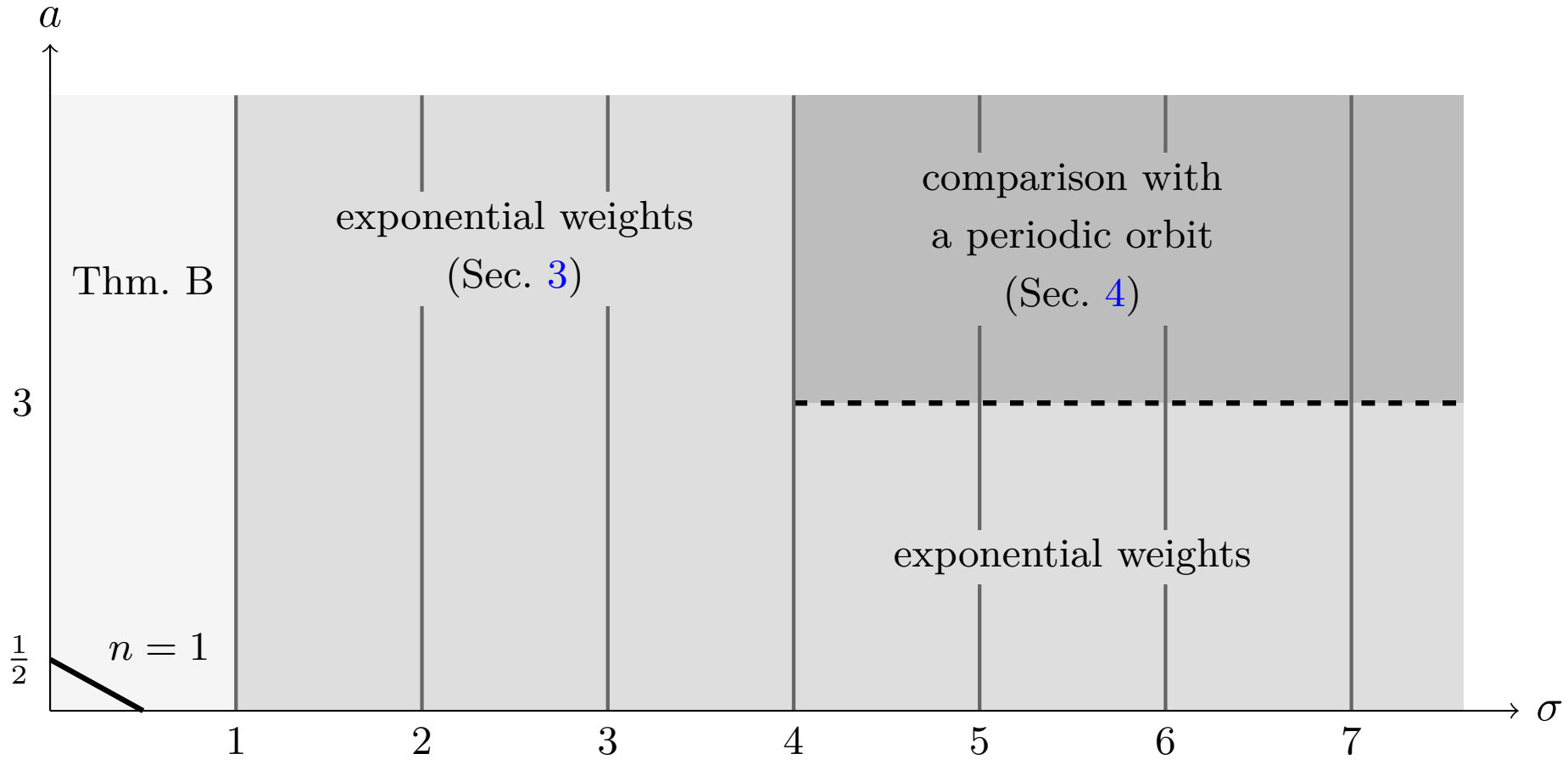
\begin{figure}[ht]
\centering
\begin{tikzpicture}[x=1.45cm,y=0.8cm]
 \fill[black!4] (0,0) rectangle (1,6);
 \fill[black!13] (1,0) rectangle (4,6);
 \fill[black!13] (4,0) rectangle (7.6,3);
 \fill[black!26] (4,3) rectangle (7.6,6);
 \draw[very thick,dashed,black] (4,3) -- (7.6,3);
 \foreach \m in {1,...,7} {\draw[thick,black!60] (\m,0) -- (\m,6);}
 \draw[very thick,black] (0,0.5) -- (0.5,0);
 \draw[->] (0,0) -- (7.9,0) node[right] {\small $\sigma$};
 \draw[->] (0,0) -- (0,6.5) node[above] {\small $a$};
 \foreach \m in {1,...,7} {\node[below] at (\m,0) {\footnotesize $\m$};}
 \node[left] at (0,3) {\footnotesize $3$};
 \node[left] at (0,0.5) {\footnotesize $\frac12$};
 \node[black,align=center] at (0.5,4.2) {\footnotesize Thm.~B};
 \node[black,align=center,fill=black!13,inner sep=2pt] at (2.5,4.5) {\footnotesize exponential weights\\[-1pt]\footnotesize (Sec.~\ref{sec:weighted})};
 \node[black,fill=black!13,inner sep=2pt] at (5.5,1.5) {\footnotesize exponential weights};
 \node[black,align=center,fill=black!26,inner sep=2pt] at (5.5,4.6) {\footnotesize comparison with\\[-1pt]\footnotesize a periodic orbit\\[-1pt]\footnotesize (Sec.~\ref{sec:phase})};
 \node[black,right] at (0.22,0.62) {\footnotesize $n=1$};
\end{tikzpicture}
\caption{The cases of Theorem~\ref{thm:main} in the plane of the order $\sigma$ and of $a=\frac n2-\sigma$. The admissible pairs are those for which $n=2(a+\sigma)$ is a positive integer. On the vertical lines the order is an integer and Theorem~\ref{thm:A} applies. For $0<\sigma<1$ and $n\geqslant2$, Theorem~\ref{thm:B} applies, and the segment $a=\frac12-\sigma$ is the case of dimension one. The two arguments of this paper overlap on the dashed line $a=3$.}\label{fig:ranges}
\end{figure}

We use two rigidity arguments, stated in terms of $a=\frac n2-\sigma$. The first one, by exponential weights, applies whenever the operators in \eqref{eq:invert} are invertible, and we verify this for $1<\sigma<4$, for $\sigma>4$ with $a\leqslant3$, and in dimension one. The second one, by comparison with a periodic orbit on the lattice of its extrema, requires $\sigma>4$ and $a\geqslant3$, see \eqref{eq:latticerange}. The two ranges overlap at $a=3$, and together they cover all noninteger orders above one. Figure~\ref{fig:ranges} shows the cases.

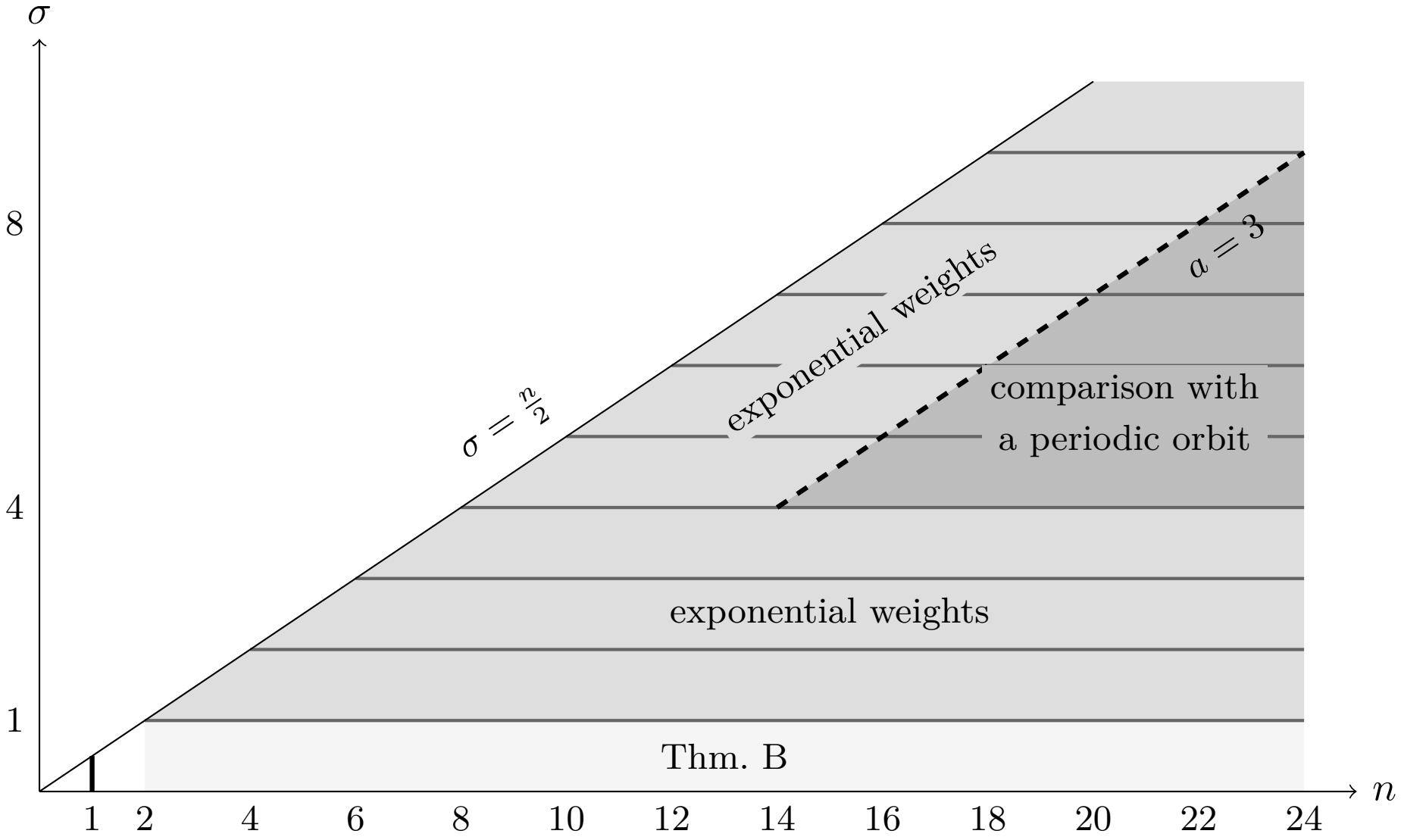
\begin{figure}[ht]
\centering
\begin{tikzpicture}[x=0.46cm,y=0.62cm]
 \fill[black!4] (2,0) -- (24,0) -- (24,1) -- (2,1) -- cycle;
 \fill[black!13] (2,1) -- (24,1) -- (24,4) -- (8,4) -- cycle;
 \fill[black!13] (8,4) -- (14,4) -- (24,9) -- (24,10) -- (20,10) -- cycle;
 \fill[black!26] (14,4) -- (24,4) -- (24,9) -- cycle;
 \foreach \m in {1,...,9} {\draw[thick,black!60] ({2*\m},\m) -- (24,\m);}
 \draw[very thick,dashed] (14,4) -- (24,9);
 \draw[thin] (0,0) -- (20,10);
 \draw[very thick] (1,0) -- (1,0.5);
 \draw[->] (0,0) -- (25,0) node[right] {\small $n$};
 \draw[->] (0,0) -- (0,10.6) node[above] {\small $\sigma$};
 \foreach \nn in {2,4,...,24} {\node[below] at (\nn,0) {\footnotesize $\nn$};}
 \node[below] at (1,0) {\footnotesize $1$};
 \foreach \m in {1,4,8} {\node[left] at (0,\m) {\footnotesize $\m$};}
 \node[fill=black!4,inner sep=1.5pt] at (13,0.5) {\footnotesize Thm.~B};
 \node[fill=black!13,inner sep=2pt] at (15,2.5) {\footnotesize exponential weights};
 \node[fill=black!26,inner sep=2pt,align=center] at (20.6,5.3) {\footnotesize comparison with\\[-1pt]\footnotesize a periodic orbit};
 \node[rotate=34,fill=black!13,inner sep=1.5pt] at (15.6,6.4) {\footnotesize exponential weights};
 \node[rotate=34,above] at (9.2,4.75) {\footnotesize $\sigma=\frac n2$};
 \node[rotate=34,below] at (22.2,8.0) {\footnotesize $a=3$};
\end{tikzpicture}
\caption{The cases of Theorem~\ref{thm:main} in the plane of the dimension $n$ and the order $\sigma$. The admissible pairs are those with $n$ a positive integer and $0<\sigma<\frac n2$. On the horizontal lines the order is an integer and Theorem~\ref{thm:A} applies. The segment at $n=1$ is the case of dimension one, and the dashed line is $a=\frac n2-\sigma=3$, where the two arguments of this paper overlap.}\label{fig:plane}
\end{figure}

Figure~\ref{fig:plane} shows the same cases in the plane of the dimension $n$ and the order $\sigma$.

\smallskip
\phantomsection\addcontentsline{toc}{subsection}{Strategy of the proof}%
\noindent{\bf Strategy of the proof.} Let us outline the basic proof strategy, following the organization of the paper into the different sections. 

Sec.~\ref{sec:basic} reduces the problem to the classification of
solutions of
\[
 v=K*v^p,\quad 0<\inf_{\R}v\leqslant\sup_{\R}v<\infty,\quad
 p=\frac{n+2\sigma}{n-2\sigma}.
\]

Sec.~\ref{sec:known} treats the (essentially known) integer orders and the case
$0<\sigma<1$, $n\geqslant2$, using \cite{Koe} and \cite{JLX}, respectively.
For $n=1$ we combine the energy argument with a half-line estimate
for even variations (Sec.~\ref{sec:below}).

Starting from this, our argument consists in three main parts: 

For $\sigma\geqslant1$ we first review the construction of the Delaunay 
family, following \cite{JX}. This is a family of profiles that 
are all periodic and strictly increasing over a half-period
(Theorem~\ref{thm:neck}). As in \cite[Section~3.2]{JLX}, the first
cosine mode gives a local branch at the constant solution. To
continue in the minimum we must allow the period $T$ to vary.
Differentiation at fixed $t$ gives a variation $h$ satisfying
\[
 h=K*(pv^{p-1}h),\quad h(t+T)-h(t)=-\gamma v'(t),
\]
where $\gamma$ is the variation of $T$. (Later we will also use the 
symbol $h$ to denote the difference of two profiles.)
We show that an even such
variation vanishing at the minimum is zero. For $\sigma>1$ we fold the
two equations for $h$ and $v'$ onto the half-period where $v'>0$.
Eliminating $\gamma$ by evaluating \eqref{eq:neck-lin} at $0$ and 
$L$ yields a
positive integral operator for which $v'$ is a strict supersolution
in the interior. If $h$ is nonzero at the maximum of $v$, it must
have the same sign throughout the interior. This contradicts the
second endpoint condition. Otherwise $h$ vanishes identically (Lemmas~\ref{lem:neck-convexity}
and~\ref{lem:neck-linear}). At $\sigma=1$ ordinary initial-value
uniqueness suffices. Compactness then extends the local parametrization
to all minima in $(0,1)$.

A noteworthy difference of this paper with respect to the integer-order work \cite{FK, Koe} is that the construction of the Delaunay family is done first, without using the classification result (i.e., the periodicity of every given solution) as an input. This feature will be decisive later in the paper: in Sec.~\ref{sec:phase} we will in fact use, in turn, the already-constructed Delaunay solutions as a crucial ingredient for the classification proof! 

Once existence is established, it remains to show that every nonconstant profile in the stated class
of bounded solutions belongs to this family up to translation.
For noninteger $\sigma>1$ we give two different arguments, depending on the value of 
\[
 a=\frac{n-2\sigma}{2},
\]
which are inspired by and generalize previous recent works, namely \cite{JLXboundary,JLX} for $0 < \sigma < 1$ in one case and \cite{Koe} for integer $\sigma$ in the second case. 

Sec.~\ref{sec:weighted} develops the Hamiltonian argument of
Jin, Liao and Xiong \cite{JLXboundary,JLX} directly for the convolution
equation. We separate the leading exponential $C\e^{-a|t|}$ of the
kernel. Its contribution satisfies a second-order equation, while
the remainder decays at rate $a+2$. This permits exponential weights
with exponent strictly between $a$ and $a+2$. In place of the weighted
Robin problem for the extension, we prove estimates for the Fourier
multiplier of $K$ on two lines in the complex plane. The resulting
space of variations has dimension two and carries a nondegenerate
alternating form. Pairing with $v'$ gives the first variation of energy.

Consequently, at a nonconstant profile the only variations preserving
energy are translations. Applying this to normalized differences
gives local uniqueness up to translation at fixed energy. Two widely
separated translates approaching the same nonconstant limit must
therefore agree after a small shift, which gives a period. Near the
constant solution the small periodic branch and its translates
exhaust the nearby profiles. Continuation in energy now counts
\emph{all} periodic orbits and gives the required symmetry
(Proposition~\ref{prop:weightclass}).

To treat the remaining parameter values, our goal is to perform a variant of the test function argument from \cite{Koe}. Recall that the argument there considered solutions to the linear equation $h = K * (q h)$, with $q > 0$. The main observation is that a test function of the type $Y(t) = \sum_k c_k K(t - x_k)$, where $x_k$ are the zeros of $h$, gives $\int Y q h = \sum_k c_k h(x_k) = 0$, for every choice of the weights $c_k$. On the other hand, it is shown in \cite{Koe} that the $c_k$ can be chosen such that $Y$ has the same sign as $h$. Thus $\int Y q h > 0$ which is a contradiction unless $h$ vanishes identically. (Note that in \cite{Koe} the kernel $K$ is called $G$ and the test function $Y$ is called $g$.)

A major complication in implementing this idea here is that, somewhat surprisingly, the kernel $K$ in the fractional case $\sigma \notin \N$ turns out to \emph{never} have the variation-diminishing property from \cite[Lemma 3.8]{Koe} which was crucially used in \cite{Koe} to construct a test function with the above properties in the integer-order case.\footnote{Indeed, by a theorem of I.~J.~Schoenberg \cite{Schoenberg},
if $K$ was variation-diminishing, then $1/\widehat K$ would extend to an entire function.
But by \eqref{eq:product} it has a pole at $\xi=\ii(n/2+\sigma)$
when $\sigma\notin\Z$.} To overcome this difficulty, we bring a new ingredient into play: namely that differently from \cite{Koe}, we have already constructed the family $U_\varepsilon$ of Delaunay solutions prior to the classification argument which we perform now. 

Indeed, by a priori estimates on $v$ we can find that its phase curve in the $(w, w')$ phase plane must be contained within that of the spherical solution $B(t) = A \sech^a(t)$. Since the $U_\varepsilon$ approximate $B$ as $\varepsilon \to 0$, the phase curve of $v$ will also be contained in the curve of some $U_\varepsilon$ for $\varepsilon$ sufficiently small. By taking $\varepsilon_0$ to be the largest such $\varepsilon$, we have at our disposal a Delaunay solution $U = U_{\varepsilon_0}$ whose phase curve still (non-strictly) contains that of $v$, such that, possibly after translation, the difference function $h = v - U$ satisfies $h(t_0) = h'(t_0) = 0$ for some $t_0 \in \R$. Moreover the phase-plane containment of $v$ with respect to $U$ translates to two facts: $h$ is negative (resp. positive) in the maxima (resp. minima) of $U$, and $h$ has exactly one zero between consecutive maxima and minima of $U$. See Theorem~\ref{thm:phasecontact}. 

With these observations, the new idea with respect to \cite{Koe} is to take the test functions centered in the extremal points $kL$, $k \in \Z$, of $U$. Indeed, taking $0$ to be a maximum of $U$, we then have $(-1)^k h(kL) \leqslant 0$. Therefore, any test function of the form 
\[ Y(t) = \sum_{k=-\infty}^{\infty} (-1)^k c_k K(t - kL), \quad c_k \geqslant 0, \]
will satisfy 
\[
 \int_\R Y q h = \sum_{k=-\infty}^{\infty} (-1)^k c_k h(kL) \leqslant 0.
\]
That is, unlike in \cite{Koe}, this integral does not vanish anymore, but we still control its sign. It turns out that we can again choose the $c_k$ in a way that $Y$ has the same sign as $h$ everywhere. This gives the desired contradiction unless $h \equiv 0$. 

The regular spacing of the centers $kL$ in the new definition of $Y$ is what confers sufficiently good oscillation properties to the test function $Y$, even in the absence of the general variation-diminishing property of the kernel $K$. 

\smallskip
\phantomsection\addcontentsline{toc}{subsection}{Organization of the paper}%
\noindent{\bf Organization of the paper.}
We now describe the plan for the rest of the paper.
In \S\ref{sec:family}, we reduce the problem to the cylindrical equation \eqref{eq:cyl}, construct the Delaunay family for $\sigma\geqslant1$, and identify the cases covered by Theorems~\ref{thm:A} and~\ref{thm:B}.
In \S\ref{sec:weighted}, we prove the classification for noninteger $1<\sigma<4$, for noninteger $\sigma>4$ with $a\leqslant3$, and in dimension one.
In \S\ref{sec:phase}, we prove the classification for noninteger $\sigma>4$ with $a\geqslant3$, and we complete the proof of Theorem~\ref{thm:main}.
The notation is collected in Appendix~\ref{sec:notation}.

\section{The cylindrical equation and the Delaunay family}\label{sec:family}

In this section we review the cylindrical representation of \eqref{eq:original} 
and the family of Delaunay solutions. In earlier 
work, \cite{DG} transformed \eqref{eq:fractional-background} and 
\eqref{eq:original} in cylindrical coordinates. In particular, they 
derived the Fourier symbol $\Theta$, which we reproduce below. 
Additionally, \cite{DDGW} found the Delaunay family associated
to \eqref{eq:fractional-background} for $0< \sigma < 1$, but this formulation is ill-posed 
for $\sigma> 1$. Thus we must pass to the dual formulation \eqref{eq:original}, 
as in \cite{JX}. In Section 5 of their paper they prove the existence of the Delaunay 
solutions associated to \eqref{eq:original} and derive the kernel \eqref{eq:cyl}. We 
reproduce many of the arguments already in the literature for the 
reader's convenience. 

In the rest of the paper we write
\[
 a=\frac n2-\sigma,\quad b=\frac n2+\sigma,\quad
 p=\frac ba=\frac{n+2\sigma}{n-2\sigma}.
\]
We first justify the reduction to \eqref{eq:cyl} and establish estimates on the line.
For $\sigma\geqslant1$ we construct all even periodic profiles that are strictly increasing
on a half-period. We do not assume any symmetry of general profiles.
We then identify the cases covered by earlier classification theorems.

\subsection{Radial reduction and a priori estimates}\label{sec:basic}
In this subsection, we justify the reduction to the cylindrical equation \eqref{eq:cyl} and we collect the estimates on the line used in the rest of the paper: the bounds at the two ends, the properties of the kernel, compactness and analyticity, a sharp bound for the coefficient of the linearized equation, and the energy.

\subsubsection{Integral representation and the two ends}
We justify the passage from \eqref{eq:fractional-background}
to \eqref{eq:original} and derive the bounds needed at both ends
of the cylinder. For integer $\sigma=m$, the global estimates of Du and Yang
\cite[Theorem~1.4 and Corollary~1.5]{DY}
give radial symmetry and the two-sided power estimate for $U$.
In particular $U\in L_m(\R^n)$. At every order we can therefore apply the integral representation of \cite[Theorem~1.1]{Yang} with exponential weight zero, giving us 
\[
 U=I(U^p),\quad If=d_{n,\sigma}|\cdot|^{-2a}*f .
\]
Substitution of \eqref{eq:rieszconstant} then yields \eqref{eq:original}.

We detail the passage from local estimates for \eqref{eq:original}
to the global bounds required below. Let $u$ be any positive
continuous solution of \eqref{eq:original} away from the origin. Its Kelvin transform
$u^\#(x)=|x|^{-2a}u(x/|x|^2)$ also solves \eqref{eq:original},
by inversion and $a(p+1)=n$. For $w=u$ or $u^\#$, evaluation at
one regular point gives
\[
 \int_{\R^n}(1+|y|)^{-2a}w(y)^p\,\ud y<\infty .
\]
In particular $w\in L^p(B_1)$. The contribution
\[
 \widetilde{w} (x)=\int_{|y|\geqslant1}|x-y|^{-2a}w(y)^p\,\ud y
\]
is positive and smooth in $B_1$. The upper estimate of Jin and
Xiong \cite[Theorem~1.3]{JX} applied to each $w$ in $B_1$ gives
$w(x)\leqslant C|x|^{-a}$ near zero. Inverting and using continuity on
compact annuli gives this bound globally for both functions.
In particular $w(x)^p\leqslant C|x|^{-b}$ since $ap=b$.

For the lower estimate in the same theorem we check the additional
hypotheses on $\widetilde{w}$. It is positive on $\R^n$ and
$(-\Delta)^\sigma \widetilde{w}=0$ in $B_1$, since its source is supported
outside the ball. For noninteger $\sigma$, let $m=\lfloor\sigma\rfloor$.
For $0\leqslant j\leqslant2m$ the derivative kernels are locally integrable
because $2a+j<n$. Thus $\widetilde{w}\in W^{2m,1}_{\rm loc}(\R^n)$ and scaling gives
\[
 |\nabla^j \widetilde{w}(x)|\leqslant C_j\int_{\R^n}|x-y|^{-2a-j}|y|^{-b}\,\ud y
 \leqslant C_j'|x|^{-a-j}\quad {\rm for} \quad |x|\geqslant2.
\]
The integral converges since $b<n$ and $2a+j+b>n$.
Consequently 
\[
 \int|\nabla^j\widetilde{w}(x)|/(1+|x|^{n+2\sigma-j})\,\ud x<\infty,
\]
as required by \cite{JX}.

To show the metric $u^{\frac{4}{n-2\sigma}} dx$ is complete, we
use the distributional inversion; the
converse follows from the Riesz fundamental solution. For
$0\leqslant f(x)\leqslant C|x|^{-b}$ one has $If(x)\leqslant C'|x|^{-a}$ by scaling.
For $\varphi\in C_c^\infty$ and $g=(-\Delta)^\sigma\varphi$,
$Ig=\varphi$ by the Fourier multiplier identity. Indeed, integrating
the heat kernel against $t^{\sigma-1}\,\ud t/\Gamma(\sigma)$ gives
$d_{n,\sigma}|x|^{-2a}$ and the multiplier $|\xi|^{-2\sigma}$.
The Fourier integral is absolutely convergent after integration in
$t$, since the time integral cancels $|\xi|^{2\sigma}$ and
$\widehat\varphi\in L^1(\R^n)$.
The estimate $g=O((1+|x|)^{-n})$ follows from integrability of the
weak derivatives of order $n$ of $|\xi|^{2\sigma}\widehat\varphi$.
Hence $\int If\,|g|<\infty$, and Fubini gives
$\langle If,g\rangle=\langle f,\varphi\rangle$.

By \cite[Theorem~1.3]{JX}, for each $w$ either the origin is a removable
singularity for $w$ 
or $w(x)\geqslant c|x|^{-a}$ near zero. The first alternative is
excluded for $u$ by hypothesis. For a solution coming from the
differential equation, a smooth extension of $u$ would also remove
the singularity of $U$ by the preceding inversion. If $u^\#$ extended
smoothly across zero, it would solve the integral equation there as
well, by local boundedness and the integrable tail. The classification of Chen, Li and Ou
\cite{CLO} and Li \cite{Li} would make
$u^\#$ a standard bubble. Its Kelvin transform would again be a
bubble, contradicting the fact that $u$ has a non-removable singularity 
at the origin. Applying the lower
estimate to $u$ and $u^\#$ therefore gives
\begin{equation}\label{eq:powerbounds}
 0<c_1\leqslant |x|^a u(x)\leqslant c_2<\infty\quad {\rm for} \quad x\ne0.
\end{equation}
Finally, $u\in L^p_{\rm loc}(\R^n)$ and $u(x)\to\infty$ at zero.
The global symmetry theorem of Du and Yang
\cite[Theorem~1.7]{DY} gives radial symmetry
and radial monotonicity. All these results apply also in dimension one whenever 
$\sigma < 1/2$. 

\subsubsection{The convolution kernel}
We now review the derivation of  \eqref{eq:cyl}, as found 
in \cite{DG}, and verify the normalization in
\eqref{eq:amplitude}. In polar coordinates $x=\e^t e_1$, $y=\e^r\omega$, one has
$|x-y|^2=2\e^{t+r}(\cosh(t-r)-\omega_1)$. Substituting
\eqref{eq:normalization} into \eqref{eq:original} cancels the
radial weights since $ap=b$ and $n-b=a$. The angular integral
is precisely the kernel in \eqref{eq:cyl}. Estimate~\eqref{eq:powerbounds}
gives $0<\inf v\leqslant\sup v<\infty$. Conversely any such solution of
\eqref{eq:cyl} gives a solution of \eqref{eq:original} by the same
change of variables. The preceding inversion gives the differential
equation, and smoothness off zero follows from the regularity
arguments below.

To compute $\widehat K$, use for $2\sigma<\operatorname{Re}\beta<n$
\[
 \int_{\R^n}|y|^{-\beta}|e_1-y|^{-2a}\,\ud y
 =\frac{\pi^{n/2}\Gamma((n-\beta)/2)\Gamma(\sigma)\Gamma((\beta-2\sigma)/2)}
 {\Gamma(\beta/2)\Gamma(a)\Gamma(b-\beta/2)}.
\]
Indeed, insert the gamma integrals for the two powers, with parameters
$u,w>0$. The Gaussian integral in $y$ gives
$\pi^{n/2}(u+w)^{-n/2}\exp(-uw/(u+w))$. Integration in $u+w$ and then
$u/(u+w)$ gives the stated gamma and beta factors. Absolute convergence
follows in the indicated strip. Setting $\beta=b+\ii\xi$ gives
\begin{align}
 k(\xi)=\widehat K(\xi)
 &=\frac{\Gamma(b/2)^2}{\Gamma(a/2)^2}
 \frac{\Gamma((a+\ii\xi)/2)\Gamma((a-\ii\xi)/2)}
 {\Gamma((b+\ii\xi)/2)\Gamma((b-\ii\xi)/2)}
 \nonumber\\
 &=\prod_{j=0}^\infty
 \frac{1+\xi^2/(b+2j)^2}{1+\xi^2/(a+2j)^2} .\label{eq:product}
\end{align}
The second equality follows from the gamma product. In particular
$\int K=1$, so the unique positive constant profile is $1$.
By \eqref{eq:normalization}, the corresponding homogeneous solutions of
\eqref{eq:fractional-background} and \eqref{eq:original} are
$\kappa_{n,\sigma}|x|^{-a}$ and $C_*|x|^{-a}$, respectively.
We use $K_{a,\sigma}$ for the probability kernel given by this formula
for any real $a,\sigma>0$, with $b=a+2\sigma$.
It exists because it is the convolution of the probability density
proportional to
\[
 \ind_{\{t>0\}}\e^{-at}(1-\e^{-2t})^{\sigma-1}
\]
and its reflection, as is seen by the beta integral. The autocorrelation
formula gives $K(t)=C\e^{-a|t|}+O(\e^{-(a+2)|t|})$ with $C>0$ at
infinity, also after any fixed number of differentiations of the expansion
on either tail. Indeed, the factor $(1-\e^{-2(|t|+u)})^{\sigma-1}$ in the
integral over $u>0$ has a convergent power series there.
For $\sigma\geqslant1$ set $K_{a+2,0}=\delta_0$ at the endpoint
$\sigma=1$. The gamma recurrence yields
\begin{equation}\label{eq:factor}
 K_{a,\sigma}=a^2G_a*K_{a+2,\sigma-1},\quad
 G_a(t)=\frac{\e^{-a|t|}}{2a}.
\end{equation}
Stirling's formula gives $k(\xi)\asymp(1+|\xi|)^{-2\sigma}$ on the
real axis, with $k^{(j)}(\xi)=O((1+|\xi|)^{-2\sigma-j})$ there.
The upper estimates also hold at infinity on closed horizontal strips
by the differentiated gamma quotient expansion.

We record strict monotonicity of $K$ and of its periodizations.
Each factor in \eqref{eq:product} is a Laplace transform in $\xi^2$,
of a mixture of a unit mass at zero and an exponential law of rate
$(a+2j)^2$, with atom weight $(a+2j)^2/(b+2j)^2$.
The sum of the independent variables is finite almost surely by
summability of their means, and is positive almost surely since
$k(+\infty)=0$. Thus $K$ is a positive mixture of heat kernels
$(4\pi u)^{-1/2}\e^{-t^2/(4u)}$ at times $u>0$.
Each has negative derivative for $t>0$. Its periodization of period
$T$ has negative derivative for $0<t<T/2$. Indeed, by the Jacobi triple
product the periodization is a positive constant times
\[
 \prod_{j=1}^{\infty}\big(1+2q^{2j-1}\cos(2\pi t/T)+q^{4j-2}\big),
 \quad q=\e^{-4\pi^2 u/T^2}.
\]
Every logarithmic derivative is negative. Differentiation of the mixture
is justified on compact subsets away from the lattice by Gaussian
decay as $u\downarrow0$ and the Fourier series as $u\to\infty$.
This also proves strict monotonicity for the lower orders in
\eqref{eq:factor}, even when the kernel is singular at the origin.

The next lemma describes the shape of a periodic profile on a half-period.

\begin{lemma}\label{lem:shape}
Let $v$ be a nonconstant even $\mathcal C^2$ solution of \eqref{eq:cyl} of
period $2L$ which is positive and nondecreasing on $[0,L]$.
Then $v'>0$ on $(0,L)$ and $v''(0)>0>v''(L)$.
\end{lemma}
\begin{proof}
With $K_T$ the periodization for $T=2L$, oddness gives
\[
 v'(t)=\int_0^L [K_T(t-r)-K_T(t+r)]pv(r)^{p-1}v'(r)\,\ud r .
\]
The bracket is positive almost everywhere for $0<t<L$. This proves
the interior assertion. Restrict the integral to a compact interval
inside $(0,L)$ on which $v'>0$. Divide by $t$ at zero and by $L-t$
at $L$. The respective brackets after division converge uniformly
there to $-2K_T'(r)>0$ and $-2K_T'(L-r)>0$. This proves both signs
even when $K$ is singular at zero.
\end{proof}

\subsubsection{Compactness and analyticity}
For the remainder of this subsection assume $\sigma\geqslant1$.
By \eqref{eq:factor}, $K'\in L^1(\R)$ and
$K''=a^2(K-K_{a+2,\sigma-1})$ is a finite signed measure.
For $\sigma>4$, $K$ also has integrable derivatives through order six by
\eqref{eq:product} and the tail estimates. A bounded nonnegative solution
of \eqref{eq:cyl} is either zero or everywhere positive. For a positive
one, \eqref{eq:factor} and the two strictly positive half-line integrals
in $G_a*(a^2K_{a+2,\sigma-1}*v^p)$ give
\begin{equation}\label{eq:harnack}
 |v'|<av,\quad
 v(t)^{p-1}\leqslant\left(\int_{\R}K(r)\e^{-b|r|}\,\ud r\right)^{-1}.
\end{equation}
The second inequality follows by integrating
$v(t-r)\geqslant v(t)\e^{-a|r|}$. These bounds imply local $\mathcal C^2$ compactness
for any sequence of solutions, including translates. Indeed $v^p$ is
uniformly Lipschitz, and $v''=K''*v^p$ is therefore uniformly bounded
and equicontinuous. Dominated convergence preserves the equation.
With a common positive lower bound all derivatives are bounded uniformly
by successive differentiation.

Each solution bounded away from zero is real analytic. Indeed, for
$H(u)=u^p$ choose $A,B>0$ with
$|H^{(r)}(u)|/r!\leqslant AB^r$ on the compact range of $v$, including its
endpoints. The identity $v^{(j+1)}=K'*(H(v))^{(j)}$ and the Taylor
formula for composition show by induction that
$\|v^{(j)}\|_\infty/j!$, $j\geqslant1$, is bounded by the coefficient of
$z^j$ in the analytic solution of
$Y'=\|K'\|_1 A/(1-BY)$, $Y(0)=0$. This proves the assertion by
Taylor's remainder estimate.

\subsubsection{A sharp bound for the coefficient}
\begin{lemma}\label{lem:Q}
For two solutions $v_1,v_2$ bounded above and away from zero, including
the case $v_1=v_2$, define
\[
 q(t)=p\int_0^1\big((1-\theta)v_1(t)+\theta v_2(t)\big)^{p-1}\,\ud\theta.
\]
Then
\begin{equation}\label{eq:Q}
 0<q\leqslant Q:=p\frac{\Gamma((b+1)/2)\Gamma(a/2)}
 {\Gamma((a+1)/2)\Gamma(b/2)}
 \leqslant p^{3/2}\exp\!\left(\frac{1/a-1/b}{4}\right),
 \quad |q'|\leqslant 2\sigma q.
\end{equation}
\end{lemma}
\begin{proof}
The derivative bound follows from \eqref{eq:harnack} and $a(p-1)=2\sigma$.
For a single solution write $q_v=pv^{p-1}$ and
$F_\pm(t)=\e^{\pm t}(av(t)\pm v'(t))$. Both functions are positive.
Let $J_1$ be the positive multiple of $K_{a+1,\sigma}$ with symbol
\[
 j_1(\xi)=\frac{\Gamma(b/2)^2}{\Gamma(a/2)^2}
 \frac{\Gamma((a+1+\ii\xi)/2)\Gamma((a+1-\ii\xi)/2)}
 {\Gamma((b+1+\ii\xi)/2)\Gamma((b+1-\ii\xi)/2)} .
\]
By the gamma recurrence
$j_1(\xi\mp\ii)(b\pm\ii\xi)=(a\pm\ii\xi)k(\xi)$.
Consequently $F_\pm=J_1*(q_v F_\pm)$.
Indeed the last identity, divided by $\e^{\pm t}$, is the equality of
the convolutions of $v^p$ with
$(b\pm\partial_t)(\e^{\mp t}J_1)$ and $(a\pm\partial_t)K$.
Both kernels are integrable.

The beta density above is log-concave for $\sigma\geqslant1$, so $J_1$ is
log-concave by the Pr\'ekopa theorem on marginals. Hence for $x<y$, $s<t$,
\[
 D(x,y;s,t)=J_1(x-s)J_1(y-t)-J_1(x-t)J_1(y-s)\geqslant0
\]
by monotonicity of the ratios of two translates. Put
$W(x,y)=F_-(x)F_+(y)-F_+(x)F_-(y)$. Expanding the convolutions gives
\[
 W(x,y)=\int_{s<t}D(x,y;s,t)q_v(s)q_v(t)W(s,t)\,\ud s\,\ud t .
\]
Divide by $F_-(x)F_+(y)$. The resulting kernel on the quotient
$W(s,t)/(F_-(s)F_+(t))$ is nonnegative and has mass
strictly less than one. Dropping the crossed term and extending the
uncrossed integral to the whole plane gives exactly one, and the added
region has strictly positive mass.

The quotient is $1-O(\e^{-2(y-x)})$ uniformly as $y-x\to\infty$,
since $av\pm v'$ are bounded below by a positive constant by
\eqref{eq:factor} and $\inf v>0$. If its infimum were negative, take
a minimizing sequence, translate the first point to zero and pass to a
locally $\mathcal C^2$ convergent subsequence. The second point stays bounded
and cannot tend to zero. The quotient of the limit solution attains the
same negative infimum and is everywhere bounded below by it. The
strict mass inequality at this pair is a contradiction.

Thus $F_+/F_-=\e^{2t}(1+\eta)/(1-\eta)$ is nondecreasing, where
$\eta=v'/(av)$. Differentiation gives $\eta'\geqslant\eta^2-1$.
For $w=v^{-1/a}$ this says $w''\leqslant w$. A translate limit attaining
$M=\sup v$ at zero therefore satisfies $w(t)\leqslant M^{-1/a}\cosh t$
by the variation of constants formula on both half-lines. Its profile
is bounded below by $M\sech^a t$. Applying the equation at zero yields
\[
 M^{p-1}\leqslant\big[(K*\sech^b)(0)\big]^{-1}
 =\frac{\Gamma((b+1)/2)\Gamma(a/2)}
 {\Gamma((a+1)/2)\Gamma(b/2)}.
\]
For the equality, the beta integral gives
$\widehat{\sech^r}(\xi)=2^{r-1}|\Gamma((r+\ii\xi)/2)|^2/\Gamma(r)$.
By \eqref{eq:product}, $K*\sech^b$ is a multiple of $\sech^a$,
with the multiple determined by their integrals.
Finally, writing $g(x)=\log\Gamma((x+1)/2)-\log\Gamma(x/2)$,
the digamma difference formula gives
\[
 g'(x)=\int_0^\infty\frac{\e^{-xu}}{1+\e^{-u}}\,\ud u
 \leqslant \frac1{2x}+\frac1{4x^2}
\]
by the tangent bound $1/(1+\e^{-u})\leqslant 1/2+u/4$ for $u\geqslant0$.
Integrating from $a$ to $b$ proves \eqref{eq:Q}.
\end{proof}

\subsubsection{Energy and crossing the constant profile}
For $y=v^p$ and $F(v)=v^{p+1}/(p+1)$ define
\begin{equation}\label{eq:energy}
 \cE(v)=F(v(t))-\int_{s<t<r}y(s)K'(s-r)y(r)\,\ud s\,\ud r,
 \quad \cE_c=F(1)-\tfrac12 .
\end{equation}

\begin{lemma}\label{lem:energy}
For a bounded positive solution the expression \eqref{eq:energy}
is independent of $t$.
If $m_0=\inf v>0$, then
$\cE(v)\leqslant-(p-1)m_0^{p+1}/(2(p+1))<0$. If $\inf v=0$, then
$\cE(v)=0$.
\end{lemma}
\begin{proof}
The derivative of the double integral is $y(t)(K'*y)(t)=y(t)v'(t)$
by oddness of $K'$. Since $K'(s-r)>0$ on the integration domain,
$y(s)y(r)\geqslant m_0^p(y(s)+y(r))/2$ bounds the integral below by
$m_0^p v(t)/2$. Take a sequence with $v(t)\to m_0$.
If $m_0=0$, a translate limit vanishing at zero is identically zero
by strict positivity of $K$. The energy passes to this limit since
$\int_0^\infty r|K'(r)|\,\ud r<\infty$.
\end{proof}

We will also use a simple observation about the constant solution.
If a bounded continuous $z$ solves $z=K*(qz)$ with $q$ bounded and
$\inf q>1$, then $z$ either takes both signs or vanishes identically.
Indeed, otherwise take $z\geqslant0$ after changing sign and integrate
against $\psi_\delta(t)=\e^{-\delta |t|}$. The triangle inequality
gives $\psi_\delta(s+t)\geqslant\psi_\delta(s)\psi_\delta(t)$, hence
\[
 \int z\psi_\delta=\int qz(K*\psi_\delta)
 \geqslant (\inf q)\left(\int K\psi_\delta\right)\int z\psi_\delta .
\]
Since $\int K=1$, we have $(\inf q)\int K\psi_\delta>1$ for small
$\delta>0$. In particular a nonconstant profile bounded above and
away from zero satisfies $\inf v<1<\sup v$. Apply the observation to
$z=v-1$ with $q=(v^p-1)/(v-1)$, extended by $p$ at $v=1$.
This continuous secant is strictly larger than one on the compact
range of allowed positive values.

With these estimates at hand, we next construct the periodic profiles.

\subsection{Existence and uniqueness at fixed neck size}\label{sec:neck}

This subsection concerns profiles that are already known to be even and
monotone between consecutive extrema.  No reflection principle for general
solutions is assumed here.  In particular, the following result applies for
every $a>0$ and $\sigma\geqslant1$, independently of the parameter restrictions in the
rigidity arguments.

\begin{theorem}\label{thm:neck}
Let $a>0$ and $\sigma\geqslant1$. For each $\varepsilon\in(0,1)$ there is exactly one pair $(T,v)$ with
$T>0$ and $v$ a positive even $T$-periodic solution of $v=K*v^p$ satisfying
\[
 v(0)=\varepsilon,\quad v'(t)>0\quad {\rm for} \quad 0<t<T/2.
\]
The period $T$ is the least positive period and satisfies $T>T_*$,
where $T_*$ is given by \eqref{eq:linearperiod}. Both extrema are
nondegenerate, and the pair $(T,v(T\cdot))$ depends smoothly on
$\varepsilon$ in $\R\times \mathcal C^2(\R/\Z)$.
\end{theorem}

We first prove an injectivity statement for the linearized equation when the
period varies.  This makes the neck size a local coordinate.  We then
establish compactness over closed subintervals of $(0,1)$ and count the
branches near the constant profile.

\subsubsection{Folding the convolution onto a half-period}

The periodization of $K$ acts on periodic variations. When the period
varies, the increment of the variation over $j$ periods is proportional
to $j$. This accounts for the second sum below.

Write $T=2L$ and set
\[
 k(t)=\sum_{j=-\infty}^{\infty} K(t-jT),\quad
 \rho(t)=\sum_{j=-\infty}^{\infty} jK(t-jT).
\]
Here $k$ denotes the periodization in physical space.  Exponential decay
justifies the summations.  For $t,r\in[0,L]$ put
\begin{align*}
 E(t,r)&=k(t-r)+k(t+r),&
 A(t,r)&=k(t-r)-k(t+r),\\
 U(t,r)&=\rho(t+r)-\rho(t-r),&
 U_*(t,r)&=U(L-t,L-r).
\end{align*}
A kernel on $[0,L]^2$ also denotes the corresponding integral operator
with respect to Lebesgue measure.  Since $\rho$ is odd and
$\rho(T-t)=k(t)-\rho(t)$, we have
\begin{equation}\label{eq:neck-fold}
 U+U_*=k(t+r),\quad E=A+2(U+U_*).
\end{equation}
The strict decrease of $k$ on $(0,L)$ gives $A(t,r)>0$ in the open
square.  Since
\[
 \rho(x)=\sum_{j=1}^{\infty}j\big[K(jT-x)-K(jT+x)\big]\quad {\rm for} \quad |x|\leqslant T,
\]
$\rho$ is strictly increasing on $[-T,T]$. Thus $U(t,r)>0$ for $r>0$.

For an even profile $v$ as in the theorem, put
\[
 q=pv^{p-1},\quad \phi=v'|_{[0,L]},\quad w=q\phi,
 \quad B=Uw,\quad B_*=U_*w.
\]
Suppose that a continuous even function $h$ and a scalar $\gamma$ satisfy
\begin{equation}\label{eq:neck-twist}
 h=K*(qh),\quad h(t+T)=h(t)-\gamma v'(t).
\end{equation}
In particular, $h$ grows at most linearly.  Splitting the convolution into
translates of $[-L,L]$ and using the parity of $v'$ and $h$ gives
\begin{equation}\label{eq:neck-lin}
 \phi=Aw,\quad h=E(qh)+\gamma B\quad{\rm on}\quad [0,L].
\end{equation}
Indeed, the contributions involving $j\gamma$ at $jT+r$ and $jT-r$ have
opposite signs, giving precisely $\gamma U(t,r)w(r)$ after summation.

\subsubsection{Three inequalities for the folded kernels}

To use the two endpoint equations we will interpolate in $t$ by
linear combinations of $k(t)$ and $k(L-t)$. Division by $k(t)$
makes these interpolants affine functions of the ratio $k(L-t)/k(t)$.
The next lemma determines the signs of the interpolation errors.

\begin{lemma}\label{lem:neck-convexity}
Assume $\sigma>1$. Let $f(t)=k(t)$, $g(t)=k(L-t)$ and $y(t)=g(t)/f(t)$.
For each $0<r<L$, the function $E(t,r)/f(t)$ is concave in the increasing
variable $y(t)$, and $U(t,r)/f(t)$ is strictly convex in $y(t)$.
Moreover, $U(t,r)/g(t)$ is strictly increasing in $t$.
\end{lemma}

\begin{proof}
We prove the inequalities for all orders $\sigma>1$ in order to use
induction.  Positive scalar multiples of the kernels are allowed in this
proof.  Put $G_\mu(t)=\e^{-\mu|t|}/(2\mu)$.  The gamma recurrence gives
$K=G_a*J$, where $J$ is a positive multiple of $K_{a+2,\sigma-1}$.
Let $F$ be the periodization of $J$ and $\widetilde F(t)=F(L-t)$.
The Gaussian mixture representation applies to every positive order,
so $F$ is positive and strictly decreasing on $(0,L)$.
Any singularities at its period lattice are integrable.
The convolution with $G_a$ gives $k\in \mathcal C^1$ and
\[
 -f''+a^2f=F,\quad -g''+a^2g=\widetilde F,\quad f'(0)=g'(0)=0 .
\]
The equations are classical in the open interval, and the first
derivatives are absolutely continuous up to the endpoints.  As for $F$,
the Gaussian mixture gives $f'<0$ and $g'>0$ on $(0,L)$, hence $y'>0$.

Write
\[
 d=-f'/f,\quad e=g'/g,\quad z=a\tanh(at),\quad M=\tanh(at)/a.
\]
Integrating against $\cosh(at)$ gives, for $0<t<L$,
\begin{align}
 d+z&=\frac{\int_0^t\cosh(ax)F(x)\,\ud x}{f(t)\cosh(at)}
       > M F/f,\nonumber\\
 0<z-e&=\frac{\int_0^t\cosh(ax)\widetilde F(x)\,\ud x}{g(t)\cosh(at)}
       < M\widetilde F/g .\label{eq:neck-compare}
\end{align}
For $H_\mu(t)=\cosh(\mu t)$ and $\mu\geqslant a$ put $x_\mu=\mu\tanh(\mu t)$.
Differentiation with respect to $y$ yields
\begin{align*}
 \frac{d^2}{dy^2}\frac{H_\mu}{f}
 &=\frac{1}{f^3(y')^3}
 \det\begin{pmatrix}f&g&H_\mu\\ f'&g'&H_\mu'\\ f''&g''&H_\mu''\end{pmatrix}
 =\frac{fgH_\mu}{f^3(y')^3}C_\mu,\\
 C_\mu&=(\mu^2-a^2)(d+e)
       +(x_\mu+d)\widetilde F/g-(x_\mu-e)F/f .
\end{align*}
By \eqref{eq:neck-compare}, $C_a>0$ and
$d+e>M(F/f-\widetilde F/g)$.  Since
\[
 0\leqslant x_\mu-z=(\mu^2-a^2)
 \frac{\int_0^t H_a(x)H_\mu(x)\,\ud x}{H_a(t)H_\mu(t)}
 \leqslant (\mu^2-a^2)M ,
\]
we obtain $C_\mu\geqslant C_a$ by considering the two signs of
$F/f-\widetilde F/g$.  Consequently $H_a/f$ and, for $\mu>a$,
both $H_\mu/f$ and $(H_\mu-H_a)/f$ are strictly convex in $y$.
Also $H_\mu/g$ is strictly increasing since $x_\mu\geqslant z>e$.

\smallskip
\noindent\emph{Orders $1<\sigma\leqslant2$.}
Here $J$ is a positive mixture of $G_\mu$ with $\mu\geqslant a+2$.
Indeed, with $\delta=\sigma-1$ the beta integral expresses $J$ as a positive
multiple of the autocorrelation of
\[
 \ind_{\{t>0\}}\e^{-(a+2)t}(1-\e^{-2t})^{\delta-1}.
\]
Expanding the last factor by the binomial theorem gives nonnegative
coefficients, so Tonelli's theorem gives the asserted mixture.
Partial fractions now give
\[
 K=\int (G_a-G_\mu)\,\ud\eta(\mu).
\]
The measure $\eta$ is the mixing measure for $J$ divided by
$\mu^2-a^2$.  It is finite since $\int_{\R}G_\mu=\mu^{-2}$,
$J\in L^1$ and $\mu\geqslant a+2$.

For $G_\mu$ the corresponding kernels are
\[
\begin{gathered}
 k_\mu(t)=\frac{\cosh(\mu(L-t))}{2\mu\sinh(\mu L)}
 \quad {\rm for} \quad 0\leqslant t\leqslant 2L,\\
 U_\mu(t,r)=k_\mu(L-t)S_\mu(r),\quad
 S_\mu(r)=\frac{\sinh(\mu r)}{\sinh(\mu L)} .
\end{gathered}
\]
The second identity follows by summing the series for $\rho$.
Since $S_\mu(r)$ decreases strictly in $\mu$ for $0<r<L$,
\[
 U(t,r)=S_a(r)g(t)+
 \int k_\mu(L-t)\big[S_a(r)-S_\mu(r)\big]\,\ud\eta(\mu).
\]
The two assertions for $U$ follow from the properties of $H_\mu$ just proved.

For $0\leqslant t<r$ put $c_r=f(r)/f(L)$.  The formula for $k_\mu$ gives
\[
 \frac{E(t,r)}{2}=c_rg(t)-
 \int (H_\mu(t)-H_a(t))\big[k_\mu(r)-c_rk_\mu(L)\big]\,\ud\eta(\mu).
\]
The second factor in the integrand is positive, since
$k_\mu(r)/k_\mu(L)=H_\mu(L-r)$ and
$c_r=g(L-r)/g(0)\leqslant H_a(L-r)$ by integration of $e<z$.
Thus $E/f$ is concave in $y$ for $t<r$.  For $t>r$ use
$E(L-t,L-r)=E(t,r)$, $y(L-t)=1/y(t)$, and the fact that
$Y\mapsto Y C(1/Y)$ is concave for any concave $C$ on the corresponding
positive interval.  The two pieces join with a common first derivative
in $y$ because $k\in \mathcal C^1$ and $y'(r)>0$.  This proves concavity on the
whole interval.

\smallskip
\noindent\emph{Induction in the order.}
For $\sigma>2$ assume the lemma for $J$.  Subscripts now indicate the
underlying convolution kernel.  Folding the two successive convolutions
gives
\begin{align*}
 E&=E_{G_a}E_J, & A&=A_{G_a}A_J,\quad
 U=E_{G_a}U_J+U_{G_a}A_J,\\
 f&=E_{G_a}f_J, &g&=E_{G_a}g_J .
\end{align*}
For the identity involving $U$, take an odd $T$-periodic function $w_0$
and set $h_0(jT+t)=-jw_0(t)$ for $-L<t<L$.  The values at endpoints
do not affect the integral.  Then $h_0$ is even and
$h_0(t+T)=h_0(t)-w_0(t)$.  Convolution with $J$ gives $U_Jw_0$
on the half-period with increment $-A_Jw_0$.  Applying $G_a$ gives
the claimed identity.

The Neumann Green kernel
\[
 E_{G_a}(t,r)=
 \frac{\cosh(a\min(t,r))\cosh(a(L-\max(t,r)))}{a\sinh(aL)}
\]
has nonnegative ordered minors of every order.  After removing positive
row and column factors, it is $\min(Y(t),Y(r))$ where
$Y(t)=\cosh(at)/\cosh(a(L-t))$ increases.  The assertion follows by
writing 
\[
 \min(u,v)=\int_0^\infty\ind_{\{x<u\}}\ind_{\{x<v\}}\,\ud x
\]
and applying the integral Cauchy--Binet formula to the nested indicators.
For increasing points, the sign of the three-column determinant
$[f_J,g_J,h_J]$ expresses convexity or concavity of $h_J/f_J$
in $g_J/f_J$.  Applying $E_{G_a}$ to all three columns preserves that
sign by the same formula.  The analogous two-column assertion preserves
monotonicity of $h_J/g_J$.
This proves the required concavity for $E$ and the weak inequalities
for $E_{G_a}U_J$.  The remaining term $U_{G_a}A_J$ is $H_a(t)$ times
a strictly positive function of $r$ in the interior.  Its contribution
is strict in both assertions for $U$, completing the induction.
\end{proof}

\subsubsection{Injectivity when the period varies}

Compare the nonvanishing result for even solutions of the linearized
problem in \cite[Lemma~2.12]{JLX}. For the construction of the
family it suffices to treat the even variations satisfying
\eqref{eq:neck-twist}. The period increment will be eliminated
using the two endpoint equations.

\begin{lemma}\label{lem:neck-linear}
Under the assumptions of \eqref{eq:neck-twist}, if $h(0)=0$, then
$h\equiv0$ and $\gamma=0$.
\end{lemma}

\begin{proof}
At $\sigma=1$, the identity $K=a^2G_a$ gives
$-h''+a^2h=a^2qh$. Both initial data at zero vanish by hypothesis
and evenness. Uniqueness gives $h=0$, and the increment identity
then gives $\gamma=0$ since $v$ is nonconstant.

For $\sigma>1$, the interpolation weights for the two functions $f,g$ are
\[
 \ell_L(t)=\frac{k(0)g(t)-k(L)f(t)}{k(0)^2-k(L)^2},\quad
 \ell_0(t)=\ell_L(L-t).
\]
Both are positive in the interior. Dividing by $f$ turns this interpolation
into ordinary linear interpolation in $y=g/f$.  By
Lemma~\ref{lem:neck-convexity}, for $0<t,r<L$,
\begin{align}
 E(t,r)&\geqslant \ell_0(t)E(0,r)+\ell_L(t)E(L,r),\nonumber\\
 U(t,r)&<\ell_0(t)U(0,r)+\ell_L(t)U(L,r).
 \label{eq:neck-chords}
\end{align}
The second inequality also holds with $U_*$ in place of $U$ by reflection.
The same lemma gives that $B/g$ is strictly increasing and $B_*/f$ is
strictly decreasing.  Set
\[
 D(t)=B(t)-\frac{f(t)}{f(0)}B(0),\quad
 D_*(t)=B_*(t)-\frac{f(t)}{f(0)}B_*(0).
\]
Then $D>0$ and $D_*<0$ on $(0,L]$.  Moreover, \eqref{eq:neck-chords}
and exact interpolation of $f$ give
\begin{equation}\label{eq:neck-D}
 D(t)<\ell_L(t)D(L),\quad D_*(t)<\ell_L(t)D_*(L)
 \quad {\rm for} \quad 0<t<L.
\end{equation}

Consider the two kernels
\[
 R_0(t,r)=E(t,r)-\frac{f(t)}{f(0)}E(0,r),\quad
 R(t,r)=R_0(t,r)-\frac{D(t)}{D(L)}R_0(L,r).
\]
We have $R_0(L,r)=2(g(r)-k(L)f(r)/k(0))\geqslant0$.
Using \eqref{eq:neck-chords} on $R_0$ and then \eqref{eq:neck-D}, we find
\[
 R(t,r)\geqslant\left(\ell_L(t)-\frac{D(t)}{D(L)}\right)R_0(L,r)\geqslant0 .
\]
The operator with kernel $R(t,r)q(r)$ is positive and compact on $C[0,L]$.
Using \eqref{eq:neck-fold}, \eqref{eq:neck-lin} and the vanishing of
$\phi$ at both endpoints, we obtain
\[
 R(q\phi)=\phi+2\left(D_*-\frac{D}{D(L)}D_*(L)\right)<\phi
 \quad {\rm for} \quad 0<t<L.
\]
Indeed $D_*(t)<\ell_L(t)D_*(L)<D(t)D_*(L)/D(L)$ by
\eqref{eq:neck-D} and $D_*(L)<0$.
Set $P h=R(qh)$. Since $P1$ vanishes at both endpoints, $P1<1$
near them. On the remaining compact interval $\phi-P\phi$ has
a positive minimum. Thus $\psi=\phi+\delta$ satisfies $P\psi<\psi$
on $[0,L]$ for all sufficiently small $\delta>0$. In the norm
$\|h/\psi\|_\infty$, positivity gives $\|P\|\leqslant\max(P\psi/\psi)<1$.
The Neumann series therefore gives a positive inverse of $I-P$.

Suppose $h(0)=0$. Subtracting $f(t)/f(0)$ times the equation at
zero in \eqref{eq:neck-lin} gives $h=R_0(qh)+\gamma D$.
Use its value at $L$ to eliminate $\gamma$. We can also eliminate
$\gamma$ directly between the original endpoint equations. These
two procedures give, respectively,
\begin{align*}
 h&=R(qh)+\frac{D}{D(L)}h(L),\\
 h(L)&=-\frac1{B(0)}\int_0^L
 \big[B(L)E(0,r)-B(0)E(L,r)\big]q(r)h(r)\,\ud r.
\end{align*}
If $h(L)\ne0$, the positivity of $(I-P)^{-1}$ and the first identity
give $h(t)$ the strict sign of $h(L)$ throughout $(0,L)$.  But
\[
 \frac{B(L)}{B(0)}>\frac{k(0)}{k(L)}
 \geqslant\frac{E(L,r)}{E(0,r)}
\]
by monotonicity of $B/g$ and $g/f$, contradicting the second identity.
Therefore $h(L)=0$, and $h$ vanishes on $[0,L]$.  Since $B>0$,
\eqref{eq:neck-lin} gives $\gamma=0$ and hence $h\equiv0$ on $\R$.
\end{proof}

\subsubsection{Local coordinates and compactness of the family}

As in \cite[Section~3.2]{JLX}, the small periodic branch bifurcates
from the constant solution in the first even Fourier mode of mean
zero. We give the reduction for all orders, including those needed
in Sec.~\ref{sec:topology}. Set
$\mathbb T=\R/\Z$, $\mathcal X=H^3_{\rm even}(\mathbb T)$,
$V(x)=v(Tx)$ and
\[
 \mathcal F(T,V)=V-\mathcal K_T(V^p),\quad
 \widehat{\mathcal K_T Z}(j)=\widehat K(2\pi j/T)\widehat Z(j).
\]
This is the rescaled equation by periodization. On compact intervals
of $T>0$ the multipliers and all their fixed-order $T$-derivatives
are $O((1+|j|)^{-2\sigma})$ by Sec.~\ref{sec:basic}.
Thus $\mathcal K_T$ is compact on $\mathcal X$ and smooth in $T$
in operator norm. The map $\mathcal F$ is smooth for positive $V$
since $H^3(\mathbb T)$ is an algebra embedded in $\mathcal C^2(\mathbb T)$.

The next lemma describes the bifurcation at the constant profile.

\begin{lemma}\label{lem:localbranch}
For $a,\sigma>0$ all nonzero periodic solutions of the equation
linearized at $1$ have least period $T_*$ given by
\eqref{eq:linearperiod}. Near $(T_*,1)$ in
$\R\times\mathcal X$, all nonconstant solutions lie on a single
smooth curve parametrized by the first cosine coefficient $d$,
\[
 V_d(x)=1+d\cos(2\pi x)+O_{H^3}(d^2),\quad T_d=T_*+O(d).
\]
For small $d\ne0$, $T_d$ is the least period in the original
variable and the two extrema are the only critical points per period.
\end{lemma}
\begin{proof}
Put $\psi(x)=\cos(2\pi x)$ and let $\Pi$ project onto $\R\psi$ in
$L^2$. Since $\widehat K$ decreases strictly from $1$ to $0$ on
the positive half-line, the frequency in \eqref{eq:linearperiod}
is unique. The linearized equation therefore admits only the frequency
pair $\pm\omega_*$ on periodic functions. In particular,
$I-p\mathcal K_{T_*}$ is invertible on the complement of $\psi$
in $\mathcal X$. For $V=1+d\psi+Z$ with $\Pi Z=0$, the implicit
function theorem applied to $(I-\Pi)\mathcal F=0$ gives a unique
smooth $Z(T,d)$ with $Z(T,0)=\partial_d Z(T,0)=0$. The remaining
equation is $d[1-p\widehat K(2\pi/T)+O(d)]=0$. The bracket is
smooth and its $T$-derivative at $(T_*,0)$ is nonzero since
$\widehat K'(\omega_*)<0$ by \eqref{eq:product}. This gives the
curve. Evenness and convergence of $(V_d-1)/d$ to $\psi$ in
$\mathcal C^2$ give exactly two simple critical points and the least period.
\end{proof}

The contact argument controls the number of crossings in each
half-period. For the interpolation we also need a lower bound on
the length of these intervals. We first prove the sharp bound for
the entire family of Theorem~\ref{thm:neck}.

The next proposition gives a sharp lower bound on the period.

\begin{proposition}\label{prop:oddperiod}
Let $a>0$ and $\sigma\geqslant1$. Every positive even solution of $v=K*v^p$
of least period $T$ that is strictly monotone on $(0,T/2)$ satisfies
$T>T_*$, where $T_*$ is given by \eqref{eq:linearperiod}.
\end{proposition}

\begin{proof}
\emph{An identity on the circle.}
Center $v$ at a maximum and set $\omega=2\pi/T$,
$u(x)=v(x/\omega)$, $F=u^p$ and $P=1/\widehat K(\omega)$.
Then $u=k*F$ on the circle of length $2\pi$, where $k$ is the
periodization of $K(\cdot/\omega)/\omega$. Integrals without limits
are over this circle. Thus $\int k=1$ and
$\int k(x)\cos x\,\ud x=1/P$. For $0<t<\pi$ put
\[
 B(t)=(1+\cos t)k(t)+(P+1)\sin t\,k'(t),\quad
 J(t)=\frac{\int \cos x\,F(x+t/2)F(x-t/2)\,\ud x}{\cos(t/2)} .
\]
Integration by parts gives 
\[
 \int_0^\pi B=\int_0^\pi (1-P\cos t)k(t)\,\ud t=0.
\]
We claim that
\[
 (P-p)\int Fu'\sin x\,\ud x
 =\int F\big(u\cos x+(P+1)u'\sin x\big)\,\ud x
 =\int_0^\pi B(t)J(t)\,\ud t .
\]
The first equality follows by integrating $(u^{p+1}\sin x)'$.
For the second, insert $u=k*F$ and symmetrize in $x,y$. The factor
multiplying $F(x)F(y)$ becomes
\[
 \tfrac12\big[(\cos x+\cos y)k(x-y)+(P+1)(\sin x-\sin y)k'(x-y)\big].
\]
Take $t=x-y\in(-\pi,\pi)$ and integrate in the midpoint $y+t/2$ over
one period. The two signs of $t$ contribute equally, giving the identity.
We show that $B$ changes sign once from positive to negative and $J$
decreases strictly. Then $\int_0^\pi BJ>0$ by subtracting the value of
$J$ at the zero of $B$. Since $u'\sin x<0$ almost everywhere, this gives
$P<p$, hence $T>T_*$ by \eqref{eq:product}. The bound is sharp since the profiles
in Lemma~\ref{lem:localbranch} have least periods $T_d\to T_*$
as $d\to0$.

\smallskip
\noindent\emph{The kernel.}
Write $f(x)=k(\pi-x)$ on $(0,\pi)$. We first show by induction in the
order that $f''/f$ is nonincreasing. At order one $f$ is proportional
to $\cosh(ax/\omega)$. For $\sigma>1$ let $g$ be defined in the same
way from $K_{a+2,\sigma-1}$. By \eqref{eq:factor},
$f''=(a/\omega)^2(f-g)$, so it suffices to show $g/f$ is nondecreasing.
Set $w=fg'-f'g$. Then $w(0)=0$ and
\[
 \frac{w'}{fg}=\frac{g''}g-\frac{a^2}{\omega^2}(1-g/f).
\]
For $1<\sigma\leqslant2$, $g$ is a positive mixture of $\cosh(\mu x/\omega)$
with $\mu\geqslant a+2$ by the proof of Lemma~\ref{lem:neck-convexity},
so $w'>0$. For $\sigma>2$ both functions satisfy Neumann conditions,
hence $w(\pi)=0$. On a component of $\{w<0\}$ the right side is
decreasing since $g''/g$ is nonincreasing by induction and $(g/f)'<0$.
This is impossible since $w$ would have to decrease and then increase
between two zeros.

For $h(x)=\cos(x/2)^{-2/(P+1)}$ we have $h'/h=\tan(x/2)/(P+1)$.
Thus $B(\pi-x)$ has the sign of $h'f-hf'$. This Wronskian vanishes
at zero and has derivative $hf(h''/h-f''/f)$. Since $h''/h$ increases
strictly, the Wronskian can only change sign from negative to positive.
Reversing the interval and using $\int_0^\pi B=0$ proves the assertion.

\smallskip
\noindent\emph{The profile.}
Write $u(x)=U(\cos x)$ and $F(x)=G(\cos x)$. Both functions of
$z=\cos x$ are smooth up to the endpoints by evenness, and $U'>0$
on $[-1,1]$ by Lemma~\ref{lem:shape}. We claim that $U'$ is
nondecreasing. By Sec.~\ref{sec:basic}, convolution by $k$ is a
mixture of circle heat flows at positive times. In the variable $z$
the heat equation and its derivative take the form
\[
 w_s=(1-z^2)w_{zz}-zw_z,\quad
 (w_z)_s=(1-z^2)(w_z)_{zz}-3z(w_z)_z-w_z.
\]
The second flow preserves positivity and monotonicity by the maximum
principle applied to $w_z$ and $w_{zz}$ (the zonal heat equations on
$\mathbb S^3$ and $\mathbb S^5$ with constant absorption). This extends
to continuous data by approximation. Denote the corresponding mixture
of the solution operators for $w_z$ by $D$. It is strictly positive and
$U'=D(G')=D(pU^{p-1}U')$.

If $C=\max_{x\leqslant y}U'(x)/U'(y)>1$, then
$H(y)=\max_{x\leqslant y}G'(x)$ satisfies $G'\leqslant H\leqslant CG'$ since $U$ increases,
with strict upper inequality at $-1$. Since $DH$ is nondecreasing, we obtain
$U'(x)\leqslant DH(x)\leqslant DH(y)<CU'(y)$ for $x\leqslant y$, contradicting the
definition of $C$. Hence $U'$
is nondecreasing and $G'=pU^{p-1}U'$ increases strictly.

\smallskip
\noindent\emph{The correlation.}
Put $r(x)=-F'(x)=\sin x\,G'(\cos x)$ on $(0,\pi)$. We have
\begin{align*}
 \cos^2(t/2)J'(t)
 &=\int \cos x\,F'(x)F(x-t)\,\ud x\\
 &=-\int_0^\pi\cos x\,r(x)\big[F(x-t)-F(x+t)\big]\,\ud x\\
 &=-\tfrac12\iint_{D_t}(\cos x+\cos y)r(x)r(y)\,\ud x\,\ud y ,
\end{align*}
where $D_t=\{(x,y)\in(0,\pi)^2:|x-y|<t<x+y<2\pi-t\}$.
The numerator $N$ of $J$ vanishes at $\pi$ by a shift by $\pi$, so $J$ is
bounded. The first equality follows since symmetry gives

\[
 N'=\int \cos(x-t/2)F'(x)F(x-t)\,\ud x
\]
and integration by parts
gives 
\[
 N=-2\int \sin(x-t/2)F'(x)F(x-t)\,\ud x.
\]
The last equality follows by integrating $r(y)$ from $|x-t|$ to
$\pi-|\pi-x-t|$ and symmetrizing.
Reflection $(x,y)\mapsto(\pi-y,\pi-x)$ preserves $D_t$ and reverses the
sign of $\cos x+\cos y$. For $x+y<\pi$ this sum is positive and
$r(x)r(y)>r(\pi-y)r(\pi-x)$ since $G'$ increases strictly. Thus $J'<0$.
\end{proof}

\begin{proof}[Proof of Theorem~\ref{thm:neck}]
By Sec.~\ref{sec:basic} every positive
periodic profile is smooth, so the choice of $\mathcal X$ imposes
no extra regularity on the even profiles.
Let $\mathcal S$ consist of the pairs $(T,V)$ solving $\mathcal F=0$ with
$V>0$ and $V'>0$ on $(0,1/2)$. Lemma~\ref{lem:shape} gives
nondegenerate extrema and shows that every positive nonconstant even
solution nondecreasing on the half-period belongs, after rescaling,
to $\mathcal S$.
Nondegeneracy makes the strict shape condition open among even profiles in
the $\mathcal C^2$ topology.  Strict monotonicity and evenness imply that there is
only one minimum modulo $T$, so $T$ is the least period.  Evaluating
$v=K*v^p$ at a minimum and at a maximum gives
$0<\min v<1<\max v$.

At a pair in $\mathcal S$ consider the derivative of
\[
 (T,V)\longmapsto \big(\mathcal F(T,V),V(0)\big)
 \quad{\rm from}\quad \R\times\mathcal X\ {\rm to}\ \mathcal X\times\R .
\]
It is Fredholm of index zero, being a compact perturbation of
$(\gamma,Z)\mapsto(Z,\gamma)$.  For a vector $(\gamma,Z)$ in its kernel
let
\[
 h(t)=Z(t/T)-\frac{\gamma}{T}\,t v'(t).
\]
Differentiating the equation in physical coordinates gives
\eqref{eq:neck-twist} and $h(0)=0$.  In detail, the residual for
$(T+\tau\gamma,V+\tau Z)$ evaluated at $t/(T+\tau\gamma)$ has zero
derivative at $\tau=0$.  Differentiation through the real-line
convolution is justified by the exponential decay of $K$ and the at
most linear growth of the derivative of the profile.
Lemma~\ref{lem:neck-linear} now yields $h=0$, $\gamma=0$, and $Z=0$.
Thus the derivative is invertible.  The implicit function theorem makes
$(T,V)\mapsto V(0)$ a local diffeomorphism on $\mathcal S$.

\smallskip
\noindent\emph{Uniform bounds on the period away from zero neck size.}
Proposition~\ref{prop:oddperiod} gives $T>T_*$ for every pair
in $\mathcal S$.

For the upper bound, suppose $T_j\to\infty$ for a sequence in $\mathcal S$
with $\min v_j\geqslant\eta>0$. Center at an extremum realizing
$\delta_j=\|v_j-1\|_\infty$ and pass to a subsequence with the
same type of extremum. Put $z_j=(v_j-1)/\delta_j$ and let $q_j$
be the secant between $v_j$ and one. Then $z_j=K*(q_j z_j)$
and $1+c\leqslant q_j\leqslant C$ uniformly. As $K'\in L^1(\R)$, a subsequence
of $v_j,z_j$ converges locally uniformly, hence so does $q_j$.
The limit $z=K*(qz)$ is even, has $|z(0)|=1$ and is monotone on
the positive half-line. Both $z$ and $q$ have limits there since
the limiting profile is monotone as well. Translation to infinity
gives $z(+\infty)=q(+\infty)z(+\infty)$, hence $z(+\infty)=0$.
Evenness and monotonicity now make $z$ one-signed. As $|z(0)|=1$,
this contradicts the observation following Lemma~\ref{lem:energy}.

The uniform derivative bounds from Sec.~\ref{sec:basic} give
precompactness in $\mathcal X$ when $T$ stays in a compact
subinterval and the minimum stays bounded below by a positive constant.
It follows that the inverse image in
$\mathcal S$ of each compact subinterval of $(0,1)$ is compact.
Indeed the periods stay in a compact subset of $(0,\infty)$, and
the limits are nonconstant by their minimum.  Their weak monotonicity
improves to strict monotonicity by the folded equation as above.

\smallskip
\noindent\emph{The number of branches near $1$.}
If $V_j(0)\to1$ in $\mathcal S$, the same period bounds give a limit
pair along a subsequence.  Its profile is constant $1$ by evaluation at a
minimum. Let $T_0$ be the limiting period. The normalized differences
$Z_j=(V_j-1)/\|V_j-1\|_{\mathcal X}$ satisfy
$Z_j=\mathcal K_{T_j}(q_j Z_j)$, where the secants $q_j$ converge to
$p$ in $\mathcal X$. Compactness and operator norm convergence of
$\mathcal K_{T_j}$ give a limit $Z$ along a subsequence with
$\|Z\|_{\mathcal X}=1$ and $Z=p\mathcal K_{T_0}Z$.
Thus $T_0=kT_*$ and $Z$ is a nonzero multiple of $\cos(2\pi kx)$
for some integer $k\geqslant1$. Monotonicity on $[0,1/2]$ forces $k=1$
and a negative coefficient. Lemma~\ref{lem:localbranch} now places
all such solutions on the branch $d<0$. Conversely, for small
negative $d$ the branch belongs to $\mathcal S$, and the derivative
of $V_d(0)$ at zero is $1$. This proves existence and uniqueness
for minima sufficiently close to one.

Finally, a proper local diffeomorphism has finite fibers of locally
constant cardinality, allowing also the value zero.  Indeed a compact
discrete fiber is finite, its points continue through disjoint local
charts, and any extra points along a sequence of nearby neck sizes
would have a limit in that fiber by properness.  Since $(0,1)$ is
connected and the cardinality near $1$ is one, it is one throughout.
\end{proof}

This concludes the construction of the Delaunay family for $\sigma\geqslant1$. We now turn to the cases in which the classification is already available.

\subsection{Cases covered by classification theorems}\label{sec:known}
In this subsection, we identify the cases of Theorem~\ref{thm:main} that follow from earlier classification theorems: the integer orders, by \cite{Koe}, and the orders $0<\sigma<1$ in dimensions $n\geqslant2$, by \cite{JLX}. We also prove the regularity and the radial monotonicity needed below order one.

\subsubsection{Integer orders}
Let $\sigma=m\in\N$. By Sec.~\ref{sec:basic} and \eqref{eq:rieszconstant},
$U=d_{n,m}^{-1/(p-1)}u$ is a positive classical solution of the
polyharmonic equation, and the lower bound makes its singularity
nonremovable. By \cite[Theorem~1.1]{Koe}, its cylindrical profile
is constant or, after translation, even and strictly increasing on
a half-period. Multiplication by a positive constant preserves
these properties. The only positive constant in \eqref{eq:cyl} is
$1$. In the other case Lemma~\ref{lem:shape} and
Theorem~\ref{thm:neck} identify the profile uniquely by its minimum.

\subsubsection{Regularity and radial monotonicity below order one}\label{sec:move1}
Assume $0<\sigma<1$ and $n>2\sigma$. We will also use the following
lemma in dimension one.

\begin{lemma}\label{lem:smallmove}
Every solution of \eqref{eq:cyl} bounded above and away from zero
satisfies $|\log v(t)-\log v(s)|\leqslant a|t-s|$. It is continuously
differentiable with $|v'|<av$.
\end{lemma}
\begin{proof}
The inverse transform $u$ and its Kelvin transform
$u^\#(x)=|x|^{-2a}u(x/|x|^2)$ satisfy the same integral equation
and two-sided bounds, by inversion and $a(p+1)=n$. Each is
continuous off zero, blows up at zero and belongs to
$L^p_{\rm loc}(\R^n)$ since $ap=b<n$. By the global symmetry
theorem of Du and Yang \cite[Theorem~1.8]{DY},
both are nonincreasing in the radius. As their normalized profiles
are $v(t)$ and $v(-t)$, this proves the logarithmic bound.
Hence $v$ is Lipschitz and $v'=K*(pv^{p-1}v')$ weakly.
The right side is continuous by translation continuity of $K$ in $L^1(\R)$.

Fix a unit vector $e$ and $s>0$. Write $y^s$ for the reflection
of $y$ across the hyperplane $y\cdot e=s$.
In fact $u'(s)<0$. Reflect $u$ across the plane through $se$
normal to $e$ and compare $(s-h)e,(s+h)e$ for $0<h<s$. The
difference $u(s-h)-u(s+h)$ is an integral over $y\cdot e<s$ of
nonnegative products by radial monotonicity. On a small closed ball
of positive volume close to, but avoiding, zero, $u(y)^p-u(y^s)^p$
has a strictly positive lower bound by the singularity. On this
ball the kernel difference divided by $2h$ tends uniformly to
$2a(s-y\cdot e)|se-y|^{-2a-2}>0$. This proves strict negativity.
The same argument for the Kelvin transform gives $su'(s)>-2au(s)$.
Returning to $v$ proves the assertion.
\end{proof}

In particular, all these profiles are smooth. For a family with a
common positive lower bound, \eqref{eq:harnack} follows by integration
and gives a common upper bound. Let $C_0$ bound $pv^{p-1}$.
Split $K=K_0+K_1$ by a smooth cutoff at zero so small that
$C_0\|K_0\|_1<1/2$. All derivatives of $K_1$ are integrable.
If the derivatives through order $j\geqslant1$ are continuous
and bounded, differentiation gives
$v^{(j)}=K*(pv^{p-1}v^{(j)}+f_j)$ where $f_j$ has bounded
first derivative. Apply difference quotients, differentiating
the $K_1$ convolution on the kernel and absorbing the term with
the difference quotient of $v^{(j)}$ against $K_0$. This gives
a Lipschitz bound on $v^{(j)}$ and the equation for its weak
derivative again gives continuity. In particular, families with
common positive lower bound are precompact in $\mathcal C^j_{\rm loc}$
for every $j$.

\subsubsection{Fractional orders below one in dimensions at least two}\label{sec:jlxcase}
For $n\geqslant2$ and $0<\sigma<1$ we apply \cite[Theorem~1.1]{JLX}.
To match the two normalizations, set
\[
 \Theta(\xi)=2^{2\sigma}
 \frac{|\Gamma((b+\ii\xi)/2)|^2}{|\Gamma((a+\ii\xi)/2)|^2},
 \quad \kappa=\Gamma(b)/\Gamma(a),\quad
 w_c=(\Theta(0)/\kappa)^{1/(p-1)} .
\]
By \eqref{eq:product}, $k(\xi)=\Theta(0)/\Theta(\xi)$. Thus
$w(t)=w_cv(-t)$ satisfies $\Theta(D_t)w=\kappa w^p$ in tempered
distributions. The converse follows by the reciprocal multiplier.
Both operations are justified by the gamma quotient estimates.
These are the variable and the normalization in \cite[(1.4)--(1.5), (2.2)]{JLX}.
The lower bound on $v$ excludes the bubble, which tends to zero at
both ends. The cited theorem leaves the constant $w_c$ and one
periodic orbit for each minimum in $(0,w_c)$. Its even representative
decreases strictly from the maximum to the minimum over a half-period.
Translating the minimum to zero and dividing by $w_c$ gives exactly one orbit for
each $\varepsilon\in(0,1)$. Lemma~\ref{lem:shape} gives the strict
derivative and the signs at the endpoints. The converse follows from
the reciprocal multiplier and Lemma~\ref{lem:smallmove}.
Theorem~1.1 of \cite{JLX} also gives uniform convergence to $1$ and the limiting period $2\pi/\omega_*$ as the
minimum tends to one, since its frequency solves
$\Theta(\omega_*)=p\Theta(0)$.

This completes the reduction and the cases covered by the literature. In the next section, we turn to the first rigidity argument.

\section{Weighted rigidity: the case $1<\sigma<4$ or $a\leqslant3$}\label{sec:weighted}
This section is devoted to the proof of the classification for noninteger $1<\sigma<4$, for noninteger $\sigma>4$ with $a\leqslant3$, and in dimension one. Initially, we show that a one-sided inverse of the linearized operator on an exponentially weighted space yields reflection symmetry and periodicity. Next, we verify the existence of this inverse by Fourier multiplier estimates. Finally, we treat the one-dimensional equation.

\subsection{From one-sided invertibility to reflection symmetry}\label{sec:topology}

We follow the argument of Jin, Liao and Xiong
\cite[Sections~2--3]{JLX} from the dimension of the space of
variations to local rigidity and then to periodicity. To implement
it for the convolution equation we will need both a substitute for
the Wronskian of the extension problem and a way to prove its
nondegeneracy.

We give a single argument for integrable kernels, including those
singular at the origin. The leading exponential is kept as a separate
unknown. The remainder then acts by convolution even in the larger
space in which the two independent variations are defined.

The next proposition is the one-sided invertibility criterion.

\begin{proposition}\label{prop:weightclass}
Fix $n\geqslant1$ and $0<\sigma<n/2$. Consider positive profiles with
$0<\inf v\leqslant\sup v<\infty$. Let $Q_0$ be a common upper bound
for $pv^{p-1}$ on this class. For $q=0$ and all positive $\mathcal C^1$
functions with $q\leqslant Q_0$ and $|q'|\leqslant2\sigma q$, suppose that
both operators
\begin{equation}\label{eq:invert}\tag{$\mathcal I_\lambda$}
 I-k(D_t\pm\ii\lambda)q:L^2(\R)\longrightarrow L^2(\R),
 \quad D_t=-\ii\partial_t ,
\end{equation}
are invertible for some common $a<\lambda<a+2$, with inverse
norms bounded uniformly in $q$. Then the only profile in this class
of energy $\cE_c$ is $1$. All other profiles are periodic, with
exactly one translation orbit for each $E\in(\cE_c,0)$ and no
other energies. Each orbit has an even representative strictly
increasing from its minimum at zero to its maximum at half its
least period. Both extrema are nondegenerate. The least period
and the centered unit-period profile depend smoothly on energy.
\end{proposition}

Here $k$ denotes the meromorphic continuation of \eqref{eq:product}
and $q$ acts by multiplication before the Fourier multiplier.
For $\sigma\geqslant1$ we use $Q_0=Q$ from Lemma~\ref{lem:Q}.
For $\sigma<1$ the bound \eqref{eq:harnack} follows from
Lemma~\ref{lem:smallmove} and integration. In either case, all
secant slopes of the profiles, the linearized coefficients and their
multiples by numbers in $[0,1]$ belong to the stated class, since
$a(p-1)=2\sigma$.

\begin{proof}
\emph{Compactness at negative energies.}
By Secs.~\ref{sec:basic} and \ref{sec:move1}, families with
a common positive lower bound are locally smoothly precompact.
For $j\geqslant0$ and $0<|x|\leqslant1$ we also have
\begin{equation}\label{eq:kernel-derivative}
 |x|^j |K^{(j)}(x)|\leqslant C_j K(x).
\end{equation}
Indeed the same bound holds under the angular integral
\eqref{eq:cyl}, since $|x|^j|\partial_x^j(\cosh x-\omega_1)|
\leqslant C_j(\cosh x-\omega_1)$. Thus $xK'(x)$ is locally integrable,
even when $K'$ is not.
The integral \eqref{eq:energy} converges since
$\int_0^\infty r|K'(r)|\,\ud r<\infty$. To differentiate it, first
restrict the double integral to $r-s>\delta$. The derivative
is 
\[
 v(t)^p\int_{|t-s|>\delta} K'(t-s)v(s)^p\,\ud s.
\]
Oddness cancels the constant $v(t)^p$ in this last integral.
Integration by parts gives the limit $v(t)^p v'(t)$ locally
uniformly. The boundary error is $O(\delta K(\delta))=o(1)$
because $K$ is decreasing and integrable on the positive half-line.
Thus $\cE$ is conserved. As in the first part of the proof of
Lemma~\ref{lem:energy}, positivity gives
\[
 \cE(v)\leqslant -\frac{p-1}{2(p+1)}(\inf v)^{p+1}<0 .
\]
Energy is continuous under local uniform convergence of uniformly
bounded profiles by dominated convergence. Any sequence whose
infima tend to zero converges to zero on compact sets after centering
at approximate minima, by the logarithmic bound. Its energies must
therefore tend to zero. It follows that the profiles with energies
in any closed bounded interval below zero form a compact set in
$\mathcal C^1_{\rm loc}$. The equation passes to limits by dominated
convergence.

\subsubsection{The two-dimensional space of variations}

Separate the first term in the tail expansion of Sec.~\ref{sec:basic},
\begin{equation}\label{eq:tailweight}
 K=C\e^{-a|\cdot|}+R,\quad \mu=2aC>0,\quad L=-\partial_t^2+a^2 .
\end{equation}
Both $R$ and $R'$ decay at rate $a+2$ at infinity.
At zero we use only $R\in L^1_{\rm loc}(\R)$ and $xR'(x)\in L^1_{\rm loc}(\R)$,
where $R'$ is taken off zero.
For a positive weight $w$, let $Y_w$ and $X_w$ be the real spaces with norms
$\|wf\|_2$ and $\sum_{j=0}^2\|wf^{(j)}\|_2$, respectively, with derivatives
taken in the distributional sense. Write $Y_\pm=Y_{w_\pm}$ and
$X_\pm=X_{w_\pm}$ for $w_\pm(t)=\e^{\pm\lambda|t|}$.
For these two weights and the one-sided weights $w(t)=\e^{\pm\lambda t}$,
we have $w(t)/w(s)\leqslant\e^{\lambda|t-s|}$. Thus
convolution with $R$ is bounded on each $Y_w$. Define
\[
 \begin{aligned}
 \mathcal A_q(B,z)&=(LB-\mu z,\ z-q(B+R*z)),\\
 \mathcal A_q^\dagger(D,u)&=(LD-\mu qu,\ u-D-R*(qu)).
 \end{aligned}
\]
The maps act from $X_w\times Y_w$ to $Y_w\times Y_w$.
The second is the formal adjoint of the first for the pairing
$\int (BD+\mu zu)$. For the one-sided weight $\e^{\nu t}$
with $\nu=\pm\lambda$, put $l_\nu(\xi)=(\xi+\ii\nu)^2+a^2$.
Analytic continuation gives
\[
 \widehat R(\xi+\ii\nu)+\mu/l_\nu(\xi)=k(\xi+\ii\nu).
\]
After conjugation, solving the first component for $B$ or $D$
reduces the second to inversion of $I-qk(D_t+\ii\nu)$ or
$I-k(D_t+\ii\nu)q$, respectively. Both inverses are uniformly
bounded by hypothesis and
$(I-BA)^{-1}=I+B(I-AB)^{-1}A$. Thus the
two systems have uniform one-sided inverses.

Both systems are onto for the weight $w_-=\e^{-\lambda|t|}$ by
splitting the data on the two half-lines and using the inverses with
weights $\e^{-\lambda t}$ on the positive half-line and $\e^{\lambda t}$
on the negative half-line, then adding the results. To check compactness,
let $\chi$ be a smooth cutoff equal to zero on $(-\infty,-1)$
and one on $(1,\infty)$.
The commutator $[L,\chi]$ is compact from $X_-$ to $Y_+$.
The commutator $[\chi,R*]$ is compact from $Y_-$ to $Y_+$.
Indeed on its support $|s|+|t|\leqslant |s-t|+2$. Approximate $R$ in
$L^1(\e^{\lambda|x|}\,\ud x)$ by smooth compactly supported kernels.
Young's inequality gives convergence in operator norm and each
approximating commutator has kernel supported in a bounded square.
Applying the two one-sided estimates after cutting off by $\chi$
and $1-\chi$ gives, for $X=(B,z)$,
\[
 \|X\|_{X_-\times Y_-}
 \leqslant C_1\left(\|\mathcal A_q X\|_{Y_-\times Y_-}
  +\|[L,\chi]B\|_{Y_+}+\|[\chi,R*]z\|_{Y_+}\right).
\]
For the adjoint replace $z$ in the last commutator by $qu$.
Compactness of the terms on the right for a bounded sequence
of null vectors implies norm compactness of the unit ball in
each kernel, hence finite dimension. Both maps are onto throughout
the homotopy $q\mapsto sq$, $0\leqslant s\leqslant1$. Their indices equal two
at $s=0$, since $LB=0$ has precisely the two modes $\e^{\pm at}$
and $z=0$ in the first system, while $LD=0$ and $u=D$ in the
adjoint system. Thus both kernels have dimension two. Furthermore if $q_j\to q$ locally uniformly, a sequence
of unit kernel vectors of $\mathcal A_{q_j}$ has a strongly
convergent subsequence in $X_-\times Y_-$. Indeed its weak
limit solves the limiting system, multiplication by $q_j-q$
tends strongly to zero on each fixed element of $Y_-$, and the
estimate just proved applies to the difference from that limit.

On the kernel set $h=B+R*z$, so $z=qh$. A nonzero kernel vector
gives $h\ne0$. We record that for a sequence of normalized
differences of profiles this convergence implies, after extraction,
$\mathcal C^1_{\rm loc}$ convergence of $h$. Write
$\|f\|_{\infty,-}=\|w_-f\|_\infty$. First
$\|B\|_{\infty,-}+\|B'\|_{\infty,-}$ is bounded by local Sobolev
embedding on unit intervals. Take $R_0=\chi_0R$ with a smooth cutoff
equal to one near zero and supported so close to zero that
$Q_0\|R_0/w_-\|_1<1/2$, and put $R_1=R-R_0$.
Since $R_1/w_-$ and $R_1'/w_-$ belong to $L^1(\R)\cap L^2(\R)$, the identity
$h=B+R_0*(qh)+R_1*z$ bounds $\|h\|_{\infty,-}$ by absorption.
From
\[
 h'=B'+R_0*(q'h+qh')+R_1'*z
\]
the same argument gives the derivative bound. These suprema are
finite before absorption for each individual difference. Local
equicontinuity of the derivatives follows from local compactness
of $B'$ and translation continuity of the kernels in weighted
$L^1$. The local limit is identified by convergence in $Y_-$.

\subsubsection{The alternating form and the energy variation}
Denote the components for $h$ by $B_h,z_h$. The adjoint kernel
consists exactly of $(B_h,h)$, by substituting $z_h=qh$ in
the two systems. Define
\[
 \begin{aligned}
 \Omega_t(h,g)={}&B_h(t)B_g'(t)-B_h'(t)B_g(t)\\
 &+\mu\int_{s<t<r} R(s-r)
 \big[z_h(s)z_g(r)-z_g(s)z_h(r)\big]\,\ud s\,\ud r .
 \end{aligned}
\]
On $s<t<r$ we have $|s|+|r|\leqslant r-s+2|t|$, so weighted Young's
inequality gives absolute convergence.
Taking differences of the integrals at two cuts, or differentiating
almost everywhere by Fubini, gives
$\Omega_t'=\mu(z_hg-hz_g)=0$. More explicitly, the double
integral is locally absolutely continuous because its boundary
terms are products of locally square integrable functions. The
cutoff identity is
\[
 \left\langle\mathcal A_q(\chi B_h,\chi z_h),(B_g,g)\right\rangle
 =\Omega(h,g).
\]
Indeed the two contributions are $\int B_g[L,\chi]B_h$ and
$\mu\int z_g[\chi,R*]z_h$. Integration by parts and
$\chi(r)-\chi(s)=\int_s^r\chi'(t)\,\ud t$ give $\int\chi'\Omega_t$.
If the left side vanishes for every $g$, the data
$F=\mathcal A_q(\chi B_h,\chi z_h)\in Y_+\times Y_+$ annihilate
the adjoint kernel. The onto property and open mapping theorem
make $\mathcal A_q^\dagger Z\mapsto\langle F,Z\rangle$ a bounded
functional on $Y_-\times Y_-$. Its representative $X$ belongs
to $Y_+\times Y_+$ and satisfies $\mathcal A_qX=F$ in
distributions. The first component gives $X\in X_+\times Y_+$
by local second derivative estimates on unit intervals. The
inverse for $\e^{-\lambda t}$ now gives
$(\chi B_h,\chi z_h)=X\in X_+\times Y_+$. Since the complementary
part $(1-\chi)(B_h,z_h)$ belongs to the spaces with weight
$\e^{\lambda t}$, the full pair belongs to these spaces. Injectivity
there gives $h=0$. This proves nondegeneracy.

A difference $h=v_1-v_2$ with secant $q$ gives a kernel vector
by $z_h=qh$ and $B_h=C\e^{-a|\cdot|}*z_h=h-R*z_h$.
The same holds for Jacobi fields of at most linear growth, that is,
solutions of $h=K*(qh)$ with $q=pv^{p-1}$ and $h(t)=O(1+|t|)$.
In particular the translation mode $v'$ belongs to the space.
For this linearization put $y=v^p$ and $B=v-R*y$. Since

\[
 B(t)\pm B'(t)/a=2C\int_0^\infty\e^{-as}y(t\pm s)\,\ud s,
\]
we obtain
\begin{equation}\label{eq:weightenergy}
 \mathcal E(v)=F(v(t))-\frac a{4C}\bigl(B(t)^2-B'(t)^2/a^2\bigr)
 -\int_{s<t<r}R'(s-r)y(s)y(r)\,\ud s\,\ud r .
\end{equation}
For such a Jacobi field or a limit of normalized differences at $v$,
denote by $d\cE_v(h)$ the variation of the right side of
\eqref{eq:weightenergy} in the variables $(v,y,B)$ along $(h,z_h,B_h)$.
This definition does not require $K*(qh)$ to converge for the limit.
We claim that
\begin{equation}\label{eq:weightvariation}
 d\cE_v(h)=-\Omega(h,v')/\mu .
\end{equation}
Indeed $B_{v'}=B'$, $z_{v'}=y'$ and $B''=a^2B-\mu y$.
Integration by parts in the double integral defining $\Omega(h,v')$
gives, before multiplication by $\mu$,
\[
 -y(t)(R*z_h)(t)
 +\int_{s<t<r}R'(s-r)\bigl[z_h(s)y(r)+y(s)z_h(r)\bigr]\,\ud s\,\ud r .
\]
This yields \eqref{eq:weightvariation}. One can integrate $R(s-r)y'(r)$ first in $r$
for each $s<t$ and treat the other summand in reverse order.
The resulting boundary integrals involve $R\in L^1_{\rm loc}(\R)$.
The differentiated double integral is absolutely convergent since
$\int_0^\infty x\e^{\lambda x}|R'(x)|\,\ud x<\infty$ and
$|z_h(s)|\leqslant C\e^{\lambda|s|}$.
For normalized differences the quotient of the energies tends
to this same variation. Indeed normalize by the $X_-\times Y_-$
norm of the difference vector and pass to the limit in
\eqref{eq:weightenergy}, using local $\mathcal C^1$ convergence for $B_h,h$
and the preceding integrable bound for the integral.

\subsubsection{Local uniqueness and periodicity}

We give the local uniqueness argument of \cite[Proposition~3.4]{JLX}
in the present setting. It is here that we need the compactness
statement for differences with varying secant slopes.

At any nonconstant profile, nondegeneracy and dimension two imply
that a variation of either type with zero energy derivative is a
multiple of $v'$. Consequently two sufficiently close profiles
near $v$ with the same energy are translates. To see this,
first impose the condition that both have value $v(t_0)$ at a
fixed point with $v'(t_0)\ne0$, using small translations.
If there were distinct pairs converging to $v$, the normalized
differences would have a nonzero limit proportional to $v'$ but
vanishing at $t_0$. This proves the assertion.

At $v=1$ the two independent modes
$\cos(\omega_*t),\sin(\omega_*t)$ with $p k(\omega_*)=1$
span the kernel. Thus two profiles sufficiently close to $1$ in
$\mathcal C^1_{\rm loc}$ with the same value and derivative at zero coincide,
by the same normalized difference argument. We next show that all
profiles in a neighborhood of $1$ come from the small periodic
branch and its translates.

For $d>0$ use the branch in Lemma~\ref{lem:localbranch}.
Parametrize a punctured disk by
$(X,Y)=(d\cos(2\pi\theta),-d\sin(2\pi\theta))$. The map
\[
 (X,Y)\mapsto
 \big(V_d(\theta)-1,T_d^{-1}V_d'(\theta)\big)
 =(X,\omega_*Y)+O(d^2)
\]
extends continuously at the origin. Its image on every sufficiently
small closed disk contains a neighborhood of zero, by the degree
of the displayed linear map and the straight-line homotopy on the
boundary. All these translates are close to $1$ in $\mathcal C^1_{\rm loc}$
when the disk is small. The two-data uniqueness just proved now
gives the claim.

For a nonconstant profile, take a sequence of translates going
to positive infinity with a convergent subsequence. If its limit
is $1$, a sufficiently late translate lies on the periodic branch.
If the limit is nonconstant, the translates eventually coincide
with the limit up to small translations by local uniqueness at
fixed energy. Taking two such translates with sufficiently different
parameters again gives a nonzero period.

\subsubsection{Continuation in energy and counting the orbits}

We now count all translation orbits at fixed energy, as in
\cite[Propositions~3.11--3.12]{JLX}. The count in
Sec.~\ref{sec:neck} applied only to even profiles monotone on a
half-period. Here we must allow arbitrary periodic variations.
We fix the translation by an orthogonality condition and introduce
one scalar unknown in the direction of the translation mode.

For a nonconstant periodic profile $v$ of least period $T$, let $V(x)=v(Tx)$, and let
$\mathbb T=\R/\Z$. Denote by $\mathcal K_S$ the convolution operator
on $\mathbb T$ with symbol $k(2\pi j/S)$. For $u(t)=U(t/S)$,
write $\mathcal E(u;0)$ for the original energy expression evaluated at
$t=0$, even when $u$ does not solve the equation. For a parameter $E$,
we seek $(U,S,\beta)\in H^3(\mathbb T)\times(0,\infty)\times\R$
satisfying
\[
 \begin{cases}
 U-\mathcal K_S U^p-\beta V'=0,\\
 \displaystyle\int_{\mathbb T}(U-V)V'=0,\\
 \mathcal E(u;0)=E.
 \end{cases}
\]
Near $(V,T,0)$ we have $U>0$ and the map is smooth.
For the energy change both variables in the double integral by
the factor $S$ so that the profiles stay fixed. Near zero, each
$S$-derivative of $S^2 K'(Sx)$ is bounded by
$C_j |x|^{-1}K(S_0x)$ for $S$ in a compact interval with left
endpoint $S_0>0$, by \eqref{eq:kernel-derivative} and monotonicity.
This bound is integrable across the cut. At infinity we have
exponential decay. The periodic convolution is compact on $H^3(\mathbb T)$
and depends smoothly on $S$ in operator norm by the differentiated
symbol estimates. The derivative in the unknowns is therefore
Fredholm of index zero, with two extra variables and two scalar
equations.

By periodic integration and evenness of the kernel,
\[
 \int_{\mathbb T}(U-\mathcal K_SU^p)(U^p)'=0 .
\]
As $\int_{\mathbb T}V'(V^p)'>0$, all nearby solutions have $\beta=0$.
Differentiating the identity at the base point also shows that the
$\beta$ component of each vector in the linearized kernel vanishes.
For such a vector $(Z,\tau,0)$, differentiation at fixed $t$ gives
\[
 h(t)=Z(t/T)-\frac{\tau}{T}t v'(t),\quad
 h=K*(pv^{p-1}h),\quad d\mathcal E_v(h)=0 .
\]
Thus $h$ is a multiple of $v'$ by \eqref{eq:weightvariation}
and nondegeneracy of $\Omega$ on the two-dimensional space.
Since $h(t+T)=h(t)-\tau v'(t)$ we have $\tau=0$, and the phase
condition then gives $Z=0$. The implicit function theorem yields
smooth local continuation in energy. The periods stay least.
Otherwise unit-period profiles converging to $V$ would have
periods $1/j$ for integers $j\geqslant2$. Bounded $j$ would give $V$
a smaller period along a subsequence, and $j\to\infty$ would force
$V$ to be constant.

The infimum of energy is finite by the uniform profile bound,
is at most $\cE_c<0$, and is attained by compactness below zero.
A nonconstant minimizer is impossible by continuation. Thus $1$
is the unique minimizer. Along the small branch $d>0$ the energy
derivative cannot vanish. Otherwise the derivative at fixed $t$
would be a multiple of the odd translation mode and also even,
hence zero. The period difference would give $T_d'=0$, contrary
to variation of the first cosine coefficient. Energy therefore
increases strictly from $\cE_c$ near $d=0$. By compactness and
local exhaustion near $1$, there is exactly one orbit for each
energy just above $\cE_c$.

For any $E\in(\cE_c,0)$ the number of orbits is finite by compactness
of the level set and local uniqueness up to translation. This number
is locally constant. In fact the finitely many orbits are disjoint
compact sets, and their local continuations stay in disjoint
neighborhoods because the unit-period profiles and periods vary
continuously. Any additional orbits at energies tending to $E$
would have representatives converging to the level $E$, contradicting
local uniqueness when compared with the corresponding continuation.
The same compactness argument covers an empty level. Connectedness
therefore gives exactly one orbit throughout $(\cE_c,0)$.

\emph{Extrema.}
The property of being even and increasing on a half-period after
centering at a minimum propagates along the family.
For closedness use convergence on the unit circle after centering
at minima and apply Lemma~\ref{lem:shape}. For openness use an
even base profile in the continuation equations. Reflection preserves
the phase condition and the energy, so uniqueness makes nearby
profiles even.
Nondegeneracy and $\mathcal C^2$ convergence preserve monotonicity.
The property holds on the small branch, so it holds everywhere.
Centering at either extremum now gives a smooth local choice
by the same phase condition.
\end{proof}

It remains to verify the hypothesis \eqref{eq:invert} of Proposition~\ref{prop:weightclass}, which is the purpose of the next subsection.

\subsection{Verification of the one-sided inverse}\label{sec:weights}

We first give a criterion valid for every $\sigma>0$. We apply it
with $Q_0=Q$ for $1\leqslant\sigma\leqslant4$ and for $\sigma>4$ with $0<a\leqslant3$.
Sec.~\ref{sec:below} uses the same criterion
in dimension one.
Finite decimals in inequalities and tables denote exact rationals.

\subsubsection{A sufficient multiplier bound}

The hypothesis in \eqref{eq:invert} concerns variable coefficients.
A pointwise lower bound for the modulus of a symbol with constant
$q$ would therefore be insufficient. The following real-part estimate
will be combined with a bound on the ratios $q(t)/q(r)$.

\begin{lemma}\label{lem:shift}
Let $Q_0>0$ and take the coefficients $q$ of
Proposition~\ref{prop:weightclass}. Suppose $0\leqslant d<1$ and $|c|<1$ satisfy
\begin{equation}\label{eq:phasebound}\tag{$\mathcal M_{c,d}$}
 \sup_{\xi\in\R\setminus\{0\}}
 Q_0\operatorname{Re}\!\left[
 (1+\ii c\xi/\sigma)\, k(\xi+\ii(a+2d))\right]<1-|c| .
\end{equation}
Then \eqref{eq:invert} holds uniformly for some $a<\lambda<a+2$,
with $\lambda=a+2d$ if $d>0$.
\end{lemma}
\begin{proof}
If $d>0$ set $\lambda=a+2d$. If $d=0$, move the line to
$\lambda=a+\epsilon$ with $\epsilon>0$ sufficiently small.
To justify this, the expansion at the leading pole from
\eqref{eq:tailweight} is
\[
 Q_0 k(\xi+\ii(a+\epsilon))
 =\frac{Q_0 C}{-\epsilon+\ii\xi}+G(\xi+\ii\epsilon),
\]
where $G$ is analytic near zero and $C>0$. After multiplication
by $1+\ii c\xi/\sigma$ the real part of the singular term is
\[
 Q_0 C\,\frac{-\epsilon+c\xi^2/\sigma}{\epsilon^2+\xi^2}
 \leqslant Q_0 Cc/\sigma .
\]
Here $\epsilon$ is small enough that $1+c\epsilon/\sigma>0$.
The bound is attained at $\epsilon=0$ for $\xi\ne0$.
The regular part is continuous, and the real parts decay uniformly
at infinity. Indeed, integrating $k'$ along a vertical segment from
the real axis gives
$\operatorname{Im} k(\xi+\ii\lambda)=O(|\xi|^{-1-2\sigma})$
for bounded $\lambda$ as $|\xi|\to\infty$. Thus the strict margin
persists on the new line.

Write $K_\lambda=k(D_t+\ii\lambda)$ and let $M_N$ have symbol
\[
 m_N(\xi)=1+\frac{\ii c\xi/\sigma}{1+\xi^2/N^2}.
\]
For sufficiently large $N>\sigma$ we have
\begin{equation}\label{eq:regshift}
 Q_0\sup_\xi \operatorname{Re}\big[m_N(\xi)k(\xi+\ii\lambda)\big]
 <1-\frac{|c|N^2}{N^2-\sigma^2}.
\end{equation}
Indeed the real parts converge uniformly by the same tail estimate.
We show that \eqref{eq:regshift} for any one $N>\sigma$ suffices.
For positive $q$ define
$T=\sqrt q\, M_N q^{-1/2}$ by its kernel, namely the identity plus
the kernel
\[
 -\frac{cN^2}{2\sigma}\sgn(t-r)\e^{-N|t-r|}
       \sqrt{\frac{q(t)}{q(r)}} .
\]
This is a uniformly bounded operator by $|(\log q)'|\leqslant2\sigma$.
The symmetric part of the added kernel is bounded in absolute value
by $(|c|N^2/(2\sigma))\e^{-N|t-r|}\sinh(\sigma|t-r|)$, whose integral
in either variable is $|c|N^2/(N^2-\sigma^2)$. Therefore
\[
 \operatorname{Re}\langle Tf,f\rangle
 \geqslant \big(1-|c|N^2/(N^2-\sigma^2)\big)\|f\|_2^2.
\]
The factor is positive by \eqref{eq:regshift} and decay at infinity. Also
\[
 T(I-\sqrt q\,K_\lambda\sqrt q)
 =T-\sqrt q\, M_N K_\lambda\sqrt q ,
\]
because $T\sqrt q=\sqrt q\, M_N$ on $L^2(\R)$ by the kernel formula.
By Plancherel and \eqref{eq:regshift}, the left side is uniformly
coercive. Here the supremum in \eqref{eq:regshift} is nonnegative
by decay at infinity. Both coercive operators are invertible on $L^2(\R)$
by the Hilbert space coercivity theorem. This proves uniform
invertibility of $I-\sqrt q\,K_\lambda\sqrt q$. Finally
\[
 (I-K_\lambda q)^{-1}
 =I+K_\lambda\sqrt q\,(I-\sqrt q\,K_\lambda\sqrt q)^{-1}\sqrt q .
\]
No inverse power of $\inf q$ occurs. Reflection of $t$ and of $q$ gives
the other sign of the shift. The case $q=0$ is immediate.
\end{proof}

\subsubsection{Phase and modulus on a parameter rectangle}

For the next estimates take $Q_0=Q$ and $0\leqslant c<1$.
By conjugation symmetry we need only $\xi=2y>0$. The gamma duplication
formula and \eqref{eq:Q} give
\begin{equation}\label{eq:gphase}
 Q k(\xi+\ii(a+2d))=
 \frac{\Gamma(b+1)}{4^\sigma\Gamma(a+1)}
 \frac{\Gamma(-d+\ii y)\Gamma(a+d-\ii y)}
 {\Gamma(\sigma-d+\ii y)\Gamma(a+d+\sigma-\ii y)} .
\end{equation}
For fixed $y,c,d$ let $\theta(a,\sigma)$ denote the negative argument
of \eqref{eq:gphase} minus $\arctan(2cy/\sigma)$. Choose the continuous
branch that at integer orders $j$ satisfies the first line below.
For integers $m\geqslant1$, $m\leqslant\sigma\leqslant m+1$, $0\leqslant d<1$
and $0<\alpha\leqslant a\leqslant\beta$, we have
\begin{equation}\label{eq:theta}
 \begin{aligned}
 \theta(a,j)&=\sum_{\ell=0}^{j-1}
 \left(\arctan\frac{a+\ell+d}{y}-\arctan\frac{\ell-d}{y}\right)
 -\arctan\frac{2cy}{j},\\
 -\pi/2&<\theta(\alpha,m)\leqslant\theta(a,\sigma)\leqslant\theta(\beta,m+1).
 \end{aligned}
\end{equation}
The first line follows by the gamma recurrence with the principal
arguments of $\ell-d+\ii y$ and $a+\ell+d-\ii y$. Consecutive values are
consistent under continuation because the analytic logarithm of gamma
on the right half-plane, real on the positive axis, satisfies the
recurrence with the principal logarithm. For monotonicity in $\sigma$
the derivative of the negative argument before the arctangent correction
is, by the digamma series,
\[
 \sum_{\ell=0}^{\infty}\left(\frac{y}{(\sigma+\ell-d)^2+y^2}
 -\frac{y}{(a+\sigma+\ell+d)^2+y^2}\right)>0 .
\]
The correction is nondecreasing as well. At integer orders each
difference in the sum in \eqref{eq:theta} is positive and increasing
in $a$, proving the bounds.

For the modulus we will use, for $x>0$, $u>1$ and $0\leqslant r\leqslant1$,
\begin{equation}\label{eq:boxbound}
 \frac{\Gamma(x+2r)}{\Gamma(x)}\leqslant[x(x+1)]^r,\quad
 \left|\frac{\Gamma(u+\ii y)}{\Gamma(u+r+\ii y)}\right|
 \leqslant\frac{\Gamma(u)}{\Gamma(u+r)}\leqslant(u-1)^{-r}.
\end{equation}
These follow from log-convexity, the beta integral and
$\psi(u)\geqslant\log(u-1)$ by convexity of $\log\Gamma$ and its recurrence.
The last two bounds hold for all $r\geqslant0$.

\subsubsection{Integer shifts for small values of the decay exponent}
\label{sec:small-a}

We first prove \eqref{eq:phasebound} for every $\sigma\geqslant4$ and $0<a\leqslant3$.
Take $c=0$, $m=\lfloor\sigma\rfloor$, and choose
\[
 L=\begin{cases}
  2,&0<a\leqslant1,\\
  3,&1<a\leqslant3,
 \end{cases}
 \quad d=\frac{L-a}{2}.
\]
Thus $0\leqslant d<1$, and the shift $a+2d=L$ is an integer. At $a=3$ we use
the limiting convention for $d=0$. Write $U_r=\arctan(r/y)$ for $y>0$.
For $j=m,m+1$ the two sums in \eqref{eq:theta} telescope to
\begin{equation}\label{eq:small-tele}
 \theta(a,j)=\sum_{\ell=0}^{L-1}\bigl(U_{j+\ell-d}-U_{\ell-d}\bigr).
\end{equation}
We claim that the real part in \eqref{eq:phasebound} can be positive
only if $X=y^2>X_L$, where
\[
 X_2=m(m-1),\quad X_3=m^2.
\]

For $L=2$, we have $1/2\leqslant d<1$ and
$-\pi/2<U_{-d}+U_{1-d}\leqslant 0$. Hence
\[
 U_{m-1}+U_m<\theta(a,m)\leqslant\theta(a,\sigma)
 \leqslant\theta(a,m+1)<3\pi/2.
\]
If $y^2\leqslant m(m-1)$, the sum on the left is at least $\pi/2$.

For $L=3$, the sum $U_{-d}+U_{1-d}+U_{2-d}$ is positive since
$2-d>d$ and $1-d>0$. This gives the same upper bound $3\pi/2$.
Each difference in \eqref{eq:small-tele} increases with $d$ at fixed
$L$ because $|\ell-d|<j+\ell-d$. Evaluating the lower bound at $d=0$ gives
\[
 \theta(a,\sigma)\geqslant 3U_m-U_1-U_2.
\]
For $0<y\leqslant m$, put $z=\arctan(y/m)\leqslant\pi/4$. The map
$z\mapsto\arctan(\gamma\tan z)$ is concave on $[0,\pi/4]$ whenever
$\gamma\geqslant1$, since its derivative is
$\gamma/(1+(\gamma^2-1)\sin^2 z)$. At $z=\pi/4$ the sum of these
maps for $\gamma=m,m/2$ is at least
$\arctan 4+\arctan 2>3\pi/4$. Both vanish at zero, so
\[
 \arctan y+\arctan(y/2)\geqslant 3\arctan(y/m).
\]
This is precisely $3U_m-U_1-U_2\geqslant\pi/2$, proving the claim.

It remains to estimate the modulus on $X>X_L$. Put $b_2=1$ and
$b_3=3$, so that $a\leqslant b_L$. Extract the first $m$ factors in
\eqref{eq:gphase} by the gamma recurrence. Apply \eqref{eq:boxbound}
to the remaining ratios with $r=\sigma-m$, $x=a+2m+1$ and
$u=m-d,a+m+d$. This bounds the modulus by
\begin{align}
 D_L(m)
 &=\frac{(b_L+2m+1)(b_L+2m+2)}
         {4(m-2)(m+L-2)}\notag\\
 &\quad\times\prod_{\ell=0}^{m-1}
 \frac{(b_L+2\ell+1)(b_L+2\ell+2)}
 {4\sqrt{\bigl(X_L+((\ell-1)_+)^2\bigr)
               \bigl(X_L+(\ell+L-1)^2\bigr)}} .
 \label{eq:small-modulus}
\end{align}
Here $r_+=\max(r,0)$, $|\ell-d|\geqslant(\ell-1)_+$, and $a+d=L-d>L-1$.
The prefactor exceeds one, so it bounds its $r$th power, and
it decreases with $m$.
Each of the first four factors also decreases with $m$. For $4\leqslant \ell<m$,
the square root in the denominator is at least
$X_L+(\ell-1)(\ell+L-1)$. Subtracting one quarter of the numerator from
this lower bound gives at least $m^2-7m/2$ for $L=2$, and at least
$m^2-7m/2-7/2$ for $L=3$. Both are positive for $m\geqslant5$. Therefore
$D_L(m)\leqslant D_L(4)$, with
\[
 D_2(4)^2=\frac{18376875}{2835349504},\quad
 D_3(4)^2=\frac{6574128561}{36542873600}.
\]
These bounds give a strict margin in \eqref{eq:phasebound}.

\subsubsection{A phase estimate for orders up to three}
\label{sec:lowthree}

\begin{lemma}\label{lem:lowthree}
For the coefficients of Proposition~\ref{prop:weightclass}, the two
inverses in \eqref{eq:invert} exist with a uniform bound for
$\lambda=a+1$ whenever $1\leqslant\sigma\leqslant3$ and $a>0$.
The same assertion holds for $3\leqslant\sigma\leqslant4$ and $0<a\leqslant2$.
\end{lemma}
\begin{proof}
By Lemma~\ref{lem:shift} with $d=1/2$ and $c=-\kappa$, it suffices
to find $0<\kappa<1$ such that
\[
 \operatorname{Re}\big[(1-\ii\kappa\xi/\sigma)
             k(\xi+\ii(a+1))\big]\leqslant0 .
\]

Take $y=\xi/2>0$, $A=a+1/2$ and $U_z=\arctan(z/y)$.
Write $\phi_s$ for the uncorrected phase of \eqref{eq:gphase}
at order $s$ and $d=1/2$, with $a$ held fixed. The digamma
series in \eqref{eq:theta} gives monotonicity for $s\geqslant1$.
The integer values are
\begin{align*}
 \phi_1&=U_A+U_{1/2},&
 \phi_2&=U_A+U_{A+1},\\
 \phi_3&=\phi_2+U_{A+2}-U_{3/2},&
 \phi_4&=\phi_3+U_{A+3}-U_{5/2}.
\end{align*}
Choose $j=1$ for $1\leqslant\sigma\leqslant2$ and $j=2$ otherwise,
and put $B=j(a+1)$, $\kappa=\sigma/(2B)<1$.
The corrected phase is $\phi_\sigma+\arctan(y/B)$.
The two terms of $\phi_j$ have indices $u,v>0$ with $u+v=B$,
so
\[
 \cot\phi_j=\frac{y^2-uv}{yB}<\frac yB.
\]
Since $0<\phi_j<\pi$, the corrected phase exceeds $\pi/2$.

For $j=1$ the upper bound $\phi_2<\pi$ puts the corrected phase
below $3\pi/2$. For $j=2$ use
$U_{A+1}+\arctan(y/B)<\pi/2$ since $A+1<B$.
The terms remaining in $\phi_3$ have sum less than $\pi$.
In $\phi_4$, when $a\leqslant2$, use $U_A\leqslant U_{5/2}$ to reach
the same bound. Thus the required real part is nonpositive
in all cases, also at zero by continuity and on the other
half-line by conjugation.
\end{proof}

\subsubsection{The shifted inverse from order three through order four}
\label{sec:three-through-four}

\begin{lemma}\label{lem:three-four}
Let $3\leqslant\sigma\leqslant4$ and $a>0$. For $q=0$ and for positive $\mathcal C^1$
coefficients satisfying \eqref{eq:Q}, the two inverses in
\eqref{eq:invert} exist for a common $\lambda\in(a,a+2)$ and are
uniformly bounded in $q$.
\end{lemma}

\begin{proof}
By Lemma~\ref{lem:lowthree} we may assume $A=a+1/2\geqslant5/2$.
Take $\lambda=a+1$, $y=\xi/2>0$, $D=(A+3)/4$ and put
\[
 M(\xi)=
 \begin{cases}
  1,& A\leqslant13,\\
  1+\ii y/(4+y^2/D),& A>13.
 \end{cases}
\]
In the second case this is $m_N$ of Lemma~\ref{lem:shift} with
$c=\sigma/8\leqslant1/2$ and $N^2=16D>64$. Thus in both cases
the right side of \eqref{eq:regshift} is at least $1/3$.

Write $\eta=\arg M(\xi)$, $U_r=\arctan(r/y)$ and $H=A+4/5$.
By \eqref{eq:theta} the uncorrected phase $\phi$ satisfies
\[
 3U_H-U_{3/2}\leqslant\phi\leqslant4U_{A+3}-U_{3/2}-U_{5/2}.
\]
Indeed $x\mapsto\arctan(1/(xy))$ is convex for $x>0$, and the
harmonic mean of $A,A+1,A+2$ is
$A+1-2(A+1)/(3(A+1)^2-1)\geqslant H$. Subadditivity gives
\[
 U_{3/2}+U_{5/2}+4\arctan(y/(A+3))
 >\arctan(4/y)+\arctan(y/D)\geqslant\pi/2-\eta .
\]
The last inequality follows from $D\leqslant4$ in the first case and
$\cot\eta=4/y+y/D$ in the second. Hence $\phi-\eta<3\pi/2$.
For $y\leqslant H/\sqrt3$ we have $3U_H\geqslant\pi$ and
$U_{3/2}+\eta<\pi/2$ since $\tan\eta\leqslant y/4$.
For $H/\sqrt3\leqslant y\leqslant H$ we have $3U_H\geqslant3\pi/4$ and
$U_{3/2}+\eta<\pi/4$. Indeed $y>3/2$ if $\eta=0$, and otherwise
\[
 U_{3/2}+\eta\leqslant (3/2+D)/y
 \leqslant \sqrt3(A+9)/(4H)<\pi/4 .
\]
Thus a positive real part requires $y>H$, where $|M|\leqslant1.05$
since $D/H<0.30$ when $A>13$.

Put $s=\sigma-3$. After three factors in \eqref{eq:gphase}, the two
remaining gamma ratios are bounded by $y^{-s}\e^{s/(2y)}$ and
$(A+2)^{-s}$ respectively. To see the first bound, put
$f(u)=u/(u^2+y^2)$. For $x\geqslant1$ the digamma series gives
\[
 \operatorname{Re}\psi(x+\ii y)
 =\lim_{N\to\infty}\left(\log N-\sum_{\ell=0}^{N-1}f(x+\ell)\right).
\]
For $r=x+\ell$ the difference $f(r)-\int_{r-1}^r f(u)\,\ud u$
is at most $\int_{r-1}^r(f')_+(u)\,\ud u$. Summing and using
$\int_0^\infty(f')_+=f(y)=1/(2y)$ gives
\[
 \operatorname{Re}\psi(x+\ii y)
 \geqslant \tfrac12\log\big((x-1)^2+y^2\big)-1/(2y)
 \geqslant\log y-1/(2y).
\]
Integrate over the shift $s$ starting at $x=5/2$. For the other
factor use \eqref{eq:boxbound}.
Logarithmic convexity
bounds the remaining numerator ratio by $[(a+7)(a+8)]^s$.
Using the arithmetic mean of $a+1,\ldots,a+6$ gives
\[
 Q|M(\xi)k(\xi+\ii\lambda)|
 \leqslant \frac{1.05(A+3)^6}{64H^3(A^2+H^2)^{3/2}}
 \max\left\{1,\frac{(A+6.5)(A+7.5)\e^{1/(2H)}}{4H(A+2)}\right\}
 <\frac13 .
\]
Both factors are nonincreasing in $A$ and at $A=5/2$ their
product is less than $0.317$, using $\e^{5/33}<1.17$.
Conjugation and continuity now give \eqref{eq:regshift}, so the
coercivity argument of Lemma~\ref{lem:shift} applies.
\end{proof}

This completes the verification for noninteger orders above one. We now consider the remaining case of dimension one.

\subsection{The one-dimensional fractional equation}\label{sec:below}
Here $n=1$, $0<\sigma<1/2$ and $a=1/2-\sigma$.
We prove an inverse estimate on a shifted line, continue the
periodic orbits using the energy and finally show that their minima
give a global parameter. The last step uses the explicit expansion
of the kernel on $\mathbb S^0$.

\subsubsection{A phase estimate below order one}\label{sec:subone-shift}

\begin{lemma}\label{lem:subone-shift}
Let $n=1$, $0<\sigma<1/2$, $a=1/2-\sigma$ and $Q_0>0$.
There is a common $\lambda\in(a,a+2)$ such that both inverses
in \eqref{eq:invert} exist with uniform bounds for $q=0$ and
for positive $\mathcal C^1$ functions $q$ with $q\leqslant Q_0$ and
$|q'|\leqslant 2\sigma q$.
\end{lemma}
\begin{proof}
Let $N=n/2$, $c=\sigma/2$, $y=\xi/2>0$ and $U_z=\arctan(z/y)$.
We use $d=c+\delta$ and $\lambda=a+2d=N+2\delta$ with
$0\leqslant\delta<c$. Put
\[
 H(x)=U_{x+c}-U_{x-c}
     =\int_{-c}^c\frac{y}{y^2+(x+u)^2}\,\ud u .
\]
Euler's limit formula for each gamma quotient in \eqref{eq:product}
gives the negative argument of $k(\xi+\ii\lambda)$ as
\[
 \phi_\delta(y)=\sum_{j=0}^{\infty}\big[H(j-\delta)-H(N+j+\delta)\big].
\]
Both sums converge absolutely. The intervals of length $2c<1$
centered at $j-\delta$ are disjoint, so $\phi_\delta(y)<\pi$.
We will find a $B>c$ for which $\phi_\delta(y)>U_B$ at every
positive frequency.

Here $N=1/2$ and $c<1/4$. Evenness gives
\[
 \phi_0(y)=U_c+\frac12\sum_{j=-\infty}^{\infty}
                    \big[H(j)-H(j+1/2)\big]>U_c .
\]
In fact, by the Fourier series of the periodized Poisson kernel,
\[
 \sum_{j=-\infty}^{\infty}\frac{y}{y^2+(j+u)^2}
  =\frac{\pi\sinh(2\pi y)}{\cosh(2\pi y)-\cos(2\pi u)}.
\]
This exceeds its translate by $1/2$ for $|u|\leqslant c$. Integrating
proves the strict inequality.

To obtain a uniform margin, differentiate the series in $\delta$.
Since
\[
 -H'(x)=\frac{4cxy}{(y^2+(x-c)^2)(y^2+(x+c)^2)},
 \quad
 y\partial_\delta\phi_\delta(y)\longrightarrow
 8c\int_0^\infty\frac{u\,\ud u}{(1+u^2)^2}=2\sigma ,
\]
we have $\phi_\delta-\phi_0\geqslant \sigma\delta/y$ for large $y$,
uniformly for $0\leqslant\delta\leqslant c/2$. Indeed the two differentiated
sums, multiplied by $y$, are Riemann sums of mesh $1/y$ with
bounded shifts of the indices. Their summands after removal of
the mesh are bounded by $C(1+j/y)^{-3}$ for $y\geqslant1$, giving
uniform control of the tails. On the remaining compact interval
the strict gap at $\delta=0$ persists for small $\delta>0$.
This includes $y=0$ since $\phi_\delta(0)=\pi$, $U_c(0)=\pi/2$
and the original series has uniformly convergent tails there.
Fix such a $\delta$. Then $(1+y)(\phi_\delta-U_c)$ has positive
infimum. Since $(1+y)\partial_B U_B$ is bounded for $B\geqslant c$,
we may increase $c$ to $B$ in $U_c$ as claimed.

Now $\kappa=\sigma/(2B)<1$, and the multiplier
$1-\ii\kappa\xi/\sigma=1-\ii y/B$ puts the corrected phase
$\phi_\delta+\arctan(y/B)$ in $(\pi/2,3\pi/2)$.
Thus Lemma~\ref{lem:shift} with coefficient $-\kappa$ gives the
two uniform inverses for the prescribed $Q_0$.
\end{proof}

By Lemma~\ref{lem:smallmove} the upper bound in \eqref{eq:harnack}
holds in dimension one. Hence Lemma~\ref{lem:subone-shift}
verifies the hypothesis of Proposition~\ref{prop:weightclass}.
It remains to pass from the energy to the minimum.

\subsubsection{An even solution observed at the origin in dimension one}
\label{sec:n1-neck}

Here $n=1$, $0<\sigma<1/2$, $a=1/2-\sigma$ and $b=1/2+\sigma$.
Let $Q$ denote the gamma expression in \eqref{eq:Q}. We will verify
$q\leqslant Q$ for the periodic family below. Set
\[
 r_j=a+2j,\quad W=4^\sigma\sqrt\pi\,
 \frac{\Gamma(1+\sigma)}{\Gamma(1/2+\sigma)} .
\]
Summing the two terms of \eqref{eq:cyl} on $\mathbb S^0$ gives

\[
 K(t)=\sum_{j=0}^{\infty}A_j\e^{-r_j|t|}
\]
for $t\ne0$, with
$A_j=2C_*^{p-1}(2a)_{2j}/(2j)!$ in rising factorial notation.
The duplication formula gives $QA_0=2p\sigma/W$. Hence
\begin{equation}\label{eq:n1-symbol}
 Q k(z)=\frac{\sigma}{W}\sum_{j=0}^{\infty}\frac{D_j}{r_j^2+z^2},
 \quad D_0=4b,\quad
 D_j=8b r_j\prod_{\ell=2}^{2j}(1-2\sigma/\ell)\quad {\rm for} \quad j\geqslant1.
\end{equation}
Here $2r_jQA_j=\sigma D_j/W$. Convergence at zero gives locally
normal convergence off the poles. Since $k(\ii b)=0$ by
\eqref{eq:product}, 
\[
 \sum_{j=1}^{\infty}D_j/(r_j^2-b^2)=2b/\sigma.
\]
\begin{lemma}\label{lem:n1-neck}
Let $n=1$, $0<\sigma<1/2$. Suppose $q$ is positive, even and $\mathcal C^1$,
$q\leqslant Q$ with $Q$ as in \eqref{eq:Q}, and $|q'|\leqslant 2\sigma q$.
Let $h$ be a real even $\mathcal C^1$ function, with $h,h'$ of at most
polynomial growth, satisfying $h=K*(qh)$. If $h(0)=0$, then $h=0$.
\end{lemma}

\begin{proof}
Fix $\lambda=4/3$, so $a<\lambda<r_1$.
\smallskip\noindent\textbf{The half-line identity.}
Put $z=qh$. Differentiation gives $h'=K*z'$ by integrability of
$K$ and exponential decay at infinity. On $t>0$ set
\[
 Z=\e^{-\lambda t}z,\quad Y=\e^{-\lambda t}z',
 \quad H=\e^{-\lambda t}h'.
\]
Use zero extension to the negative half-line and let
$\langle\cdot,\cdot\rangle$ be the real $L^2(0,\infty)$ pairing.
With $d=1/q$ we have $Y=Z'+\lambda Z$ and
$H=(dZ)'+\lambda dZ$. Integration of $\lambda(dZ^2)'$ gives zero,
as does integration of $(Z^2)'$, since $Z(0)=0$. Thus
\begin{equation}\label{eq:even-lower}
 \langle Y,H\rangle
 =\int_0^\infty\big[d(Z'^2+\lambda^2 Z^2)+d'ZZ'\big]\,\ud t
 \ \geqslant\ \frac{1-\sigma/\lambda}{Q}\|Y\|_2^2 .
\end{equation}
Indeed $|d'|\leqslant 2\sigma d$ and $2\lambda|ZZ'|\leqslant Z'^2+\lambda^2Z^2$.
The bounds on $q,q',h,h'$ ensure absolute convergence.

Set 
\[
 P_j=\int_0^\infty\e^{-r_j t}z'(t)\,\ud t.
\]
Integration by parts
and evaluation of the original equation at zero give
\[
 P_j=r_j\int_0^\infty\e^{-r_j t}z(t)\,\ud t,\quad
 \sum_{j=0}^{\infty} A_jP_j/r_j=0 .
\]
The shifted multiplier $k(\xi-\ii\lambda)$ has an integrable
convolution kernel. The terms with $j\geqslant1$ have kernels
$A_j\e^{-\lambda t-r_j|t|}$. The term of rate $a$ has kernel
\[
 A_0\ind_{\{t>0\}}\big(\e^{-(\lambda+a)t}-\e^{-(\lambda-a)t}\big),
\]
as follows by Fourier transformation. In the actual integral
over positive source points the term of rate $a$ therefore requires
the correction $A_0P_0\e^{-(\lambda-a)t}$. Negative source points
contribute $-\sum_j A_jP_j\e^{-(\lambda+r_j)t}$ by oddness of $z'$.
Eliminating $P_0$ by the preceding sum yields, for $t>0$,
\begin{align*}
 H(t)&=[k(D_t-\ii\lambda)Y](t)
  -\sum_{j=1}^{\infty} A_j\langle U_j,Y\rangle V_j(t),\\
 U_j(t)&=\e^{-(r_j-\lambda)t},\quad
 V_j(t)=\e^{-(r_j+\lambda)t}
       +\frac{a}{r_j}\big(\e^{-(\lambda-a)t}-\e^{-(\lambda+a)t}\big).
\end{align*}
The series of rank-one operators converges in norm by
$\sum A_j/r_j<\infty$ and $\|U_j\|_2+\|V_j\|_2=O(r_j^{-1/2})$.
For the shifted convolution kernels use the same summability in
$L^1$. From $-uv\leqslant(u-v)^2/4$ and Plancherel we deduce
\begin{equation}\label{eq:even-upper}
 Q\langle Y,H\rangle
 \leqslant\left(\sup_{\xi\in\R}\operatorname{Re}[Qk(\xi-\ii\lambda)]
             +\frac{\sigma}{W}E\right)\|Y\|_2^2,\quad
 E=\sum_{j=1}^{\infty}\frac{D_j}{8r_j}\|U_j-V_j\|_2^2 .
\end{equation}

\smallskip\noindent\emph{The reflected terms.}
Group the exponentials of rates $r_j\pm\lambda$ and those of rates
$\lambda\pm a$ in $U_j-V_j$. This is a difference of two nonnegative
functions, so integration of their squares gives
\[
 \frac E{4b}\leqslant\frac{1-\sigma}{4}\sum_{j=1}^{\infty}
 \left(\frac{\lambda^2}{r_j(r_j^2-\lambda^2)}
 +\frac{a^4}{r_j^2\lambda(\lambda^2-a^2)}\right)<0.067 .
\]
Indeed $(1-\sigma)\lambda^2/[r_1(r_1^2-\lambda^2)]\leqslant1/5$,
equivalently $3r_1^3-32r_1+40\geqslant0$ for $r_1\geqslant2$. For the remaining
first terms use $\lambda^2/(1-\lambda^2/16)=2$ and

\[
 \sum_{j=2}^{\infty}(2j)^{-3}\leqslant 1/64+\int_{5/2}^\infty(2x)^{-3}\,\ud x<.026
\]
by convexity. For the second terms use $a^4/[\lambda(\lambda^2-a^2)]
<0.031$ and $\sum_{j=1}^{\infty}(2j)^{-2}\leqslant1/2$.

\smallskip\noindent\emph{Comparison of the first two poles.}
Put $x=\xi^2$, $D=55/36$, $d=\lambda^2-a^2\in[D,16/9]$,
$H=7/6$, $u=H-\sigma$ and
\[
 F_d(x)=\frac{x-d}{(x-d)^2+4\lambda^2x},\quad
 T_\sigma(x)=\frac{(1-\sigma)u}{x+u^2},\quad
 V_\sigma(x)=\frac{1-\sigma}{16}(D-\sigma-\sigma^2-x)_+ .
\]
Subtract the value at $\ii b$ in \eqref{eq:n1-symbol} for $j\geqslant1$.
The $j=1$ term splits into the two fractions corresponding to
$r_1\pm\lambda$, with $r_1-b=2(1-\sigma)$ and $r_1+b=3$.
Bounding the fraction with $r_1+\lambda$ by its value at zero gives
\begin{align*}
 \frac{W\operatorname{Re}[Qk(\xi-\ii\lambda)]-2b}{4b\sigma}
 &\leqslant F_d(x)+T_\sigma(x)-\tfrac12
 +(1-\sigma)\left(\frac1{23/6-\sigma}-\frac13\right)+V_\sigma(x)\\
 &\leqslant F_d(x)+T_\sigma(x)-\frac{79}{138}+\frac{\sigma}{7}+V_\sigma(x).
\end{align*}
Indeed the parenthesized term including its prefactor is concave
with derivative less than $1/7$ at zero. To bound the tail by
$V_\sigma$, use 
\[
 \operatorname{Re}(r_j^2+(\xi-\ii\lambda)^2)^{-1}
 \leqslant (r_j^2+x-\lambda^2)^{-1}
\]
and

\[
 2\sum_{j=2}^{\infty}(2j)^{-3}/[(1-\lambda^2/16)(1-1/16)]<1/16.
\]
We show that the last expression is at most $-0.08-0.16\sigma$.
For $x\geqslant13/4$ use $F_d\leqslant1/(4\lambda^2+4\lambda\sqrt d)<0.074$,
$T_\sigma\leqslant T_0\leqslant H/(13/4+H^2)<0.254$, and $V_\sigma=0$.
For $0\leqslant x\leqslant13/4$ observe that
\[
 \frac{T_0-T_\sigma}{\sigma}=
 \frac{(1+u)x+7u/36}{(x+u^2)(x+H^2)}
 \geqslant\begin{cases}
 0.122,&0\leqslant x\leqslant0.3,\\
 0.31,&0.3\leqslant x\leqslant13/4 .
 \end{cases}
\]
After clearing denominators the difference is concave separately
in $u$ and $x$, so one checks just $u=2/3,7/6$ at the displayed
endpoints. Also $V_\sigma\leqslant V_0$, with $V_0-V_\sigma
=\sigma(D-x+1-\sigma^2)/16>0.123\sigma$ when $x\leqslant0.3$.

It therefore suffices to show
\[
 F_d(x)+T_0(x)-79/138+V_0(x)\leqslant
 \begin{cases}-0.11,&0\leqslant x\leqslant0.3,\\-0.08,&0.3\leqslant x\leqslant13/4.\end{cases}
\]
For $x\geqslant D$ this follows from $F_d<.074$ and $T_0(D)<0.404$.
For $x\leqslant D$, $F_d$ has its maximum over $d$ at one of the
two endpoints, since the function $-v/(v^2+4\lambda^2 x)$ has no
interior maximum on $v\geqslant0$. Multiply the difference
$79/138-0.08-F_d-T_0-V_0$ by
$[(x-d)^2+4\lambda^2x](x+H^2)$. Direct expansion bounds the result below by
\[
 \begin{cases}
 0.73x^3+0.47x^2-1.25x+0.61,&d=D,\\
 0.28x^2-0.29x+0.44,&d=16/9 .
 \end{cases}
\]
Both are positive by $x^3\geqslant3x/4-1/4$ and the quadratic discriminant.
For $x\leqslant0.3$ both exceed $0.23$ and the multiplier is less than $7.3$,
giving the stronger bound as well. The claimed estimate follows
since $1/7-0.31<-0.16$ and
$-0.11+(1/7-0.122-0.123)\sigma<-0.08-0.16\sigma$ for $\sigma<1/2$.

Finally duplication and Jensen's inequality give
\[
 W=2b\int_0^1[16t(1-t)]^\sigma\,\ud t
 \geqslant2b\exp((4\log2-2)\sigma)>2b(1+0.77\sigma+0.295\sigma^2).
\]
Since
\[
 \frac{(1+0.77\sigma+0.295\sigma^2)(1-0.75\sigma)-1}{2\sigma}
 >0.067-0.08-0.16\sigma
\]
by concavity and the endpoint values, the coefficient in
\eqref{eq:even-upper} is strictly below $1-\sigma/\lambda$.
Comparison with \eqref{eq:even-lower} forces $Y=0$. Since $z(0)=0$,
positivity of $q$ and evenness give $h=0$ on the line.
\end{proof}

\begin{corollary}\label{cor:singular-neck}
For $n=1$ and $0<\sigma<1/2$,
the minimum is a smooth coordinate ranging over $(0,1)$.
The least period tends to $2\pi/\omega_*$ as the minimum tends
to one and to infinity as the minimum tends to zero.
\end{corollary}
\begin{proof}
As in \cite[Propositions~3.16--3.17]{JLX}, we compare with the
spherical profile and then use nonvanishing of even variations at
the center. Lemma~\ref{lem:n1-neck} supplies the needed comparison
in dimension one.
First center at a maximum and write $M(E)$ for this value.
Put $A=(Q/p)^{1/(p-1)}$ with the gamma expression in \eqref{eq:Q}.
The Fourier transform of $\sech^r$ used in the proof of
Lemma~\ref{lem:Q} gives $K*\sech^b=(p/Q)\sech^a$ also here.
In particular $A>1$ by evaluation at zero, and
$B(t)=A\sech^a t$ solves the equation.
If $M(E)=A$, the difference of the centered profile and $B$
is even and vanishes at zero. Its secant $q$ satisfies
$q\leqslant pA^{p-1}=Q$ and $|q'|\leqslant2\sigma q$ by the logarithmic
bounds for both functions. Lemma~\ref{lem:n1-neck} would force
equality with $B$, contradicting periodicity. Since $M(E)$
tends to one as $E\downarrow\cE_c$, continuity implies $M(E)<A$.

Now center at a minimum and denote the representative by $v_E$.
The derivative $h=\partial_E v_E$ at fixed $t$ is even, and
$h,h'$ grow at most linearly by smooth dependence of the period
and unit-period profile. It satisfies $h=K*(p v_E^{p-1}h)$ and
$d\cE_{v_E}(h)=1$. The preceding bound and
Lemma~\ref{lem:n1-neck} therefore imply
$\partial_E v_E(0)\ne0$. The minimum tends to one at $\cE_c$
by the small branch and to zero at zero energy by the bound
$\cE(v)\leqslant-(p-1)(\inf v)^{p+1}/(2(p+1))$. Thus it decreases
strictly and has a smooth inverse. The period limit near one
follows from the small branch. Finally $\max v_E>1$ by integrating
the equation over a period, and the logarithmic bound gives
$T\geqslant (2/a)\log(1/\min v_E)$.
\end{proof}

This concludes the proof of the classification in the range of this section. In the next section, we treat the remaining range $\sigma>4$ and $a\geqslant3$.

\section{Phase-plane comparison: the case $\sigma>4$ and $a\geqslant3$}\label{sec:phase}

In this section we prove that every solution $v$ to $v = K * v^p$ must be one of the periodic functions $U_\varepsilon$ constructed in Sec.~\ref{sec:family}. Our strategy follow the modified test function argument outlined in the introduction.  

\subsection{First contact with a periodic phase curve}
\label{sec:phasecontact}

In the fourth-order problem the comparison results
\cite[Propositions~4 and~5]{FK} order the phase curves.
Here we do not yet know whether two periodic phase curves can meet.
We will use only continuity of the family and a strict bound by
the limiting spherical curve.

Assume here that $n=2(a+\sigma)$ is an integer and $\sigma>4$.
For $0<\varepsilon<1$ write $U_\varepsilon$ for the solution of
Theorem~\ref{thm:neck} translated to a maximum at zero. Let
$2L_\varepsilon$ be its least period and $M_\varepsilon=U_\varepsilon(0)$.
On $[\varepsilon,M_\varepsilon]$ define $S_\varepsilon$ by
\[
 S_\varepsilon(U_\varepsilon(t))=-U_\varepsilon'(t)
 \quad{\rm for all}\quad 0\leqslant t\leqslant L_\varepsilon.
\]
The closed region bounded by the phase curve is
$D_\varepsilon=\{(y,z):\varepsilon\leqslant y\leqslant M_\varepsilon, |z|\leqslant S_\varepsilon(y)\}$.
For a bounded positive solution $v$ of \eqref{eq:cyl} bounded away
from zero let $\mathcal H(v)$
denote the closure of its translates in $\mathcal C^2_{\rm loc}(\R)$.

\begin{theorem}\label{thm:phasecontact}
Let $n\in\N$, $4<\sigma<n/2$, and let $v$ be a solution of
\eqref{eq:cyl} with $0<\inf_{\R}v<\sup_{\R}v<\infty$.
There exists $\varepsilon\in(0,1)$ such that, with
$U=U_\varepsilon$ and $L=L_\varepsilon$, the following hold.
\begin{enumerate}
\item For every $w\in\mathcal H(v)$ and every $t\in\R$,
\[
 (w(t),w'(t))\in D_\varepsilon.
\]
Moreover, there exist $w_*\in\mathcal H(v)$ and $t_0\in[0,2L)$
such that
\[
 (w_*(t_0),w_*'(t_0))=(U(t_0),U'(t_0))\in\partial D_\varepsilon.
\]
\item For every $w\in\mathcal H(v)$ the function
$\varphi=(U|_{[0,L]})^{-1}\circ w\colon\R\to[0,L]$ is $1$-Lipschitz.
\item Let $w\in\mathcal H(v)$ with $w\not\equiv U$ and set $h=w-U$.
For each $j\in\Z$, $h$ has exactly one zero $\xi_j$ in
$[jL,(j+1)L]$, and
\[
 \sgn h(t)=(-1)^j\sgn(t-\xi_j)
 \quad \text{for all }t\in[jL,(j+1)L].
\]
Every zero outside $L\Z$ has odd multiplicity, at least three
if $h'$ also vanishes there. If $h(jL)=0$, then
$\xi_{j-1}=\xi_j=jL$ and this zero has even multiplicity.
\end{enumerate}
\end{theorem}

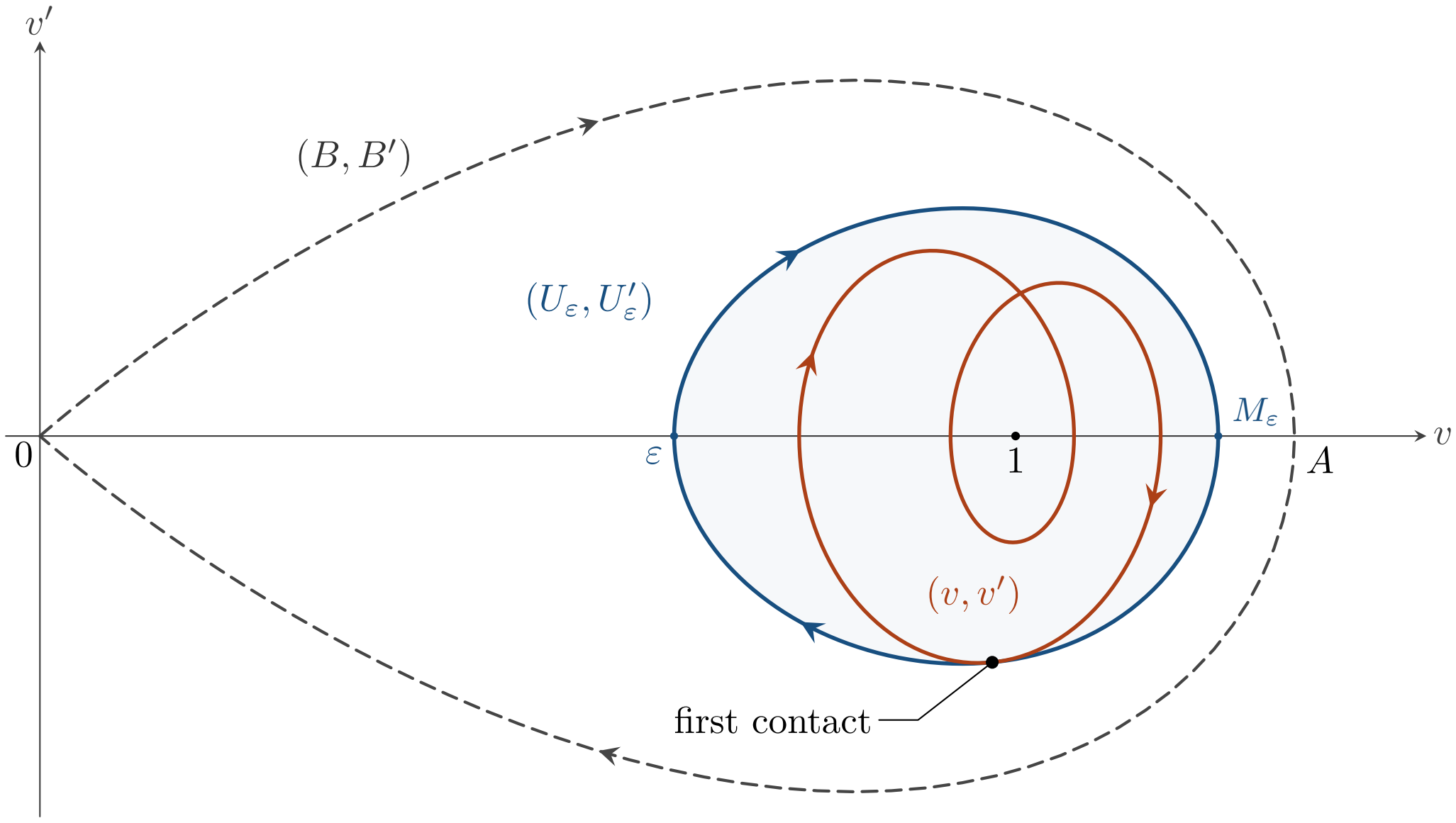
\begin{figure}[tbp]
\centering
\begin{tikzpicture}[
    x=9.1cm,y=2.65cm, font=\small, line cap=round, line join=round,
    flow/.style 2 args={postaction={decorate},decoration={markings,
      mark=at position #1 with {\arrow[scale=1.28]{stealth}},
      mark=at position #2 with {\arrow[scale=1.28]{stealth}}}},
    axis/.style={->,>=stealth,thin,black!75},
    sphere/.style={line width=.8pt,dash pattern=on 4pt off 2.4pt,black!73},
    periodic/.style={line width=1.05pt,blueorbit},
    profile/.style={line width=1pt,redorbit},
    every node/.style={inner sep=1.6pt}]
  \definecolor{blueorbit}{RGB}{24,79,128}
  \definecolor{redorbit}{RGB}{172,64,23}

  \def\phA{1.28586206}
  \def\phM{1.20772738}
  \draw[sphere,flow={.21}{.79}] plot[domain=90:-90,samples=121,variable=\t]
    ({\phA*cos(\t)^3},{3*\phA*sin(\t)*cos(\t)^3});

  \draw[periodic,fill=blueorbit!4,flow={.35}{.65}]
    plot[domain=0:360,samples=161,variable=\t]
    ({.92086136+.27872078*cos(\t)+.00800027*cos(2*\t)
       +.00014289*cos(3*\t)+.00000206*cos(4*\t)},
     {-2.86337186*(.27872078*sin(\t)+.01600054*sin(2*\t)
       +.00042867*sin(3*\t)+.00000824*sin(4*\t))}) -- cycle;

  \draw[axis] (-.035,0) -- (1.421,0) node[right] {$v$};
  \draw[axis] (0,-1.34) -- (0,1.39) node[above] {$v'$};

  \draw[profile,flow={.218}{.86}] plot[domain=0:360,samples=241,variable=\t]
    ({0.97790399-.12*sin(2*\t)-.09*sin(\t+15)},
     {-2.44263626*(.24*cos(2*\t)+.09*cos(\t+15))}) -- cycle;

  \node[below left] at (0,0) {$0$};
  \fill[blueorbit] (.65,0) circle (1.05pt) node[below left=1.2pt] {$\varepsilon$};
  \fill[blueorbit] (\phM,0) circle (1.05pt);
  \fill (1,0) circle (1.15pt) node[below=1.6pt] {$1$};
  \node[above=1.1pt,blueorbit,font=\footnotesize] at ({(\phM+\phA)/2},0) {$M_\varepsilon$};
  \node[below right=1.2pt] at (\phA,0) {$A$};

  \node[black!80] at (.322,.98) {$(B,B')$};
  \node[blueorbit] at (.563,.475) {$(U_\varepsilon,U_\varepsilon')$};
  \node[redorbit] at (.957,-.56) {$(v,v')$};

  \coordinate (P) at (0.97604276,-0.79681914);
  \draw[thin] (P) -- (.90,-1.000) -- (.86,-1.000)
    node[left] {first contact};
  \fill (P) circle (1.7pt);
\end{tikzpicture}
\caption{First contact in the phase plane. The shaded region
$D_\varepsilon$ lies strictly inside the spherical curve.
The hypothetical trajectory of $v$ is shown schematically.
Its closure lies in $D_\varepsilon$ and touches the decreasing
branch of the periodic orbit.}
\label{fig:phase-contact}
\end{figure}
\begin{proof}
Put $A=(Q/p)^{1/(p-1)}$ and $B(t)=A\sech^a t$.
We first verify that
\[
 \lim_{\varepsilon\downarrow0}L_\varepsilon=\infty
 \quad{\rm and}\quad
 \lim_{\varepsilon\downarrow0}U_\varepsilon=B\quad{\rm in}\quad \mathcal C^2_{\rm loc}(\R).
\]
The first assertion follows from $|U_\varepsilon'|\leqslant aU_\varepsilon$
and $M_\varepsilon>1$. By Sec.~\ref{sec:basic} every sequence
has a locally convergent subsequence with positive even limit $V$,
nonincreasing on $[0,\infty)$ and with $V(0)\geqslant1$.
Translating the same profiles to their minima gives the zero limit by
positivity of $K$. Thus $\cE(V)=0$ by continuity of \eqref{eq:energy}
under locally convergent uniformly bounded sequences. The limit at
$+\infty$ solves $l=l^p$ and must be zero since $\cE(1)<0$.

The bounded profile $V$ gives a solution
$u(x)=C_*|x|^{-a}V(\log|x|)$ of \eqref{eq:original} off zero by
polar integration. By evenness, $|x|^a u(x)\to0$ at zero. The
removability alternative in Sec.~\ref{sec:basic} therefore gives
a locally bounded entire solution. By \cite[Theorem~1.1]{Li} it is
a standard bubble. Radial symmetry fixes its center at zero,
evenness of $V$ fixes its dilation, and
$K*\sech^b=(p/Q)\sech^a$ fixes its amplitude. Hence $V=B$, proving
the asserted convergence for the full family.

By compactness and translation invariance of $\mathcal H(v)$, the set
$\mathcal P=\{(w(0),w'(0)):w\in\mathcal H(v)\}$ is compact and contains
$(w(t),w'(t))$ for every $w\in\mathcal H(v)$ and $t\in\R$.
For $w\in\mathcal H(v)$ put $(y,z)=(w(0),w'(0))$ and $u=z/(ay)$. By the proof of Lemma~\ref{lem:Q}, $|u|<1$ and
$(w^{-1/a})''\leqslant w^{-1/a}$. Variation of constants gives
\[
 w(t)\geqslant y(\cosh t-u\sinh t)^{-a}.
\]
Its right-hand side reaches $y(1-u^2)^{-a/2}$, while
$\sup v<A$. Indeed equality in the maximum estimate of
Lemma~\ref{lem:Q} would force the translate limit attaining the
maximum to be $B$ by strict positivity of $K$, contradicting the
common positive lower bound. Thus $0<y<A$ and
$|z|<ay\sqrt{1-(y/A)^{2/a}}$ on $\mathcal P$.
The decreasing branches and their derivatives converge locally to
those of $B$, so $S_\varepsilon(y)$ tends uniformly to this last
speed on compact subintervals of $(0,A)$. It follows that
$\mathcal P\subset\operatorname{int}D_\varepsilon$ for all
sufficiently small $\varepsilon$.

Let $\varepsilon$ be the infimum of the neck sizes $\eta$ for which
$\mathcal P\not\subset\operatorname{int} D_\eta$. Then $0<\varepsilon\leqslant\inf_{\R}v<1$ by the
crossing observation following Lemma~\ref{lem:energy}. The continuous
dependence in Theorem~\ref{thm:neck} gives joint continuity of the
speeds on their varying closed domains, by inverting the strictly
decreasing branches after rescaling to $[0,1]$. Passing to the limit
from below gives $\mathcal P\subset D_\varepsilon$. If
$\mathcal P\cap\partial D_\varepsilon$ were empty, compactness and the
same continuity would give $\mathcal P\subset\operatorname{int}D_\eta$
for all $\eta$ sufficiently close to $\varepsilon$, contradicting the
definition of $\varepsilon$. No nesting of the curves is needed.

Since $\partial D_\varepsilon$ is parametrized by $(U,U')$ over one
period, there exist $w_0\in\mathcal H(v)$ and $t_0\in[0,2L)$ such that
$(w_0(0),w_0'(0))=(U(t_0),U'(t_0))$. Taking
$w_*(t)=w_0(t-t_0)$ proves the first assertion.

Fix any $w\in\mathcal H(v)$ and set
$\varphi=(U|_{[0,L]})^{-1}\circ w$. Wherever $0<\varphi(t)<L$,
\[
 |\varphi'(t)|=\frac{|w'(t)|}{S_\varepsilon(w(t))}\leqslant1.
\]
If $w$ is nonconstant, the points where $\varphi$ equals $0$ or $L$
are locally finite by analyticity of $w$. The Lipschitz bound therefore
extends to $\R$ by continuity. For constant $w$ it is immediate.

Suppose $h=w-U\not\equiv0$. On $[jL,(j+1)L]$ let $\ell_j$ be the
affine bijection onto $[0,L]$ with slope $(-1)^j$. By evenness and
periodicity, $U(t)=U(\ell_j(t))$ there. Since $U$ is strictly decreasing
on $[0,L]$, the functions
\[
 (-1)^j h \quad{\rm and}\quad (-1)^j(\ell_j-\varphi)
\]
have the same sign and the same zeros. The second function is
nondecreasing by the Lipschitz bound. It is nonpositive at $jL$ and
nonnegative at $(j+1)L$. It therefore has a zero, and two distinct
zeros would force $h$ to vanish on the interval between them,
contrary to analyticity. This proves the sign formula.

At a zero in $(jL,(j+1)L)$ the sign changes, so the multiplicity
is odd and is at least three if $h'$ vanishes there. If $h(jL)=0$,
uniqueness gives $\xi_{j-1}=\xi_j=jL$. Applying the sign formula on
both adjacent intervals gives $(-1)^j h(t)>0$ for $0<|t-jL|<L$,
so the multiplicity is even.
\end{proof}

\begin{remark}
If the contact profile equals $U$, the conclusion at this stage is
$U\in\mathcal H(v)$. This may give only local convergence of a sequence
of translates of $v$ to $U$. A further argument is needed to identify
$v$ with a translate of $U$ unless a translate already realizes the
contact.
\end{remark}
This further argument is the content of the next two subsections.

\subsection{Lattice tests for extremal and interior contacts}\label{sec:grid}\label{sec:lattice}

In this subsection, we construct test functions centered at the lattice of extrema of a periodic profile, and we prove the comparison that they provide at an extremal or an interior contact (Theorem~\ref{thm:latticetest}).

For the classification by lattice interpolation we assume
\begin{equation}\label{eq:latticerange}\tag{$\mathcal G$}
 \sigma\notin\Z,\quad m=\lfloor\sigma\rfloor\geqslant4,\quad a\geqslant3.
\end{equation}

\smallskip
\noindent\emph{Spacing of the extrema.}
We center the kernel translates at the extrema of $U_\varepsilon$.
Their spacing is the half-period $L_\varepsilon$. For the estimate
of the second pair of roots in Lemma~\ref{lem:strongroot} we use
\begin{equation}\label{eq:oddperiod}
 L_\varepsilon>\frac{\pi}{\omega_*}\geqslant\frac{\pi}{W},
 \quad W=\sqrt{2(a+m)} .
\end{equation}
The first inequality is Proposition~\ref{prop:oddperiod}.
For the second, write $\Theta_s$ for the reciprocal of the multiplier
in \eqref{eq:product} at order $s$ with $a$ fixed.
Since $\Theta_\sigma(\omega_*)=p$, it suffices to show
$\Theta_\sigma(W)\geqslant p$.
At order $m+1$ pair the rates $u=a+2j$ and $v=a+2(m-j)$.
Since $u+v=W^2$,
\[
 (u^2+W^2)(v^2+W^2)-uv(u+2)(v+2)=(W^2+1)(u-v)^2 .
\]
Multiplying over the pairs and taking the square root for any
unpaired middle rate
gives 
\[
 \Theta_{m+1}(W)\geqslant\prod_{j=0}^m\frac{a+2j+2}{a+2j}=1+2(m+1)/a.
\]
For $m\leqslant s\leqslant m+1$
put $b_s=a+2s$. Bounding a decreasing sum by its first term
and an integral gives
\[
 \partial_s\log\Theta_s(W)
 =4W^2\sum_{j=0}^{\infty}\frac{1}{(b_s+2j)((b_s+2j)^2+W^2)}
 \leqslant4W^2\left(\frac1{b_s^3}+\frac1{4b_s^2}\right)\leqslant\frac2{b_s}.
\]
The last step uses $W^2\leqslant2(b_s-m)$ and $(1-m/b_s)(1+4/b_s)\leqslant1$. Thus
$\Theta_s(W)/(1+2s/a)$ is nonincreasing on $[m,m+1]$ and is at least one at $m+1$.
This proves \eqref{eq:oddperiod}.

\smallskip
\noindent\emph{The two tests.}
For any $L\geqslant\pi/W$ we construct two tests simultaneously in the limit
of finite mixtures. A test using only the values at $kL$ detects
contact at an extremum. An additional differentiated source detects
contact inside a half-period. The common comparison identity is
given in \eqref{eq:lattproj} below. The prescribed zeros can move
anywhere in their respective half-periods. We control this motion
by the first two pairs of negative zeros of a lattice symbol.

For the application one can first read the statement of
Theorem~\ref{thm:latticetest} and the proof of
Corollary~\ref{cor:gridmatch}. The construction below starts with
zeros at the lattice points and moves them to the prescribed
positions. The main difficulty is to keep control of the signs at
both ends of the line during this motion. For the differentiated
test, Lemmas~\ref{lem:twonodes} and~\ref{lem:gridweight} supply
the zero count needed for Lemma~\ref{lem:interiormove}.

\subsubsection{Interlacing of the lattice zeros}

Fix $a,L>0$, an integer $m\geqslant1$, and put $a_i=a+2i$ for
$0\leqslant i<m$, $\beta=a+2m$. First consider a finite mixture
\[
 G_c(t)=\frac{\e^{-c|t|}}{2c},\quad
 J=\sum_{k=1}^N d_kG_{\mu_k},\quad
 K_f=G_{a_0}*\cdots*G_{a_{m-1}}*J,
\]
where $d_k>0$ and $\beta\leqslant\mu_1<\cdots<\mu_N$.
Starting at $K_0=J$, apply once for each $a_i$ the two inverses
$(\partial_t+a_i)^{-1}$ and $(-\partial_t+a_i)^{-1}$ on the line.
Call these steps forward and backward, respectively. They are
convolutions with $\ind_{t>0}\e^{-a_i t}$ and
$\ind_{t<0}\e^{a_i t}$. Use any ordering and write $K_j$
for the kernel after $j$ steps, of which $f_j$ are forward and
$b_j$ backward. Thus $f_j+b_j=j$ and $K_{2m}=K_f$. Define
\[
 F^j_t(z)=\sum_{k=-\infty}^{\infty}K_j(t-kL)z^k,\quad
 F_t(z)=F^{2m}_t(z),\quad w_k=\e^{-\mu_k L}\quad{\rm for all}\quad 1\leqslant k\leqslant N.
\]
The series are taken first in an annulus about the unit circle
and then by rational continuation. Indeed the line multipliers
have only simple poles, so each kernel is a finite sum of exponentials
on each half-line.

\begin{lemma}\label{lem:gridroot}
For $r>0$ the function $t\mapsto F^j_t(-r)$ has exactly one zero
in each half-open interval of length $L$, and it is simple. Write
$H_j(r)=F^j_0(-r)$. Its signs for $r$ sufficiently small and
sufficiently large are $(-1)^{f_j}$ and $(-1)^{b_j}$, respectively.
It has exactly $j$ positive roots, all simple. For $j\geqslant1$ these
roots lie one in each component of $(0,\infty)$ cut by the roots
of $H_{j-1}$. For each fixed $r>0$ and all sufficiently small
$\delta>0$ and $r'-r>0$,
\[
 \sgn F^j_\delta(-r)=\sgn H_j(r').
\]
If $H_j(r)=0$, this sign rule holds throughout $0<\delta<L$.
In particular the negative zeros of $F_0$ are $-\rho_i,-1/\rho_i$
with $1>\rho_1>\cdots>\rho_m>0$. Its other nonzero finite zeros
are $v_k,1/v_k$ with $w_{k+1}<v_k<w_k$ for $1\leqslant k<N$.
All these zeros are simple. For $0<t<L$, the residue of $F_t/F_0$
at each negative zero of $F_0$ is strictly negative.
\end{lemma}

\begin{proof}
All the sums satisfy $F^j_{t+L}(z)=zF^j_t(z)$. On $0\leqslant t\leqslant L$
the initial formula is
\[
 F^0_t(z)=\sum_{k=1}^N d_k
 \frac{\sinh(\mu_k(L-t))+z\sinh(\mu_k t)}
 {2\mu_k\bigl(\cosh(\mu_kL)-(z+z^{-1})/2\bigr)} .
\]
At $z=-r$ it decreases strictly from a positive to a negative
value, with negative derivative in the interior. At every later
step the negative translation factor still forces a zero.
Two distinct zeros modulo $L$ would give two such zeros at the
preceding step, by applying Rolle's theorem with the exponential
integrating factor between consecutive zeros and their translates.
A zero with vanishing derivative would also give two zeros at the
preceding step, at that point and between it and its next translate.
This proves the first assertion by induction.

At a step of rate $c$ write $U(t)=F^{j-1}_t(-r)$. The first-order
equation and the translation factor give the initial value
\[
 H_j(r)=
 \begin{cases}
 \displaystyle\frac{\int_0^L\e^{-c(L-s)}U(s)\,ds}{-r-\e^{-cL}},
     &{\rm forward},\\[6pt]
 \displaystyle\frac{\int_0^L\e^{-cs}U(s)\,ds}{1+r\e^{-cL}},
     &{\rm backward}.
 \end{cases}
\]
As $r\downarrow0$, $F^0_t(-r)/r$ converges uniformly to a
function positive on $[0,L)$ and zero at $L$. As $r\to\infty$,
$F^0_t(-r)$ converges uniformly to a function negative on $(0,L]$
and zero at $0$. The displayed formulas and the first-order
equations give uniform convergence on $[0,L]$ with the same
respective normalizations at every step. At the small end the
limiting equation has terminal value zero, so a forward step
reverses the sign on $[0,L)$ and a backward step preserves it.
At the large end the limiting equation has initial value zero,
so a forward step preserves the sign on $(0,L]$ and a backward
step reverses it. Since $H_j(r)=-F^j_L(-r)/r$, this proves both
endpoint signs. It also shows that $F^j_0$ has a zero of order one
at zero and decays to order one at infinity.

We next bound the number of roots. The rational function $F^j_0$
has at most $2N+j$ simple poles, one per exponential in the two
half-line expansions. In particular the terms of $K_j$ at rate
$\mu_k$ on the right and left have coefficients $A_k,B_k$ of
signs $(-1)^{f_j},(-1)^{b_j}$, respectively. Indeed the initial
coefficients are $d_k/(2\mu_k)$ and the factors acquired at a
forward step are $(c-\mu_k)^{-1},(c+\mu_k)^{-1}$, interchanged
at a backward step. Their contributions from the nonzero lattice
sites are
\[
 A_k\frac{w_k}{z-w_k}+B_k\frac{w_k z}{1-w_k z}.
\]
The residues therefore have constant nonzero sign within each
of the two lists of poles $w_k$ and $1/w_k$. No pole from a step
rate lies between successive poles on either list.
There is a positive zero in each intervening interval, giving
at least $2N-2$ positive zeros. Since the endpoint orders allow
at most $2N+j-2$ nonzero finite zeros counted with multiplicity,
$H_j$ has at most $j$ positive roots counted with multiplicity.

Finally use induction on $j$, the initial case following from the
explicit formula. In a component between successive roots of
$H_{j-1}$, allowing $0,\infty$ as outer endpoints, let $S$ denote
its constant sign. Write $\eta=-1$ for a forward step and
$\eta=1$ for a backward step. At the left endpoint $H_j$ has
sign $\eta S$, and at the right endpoint it has sign $-\eta S$,
interpreting outer signs as limits of signs. At finite positive
endpoints this follows from the initial value formulas and the
inductive sign rule on the open cell. At the outer endpoints it
follows from the counts $f_j,b_j$. Thus all $j$ components contain
a root, exhausting the bound, and each root is simple. At such a
root $r$, the first-order equation gives
$\partial_t F^j_t(-r)|_{t=0}=-\eta H_{j-1}(r)$, of sign
$-\eta S$. This is the sign of $H_j$ immediately to the right of
$r$ and of $F^j_t(-r)$ on the entire open cell by uniqueness of
its zero modulo $L$. Away from a root the sign rule is continuity.

At the last step $F_0(z)=F_0(1/z)$ by evenness. The nonzero finite
zeros have all been counted and are simple, so the negative ones
form reciprocal pairs and none equals $-1$. This gives the lists
in the statement. At a root $r$ of $H_{2m}$ the residue at $-r$
is $-F_t(-r)/H_{2m}'(r)<0$ by the sign rule.
\end{proof}
\subsubsection{The phase of the first antiperiodic harmonic}

We need quantitative information about the second pair of roots
because one pair can disappear when a boundary moment vanishes.
The relevant scale will be the exponential with the second largest
Green rate. We obtain a bound independent of the mixture by retaining
only the four largest Green rates in a Fourier coefficient.

\begin{lemma}\label{lem:strongroot}
Assume \eqref{eq:latticerange} and $L\geqslant\pi/W$. Put
\[
 c_1=\beta-2,\quad c_2=\beta-4,\quad
 u_j=\e^{-c_j L}\quad{\rm for}\quad j=1,2,\quad q=\e^{-\beta L},\quad
 \Lambda=\beta+c_2 .
\]
For every finite mixture of Lemma~\ref{lem:gridroot},
\begin{equation}\label{eq:firstphase}
 \rho_2>\e^g u_2>q+2u_2>3q,
 \quad
 g=\begin{cases}1.10& L\leqslant 0.30,\\0.95& L>0.30.\end{cases}
\end{equation}
\end{lemma}
\begin{proof}
Write $C=c_2L$. Since $c_2\geqslant a+m\geqslant7$, we have
\[
 C\geqslant\max\{7L,\pi^2/(2L)\},\quad \Lambda L=2C+4L .
\]
In particular $C\geqslant\pi\sqrt{7/2}>g$.
Since $q/u_2=\e^{-4L}<1$, the last two inequalities in
\eqref{eq:firstphase} follow from $\e^{1.10}>3$ for $L\leqslant0.30$
and $\e^{0.95}>2+\e^{-1.20}$ for $L>0.30$.

It remains to find two zeros of $F_0(-\e^h)$ in $0<h<C-g$.
\emph{A sign criterion.}
For real $h\geqslant0$ the real function
$f_h(t)=\e^{-ht/L}F_t(-\e^h)$ is antiperiodic with shift $L$.
For odd integers $k$ its Fourier coefficients are
\[
 C_k(h)=\frac1L\int_0^L f_h(t)\e^{-\ii k\pi t/L}\,\ud t
       =\frac1L\widehat K_f((k\pi-\ii h)/L).
\]
Unfolding gives the formula near zero, and rational continuation
of $F_t$ gives it for all real $h$, since neither side has a pole
there. The coefficients are absolutely summable. For $h>0$ each
summand of $\widehat J((\pi-\ii h)/L)$ has positive imaginary part,
so $C_1(h)$ never vanishes. Let $\theta(h)$ be its continuous
argument starting at zero.
Each Green factor of scaled rate $t_i=a_i L$ contributes
\[
 \Phi_h(t_i)=\arctan\frac{h+t_i}{\pi}+\arctan\frac{h-t_i}{\pi}.
\]
The contribution of $J$ is in $(0,\pi/2)$ for $0<h<\beta L$,
since all its summands are in the open first quadrant.

Whenever $\theta(h)$ is an integral multiple of $\pi$, the sign
of $F_0(-\e^h)$ is the sign of $\cos\theta(h)$. Indeed the sine
moment vanishes, so the unique zero from Lemma~\ref{lem:gridroot}
must be at some $t_0\in(0,L)$. In the cosine moment subtract
$\cot(\pi t_0/L)\sin(\pi t/L)$ from the cosine. The new factor
has just the sign change from positive to negative at $t_0$.
In particular the initial sign at $h=0$ is positive.

\emph{The four largest rates.}
Put $h_*=C-g>0$. We show that
\[
 \frac{\theta(h_*)}{\pi}>
 \begin{cases}
 1.53 & 0<L\leqslant1,\\
 1.65 & 1<L<2,\\
 2 & L\geqslant2.
 \end{cases}
\]
The four rates in question are $t=C+jL$ for
$j\in\mathcal J=\{-4,-2,0,2\}$. Every omitted angle is positive.
In $\Phi_{h_*}(t)$ bound the first arctangent from below by
$\pi/2-\pi/(h_*+t)$. The arguments of the second arctangents pair
about the mean $(L-g)/\pi$. For a nonnegative mean the sum of
a pair is nonnegative. For a negative mean it is smallest when
the arguments coincide, by differentiation. Consequently
\begin{equation}\label{eq:fourangle}
 \frac{\theta(h_*)}{\pi}\geqslant
 2-\sum_{j\in\mathcal J}\frac1{2C+jL-g}
 -\frac4\pi\arctan\frac{(g-L)_+}{\pi}.
\end{equation}
For $L\leqslant0.30$ the sum is at most
$4L/(\pi^2-4L^2-1.10L)<0.437L$.
At $L=0$ the expression $2-(4/\pi)\arctan((1.10-L)/\pi)$
exceeds $1.57$, and its derivative is at least $0.36$ up to $0.30$.
This proves the first bound there.

Let $L_0=\pi/\sqrt{14}<0.84$. For $0.30<L\leqslant L_0$ the sum in
\eqref{eq:fourangle} is at most
\[
 L\sum_{j\in\mathcal J}\frac{1}{\pi^2+jL^2-0.95L}
 \leqslant L\sum_{j\in\mathcal J}\frac{1}{\pi^2+jL_0^2-0.95L_0}
 <0.497L .
\]
Indeed the two terms with indices $\pm2$ increase as a pair,
by adding the fractions. The other terms increase individually.
Thus the lower bound is at least
$2-0.497L-4(0.95-L)/\pi^2>1.53$.
For $L\geqslant L_0$ substitute $C=7L$ in \eqref{eq:fourangle}.
This lower bound is increasing, agrees with the preceding estimate
before rounding at $L_0$, and exceeds $1.65$ at $L=1$.

For $L\geqslant2$ use the four angles directly with $C=7L$ and $g=0.95$.
Their sum is increasing. In the second arctangents the terms with
indices $\pm2$ again increase as a pair. At $L=2$ the sum is
\[
 \sum_{j\in\mathcal J}
 \left(\arctan\frac{28+2j-0.95}{\pi}
          -\arctan\frac{2j+0.95}{\pi}\right)>2.03\pi .
\]
These elementary numerical comparisons follow, for instance, from
$3.14159<\pi<3.14160$ and the alternating series for the arctangent
through degree $15$ with the next term as error, reducing first by
reciprocity and the addition formula at $\pi/4$ to arguments of
modulus at most $1/2$.

\emph{The higher harmonics.}
If $\theta(h_*)\geqslant2\pi$, the signs at phases $0,\pi,2\pi$ suffice.
Otherwise $L<2$. The ratio of the modulus of harmonic $k$ to that
of harmonic one for a single Green factor is
\[
 \prod_{\pm}\left(\frac{\pi^2+(h_*\pm t)^2}
 {k^2\pi^2+(h_*\pm t)^2}\right)^{1/2}\leqslant1 .
\]
The ratio for the mixture is at most $\sqrt2$, by the first-quadrant
property for the first harmonic and the triangle inequality.
Retain the minus sign for each of the four selected rates to obtain
\[
 \sum_{k\geqslant3,\ k\ {\rm odd}}\frac{|C_k(h_*)|}{|C_1(h_*)|}
 \leqslant\sqrt2\left(\frac{\pi^4}{96}-1\right)
 \prod_{j\in\mathcal J}\sqrt{1+\frac{(g+jL)^2}{\pi^2}} .
\]
For $L\leqslant1$ all four absolute values $|g+jL|$ are at most $3.05$,
so the right side is below $0.08<\cos(1.53\pi)$. For $1<L<2$
use $7.05,3.05,0.95,4.95$ respectively. This gives
$0.14$ as an upper bound, below $\cos(1.65\pi)$.
Thus 
\[
 F_0(-\e^{h_*})=2\operatorname{Re}\sum_{k\geqslant1,\ k\ {\rm odd}}
 C_k(h_*)>0.
\]
At an earlier phase $\pi$ the sign was negative.
Reciprocity gives $\rho_2>\e^{-h_*}$, as required.
\end{proof}

\subsubsection{Removing a reciprocal pair}

Put $\rho=\rho_1$, $q=\exp(-\beta L)$ and write
\[
 B(z)=\frac1{F_0(-z)},\quad
 B_*(z)=(1-\rho z)(1-\rho/z)B(z).
\]
All Laurent coefficients below are taken about the unit circle.
For the finite-mixture arguments below we assume $m\geqslant2$ and
$\rho_2>3q$, as guaranteed by Lemma~\ref{lem:strongroot} in our
parameter range.

\begin{lemma}\label{lem:remove}
The coefficients $b^*_j$ of $B_*$ are strictly positive and
$b^*_{j\pm1}\geqslant(\rho_2-q)b^*_j$. Suppose
$S(z)=\sum s_jz^j$ is a real Laurent polynomial with
$s_0=1$, $s_j\leqslant0$ for $j\ne0$, and $S(\rho),S(1/\rho)\geqslant0$.
Then the coefficients $c_j$ of $BS$ satisfy
\[
 c_j>0,\quad c_{j\pm1}\geqslant(\rho_2-q)c_j.
\]
\end{lemma}
\begin{proof}
By the pole and zero description, $B_*(z)$ is a positive constant
times $E(z)E(1/z)$ with
\[
 E(z)=\frac{\prod_{i=0}^{m-1}(1+\e^{-a_iL}z)}
 {\prod_{i=2}^m(1-\rho_i z)}
 R(z),\quad R(z)=\frac{\prod_{k=1}^N(1+w_kz)}
 {\prod_{k=1}^{N-1}(1+v_kz)},\quad w_k=\e^{-\mu_k L}.
\]
The constant is positive by evaluation at $z=-1$.
Interlacing gives

\[
 R(z)=1+\sum_{i=1}^N h_i z/(1+v_i z)
\]
with $v_N=0$ and
$h_i>0$. Indeed the residues of $(R(z)-1)/z$ at the finite
poles are positive, as is its limit at infinity.
Also $\sum h_i=R'(0)\leqslant w_1\leqslant q$. In
$R(z)/(1-\rho_2 z)$ the coefficient of degree $n$ lies between
$\rho_2^n$ and $\rho_2^n(1+q/\rho_2)$ by alternating geometric
summation. Thus each successive ratio is at least $\rho_2-q$.
Multiplication by any series with nonnegative coefficients preserves
this one-sided lower bound. Using both orientations proves the first
assertion.

The inverse of $(1-\rho z)(1-\rho/z)$ has coefficients
$\rho^{|j|}/(1-\rho^2)$. For $j\geqslant0$ we have
\[
 \sum_{k=-\infty}^{\infty}\rho^{|j-k|}s_k\geqslant \rho^j S(1/\rho)
\]
since each $k>j$ has $s_k\leqslant0$. Reflection gives the other half.
The resulting sequence is nonnegative and nonzero. Convolving it
with $b^*$ gives the remaining assertions.
\end{proof}

\subsubsection{Counting zeros with a possible loss at either end}

The use of Rolle's theorem through the Green factors is closely
related to the sign-change bound in \cite[Lemma~3.8]{Koe}.
Here we count on a long finite interval. A zero lost at an end
matters because it can prevent the leading term of a tail from
vanishing as the prescribed zeros move.

For $S$ as in Lemma~\ref{lem:remove} put
\[
 Y_j(x)=\sum_{k=-\infty}^{\infty}(-1)^k c_k K_j(x-kL).
\]
Write $d_L,d_R$ for the indicators of $S(\rho)=0$ and
$S(1/\rho)=0$, respectively. In particular
$Y_{2m}(kL)=(-1)^k s_k$ by the convolution identity.

\begin{lemma}\label{lem:gridcount}
For sufficiently small fixed $\delta>0$ and all sufficiently large
integers $M$, $Y_{2m}$ has at most $2M-1-d_L-d_R$ zeros on
$[-ML+\delta,ML+\delta]$, counting each nonsimple zero twice.
\end{lemma}
\begin{proof}
At stage zero each grid value has strict sign $(-1)^k$.
Indeed for each exponential the two tails there together have modulus
at most $2c_kq/(\rho_2-q)<c_k$, omitting the common normalization.
On each gap the sums from the two sides have opposite signs by the
same alternating series estimate. One decreases in modulus and the
other increases, so there is exactly one simple zero. Uniformly
in $k$, the first $\delta$ of each gap is free of zeros if $\delta$
is small, by the uniform strict margin and the finite number of
rates. Hence the initial count is $2M$.

For the boundary signs observe that $Y_j(kL+\delta)$ is the
coefficient of $z^{-k}$ in
\[
 F^j_\delta(z)\frac{S(-1/z)}{F_0(z)} .
\]
All poles of $F^j_\delta$ away from zero and infinity are removed
by the denominator. At the right end the leading pole is $-r_R$,
$r_R=\rho_{1+d_R}$. At the left it is $-r_L$,
$r_L=1/\rho_{1+d_L}$. Indeed the other inner positive roots have
moduli at most $q$, and $S(\e^t)$ is strictly concave unless $S=1$.
Consequently if one boundary moment is zero the next one on that
side is strictly negative. The factors $F^j_\delta$ are nonzero at
these poles by Lemma~\ref{lem:gridroot}. Expanding the simple poles
on the annulus now shows that at each end the sign for sufficiently
large $M$ is the sign of $F^j_\delta(-r)$ times a sign independent
of $j$, with $r$ the corresponding radius.

Let $N_j(r)$ count the negative roots of $F^j_0$ of modulus
strictly greater than $r$ and put $\Delta_j=N_j-N_{j-1}$.
This takes values in $\{0,1\}$ by interlacing. Lemma~\ref{lem:gridroot}
gives the sign of $F^j_\delta(-r)$ as $(-1)^{b_j+N_j(r)}$.
The indicator of a sign difference between successive stages is
therefore $\Delta_j(r)$ in a forward step and $1-\Delta_j(r)$ in
a backward step.

Count a zero of $Y_j$ with weight one if simple, two otherwise,
and denote the count by $Z_j$. Each function is piecewise analytic
on the finite interval, with no open zero interval by the differential
equations. None of the boundary values vanish. In a forward step
$(\partial+c)Y_j=Y_{j-1}$, weighted Rolle gives at least $Z_j-1$
distinct preceding zeros from the zeros and intervening intervals.
There is one more before the first zero if the signs at the left end
agree, and one more after the last if those at the right disagree,
by the mean value theorem applied to $\e^{cx}Y_j$. For a backward
step interchange the ends. The counts are positive for large $M$
by the alternating leading terms at infinity. Hence in either case
\[
 Z_j-Z_{j-1}\leqslant\Delta_j(r_L)-\Delta_j(r_R).
\]
Summation gives the claim since $N_{2m}(r_L)=m-1-d_L$ and
$N_{2m}(r_R)=m+d_R$.
\end{proof}

\subsubsection{Moving the prescribed zeros}\label{sec:valuemove}

Fix $P\geqslant1$ and prescribe points
$x_k\in(kL,(k+1)L)$ for $1\leqslant k\leqslant P$ and
$x_k\in((k-1)L,kL)$ for $-P\leqslant k\leqslant-1$.
We claim that there is a polynomial $S$ as above, supported in
$[-P,P]$, for which $Y_{2m}$ vanishes at all $x_k$.
In fact move the points linearly from $kL$ to $x_k$ with parameter
$0\leqslant t\leqslant1$. Solve the $2P$ linear equations for the $s_k$,
$0<|k|\leqslant P$. At $t=0$ the system is diagonal and $S=1$.
The count in Lemma~\ref{lem:gridcount} is saturated by the grid
zeros other than the origin. Hence they are all simple, there are
no other zeros and the sign near zero is positive. In particular
the sign of $Y_{2m}$ immediately beyond $kL$ in the outward
direction is $(-1)^k$. Differentiating the moving equations at
$t=0$ gives $s_k'(0)<0$ for all these indices.

Continue while the two moments are positive and all free $s_k$
are negative. The closed inequalities imply $|s_k|\leqslant\rho^{|k|}$,
so a solution with weak inequalities exists at any first obstruction
by taking a subsequence. For $t>0$ these inequalities must be strict.
Indeed the prescribed zeros together with the unchanged outer grid
zeros already number $2M-1$. A zero moment lowers the upper bound
and a zero free coefficient gives an additional zero at its grid
point. Either is impossible. A singular system is impossible too,
since one could add a multiple of a nonzero null vector until
reaching the boundary of this bounded polytope. This proves the
claim by continuation. The prescribed and unchanged zeros are
all simple, with no others.

\subsubsection{Two consecutive negative modes}

Throughout the remaining lattice argument assume the hypotheses
of Lemma~\ref{lem:strongroot}. 
Put $r=1/\rho$, $r_2=1/\rho_2$ and, for $0<t<L$,
\[
 C(t)=F_t(-\rho),\quad A(t)=-F_t(-r),\quad A_2(t)=F_t(-r_2).
\]
All three are strictly positive by Lemma~\ref{lem:gridroot}.

\begin{lemma}\label{lem:gridmodes}
On the open cell $(A/C)'>0$ and $(A_2/A)'>0$.
\end{lemma}
\begin{proof}
Use any positive linear combination of the two functions $F_{\cdot}(-u),F_{\cdot}(-v)$
with radii $u<v$ equal to $\rho,r$ or to $r,r_2$.
At stage zero its sources have amplitudes $d_k=d u^k+e v^k$
with $d,e>0$, after taking out $(-1)^k$. Since
$d_{k\pm1}\geqslant\rho_2d_k$, the series at stage zero converges and
the argument of Lemma~\ref{lem:gridcount} gives $2M$ initial zeros.
Subsequent stages are defined by rational continuation of the two
modes, which satisfies the first-order equations by continuation.
The boundary signs used in that lemma are now determined by
$u$ on the left and $v$ on the right. Thus the final count is at
most $2M+N_{2m}(u)-N_{2m}(v)=2M+1$. Every lattice point is a
zero. Choose the positive coefficients to get a zero at any given
point of $(0,L)$. This zero must be simple. For the first pair
the combination is positive on the far left of the sequence of
open cells after removing $(-1)^k$, and negative on the far
right. For the second pair the signs are reversed. By the saturated
count all grid zeros are simple, so the first combination crosses
downwards in $(0,L)$, the second upwards. This proves both claims.
\end{proof}
\subsubsection{A differentiated source between lattice sites}
\label{sec:gridder}

We now prepare the test for an interior contact. In a gap between
sources, each exponential of the mixture $J$ receives contributions
from the sources to its left and to its right. We will need the signs
of both of these sums, even in the gap containing the differentiated
source. Lemma~\ref{lem:gridprim} states the precise inequalities.
We first construct interpolants for a single lattice value and for
the values of an exponential cut off on one side.

Continue with the finite mixtures of Lemma~\ref{lem:gridroot}.
We take the first two steps backward, in order of decreasing rates.
For this calculation $c_1,c_2$ denote the two largest Green rates
$a_{m-1},a_{m-2}$, respectively. Recall that
\[
 c_1=\beta-2,\quad c_2=\beta-4,\quad u_j=\e^{-c_j L}\ (j=1,2),
 \quad \Lambda=\beta+c_2 .
\]
The first step gives a concave function after an exponential change
of unknown. At the second step we will only need an inequality
between the two values at each node. This allows the number of zeros
in a cell to vary, with an exact cancellation over consecutive cells.
Keep the notation $r,A,C$ of Lemma~\ref{lem:gridmodes} and write

\[
 B(z)=\sum_{i=-\infty}^{\infty} B_i z^i=1/F_0(-z)
\]
on the unit circle. In particular
$B_i=B_{-i}$. The cardinal functions with alternating normalization
at stage $j$ are
\[
 U_i^j(t)=\sum_{k=-\infty}^{\infty}(-1)^k B_{i-k} K_j(t-kL),\quad
 U_i=U_i^{2m},\quad U_i(kL)=(-1)^i\ind_{k=i}.
\]
For an integer $i$ and $0\leqslant w\leqslant q$ put
\[
\begin{gathered}
 T_n=\sum_{l=0}^{\infty}(-w)^l B_{n-l},\quad V_i=V_i^{2m},\\
 V_i^j(t)=\sum_{l=0}^{\infty}(-w)^l U_{i-l}^j(t)
 =\sum_{k=-\infty}^{\infty}(-1)^k T_{i-k} K_j(t-kL).
\end{gathered}
\]
When $w=\e^{-\mu L}>0$ this gives the useful grid values
\[
 V_i(kL)=
 \begin{cases}(-1)^i\e^{\mu(k-i)L},&k\leqslant i,\\0,& k>i.\end{cases}
\]
Thus, on dividing by the uncut exponential including its sign, we
obtain the values $1$ to the left of the cut and $0$ to its right.
Adding a multiple of a mode vanishing on the lattice preserves these
values. Rolle's theorem then supplies a critical point in every gap
but one. This explains the differentiated count in
Lemma~\ref{lem:gridweight} and its use in Lemma~\ref{lem:gridratios}.

\smallskip
\noindent{\bf Comparisons with a lattice mode.} Partial fractions give $B_n\sim D\rho^n$ as $n\to+\infty$
with $D>0$, by simplicity and Lemma~\ref{lem:remove}.
Let $R=r$ or $R=\rho$, and set
\[
 D_i(R)=\frac{D R^{-i}}{1+wR},\quad
 Z_j(x)=s F^j_x(-R)-V_i^j(x),\quad s\geqslant D_i(R).
\]
The formal grid coefficients are $(-1)^k b_k$ with
$b_k=s R^k-T_{i-k}$. We need the following slightly stronger
form of positivity. Let $(\mathsf S f)_k=f_{k+1}$ and $d=\rho_2-q$.
Then
\begin{equation}\label{eq:gridb}
 \begin{gathered}
 b=(I+u_1\mathsf S)(I+u_2\mathsf S)\widetilde b,\quad
 \widetilde b_k>0,\quad\widetilde b_{k\pm1}\geqslant d\,\widetilde b_k,\\
 b_k>0,\quad b_{k\pm1}\geqslant d\,b_k .
 \end{gathered}
\end{equation}
Thus two factors can be transferred from the coefficients to the
kernels. The same representation holds for any $b_k=R_*^k$ with
$\rho_2\leqslant R_*\leqslant1/\rho_2$, by dividing by
$(1+u_1R_*)(1+u_2R_*)$.

First consider the coefficients of
\[
 \widetilde B_*(z)=\frac{B_*(z)}{(1+wz)(1+u_1z)(1+u_2z)} .
\]
They are positive with both adjacent ratios at least $d$.
Indeed, in the positive powers of $z$ in the product of
Lemma~\ref{lem:remove}, the two factors $1+u_1z,1+u_2z$ cancel.
For the remaining rational factor $R(z)$ in that lemma set
\[
 \frac{R(z)}{1+wz}=\sum_{n=0}^{\infty}a_nz^n,\quad
 \frac{R(z)}{(1+wz)(1-\rho_2z)}=\sum_{n=0}^{\infty}f_nz^n .
\]
For $n\geqslant1$ the partial fractions there give
\[
 a_n=(-1)^n\left(w^n-\sum_j h_j\sum_{\ell=0}^{n-1}
                           w^\ell v_j^{\,n-1-\ell}\right),
 \quad |a_n|\leqslant n q^n.
\]
Indeed both quantities being subtracted are between zero and $nq^n$.
Since $f_0=1$, the recursion $f_n=\rho_2 f_{n-1}+a_n$ gives
$f_n\geqslant d f_{n-1}$ by induction. At the induction step use
$f_{n-1}\geqslant d^{n-1}$, $d>2q$ and $n\leqslant2^{n-1}$.
The remaining factors preserve the bound in this direction.
The negative powers give the other direction as before.

We now recover \eqref{eq:gridb}. The coefficients of
$[(1-\rho z)(1-\rho/z)]^{-1}$ are $\rho^{|n|}/(1-\rho^2)$.
On the other hand, $D=B_*(r)/(1-\rho^2)=B_*(\rho)/(1-\rho^2)$
by the residue at $r$ and symmetry. Thus, writing $p_j$ for the
coefficients of $B_*(z)/(1+wz)$, we have
\[
 \frac{D R^{-n}}{1+wR}-T_n
   =\sum_j p_j\,\frac{R^{j-n}-\rho^{|n-j|}}{1-\rho^2}.
\]
For either choice of $R$ the factor multiplying $p_j$ is nonnegative
and is strictly positive on one side of $n$. The sum converges
absolutely since $\rho_2<R<1/\rho_2$. With $n=i-k$ the left side
is $b_k$ at $s=D_i(R)$. Replacing $p_j$ by the coefficients of
$\widetilde B_*$ in the sum gives $\widetilde b_k>0$ with both
adjacent ratios at least $d$, by shifting the index. Restoring
the factors $1+u_1z,1+u_2z$ gives precisely the two shifts in
\eqref{eq:gridb}, since $n=i-k$. Finally $(s-D_i(R))R^k$ has
the same representation by the geometric case above.

For fixed $x$ the exact coefficient identity is
\begin{equation}\label{eq:gridVid}
 V_i^j(kL+x)=[z^{-k}]\,
 \frac{F_x^j(z)}{F_0(z)}\frac{(-z)^{-i}}{1-wz}.
\end{equation}
Indeed the sum of the grid coefficients of $V_i^j$ with powers
$z^{-k}$ is $(-z)^{-i} B(-z)/(1-wz)$. The quotient removes all
kernel poles other than zero and infinity. At the two largest inner
negative zeros of $F_0$ and their reciprocals, the leading terms
in the two tails of $V_i^j(kL+x)$ are therefore exactly the terms
for $(-1)^k T_{i-k}$ multiplied by $F^j_x$ evaluated at the
corresponding pole. The rule also holds after differentiation in
$x$. The extra pole $1/w$, if present, is farther out, since
$w\leqslant q<\rho_2$. The coefficients at all four negative poles
before multiplication are nonzero.
In fact $B_*(z)$ has no pole before the next positive pole at
$1/\rho_2$ as $z$ increases from $r$. In the product for $B(z)$,
the factor $1-\rho z$ is the only one with negative sign there
after removal of $1-\rho_2 z$. Thus the second geometric term
of $B_n$ at $+\infty$ has negative coefficient, and likewise at
$-\infty$ by symmetry. Division by $1+wz$ preserves these signs.
The leading term of
$T_{i-k}$ at $k\to-\infty$ is $D_i(r)r^k$, and at $k\to+\infty$
it is $D_i(\rho)\rho^k$. Thus the boundary radii $R_L,R_R$ for
$Z_j$ at $-\infty,+\infty$ are as follows.
\begin{center}
\renewcommand{\arraystretch}{1.25}
\begin{tabular}{lcc}
\toprule
 Case & $R_L$ & $R_R$\\
\midrule
 $s>D_i(R)$ & $R$ & $R$\\
 $s=D_i(r)$ and $R=r$ & $1/\rho_2$ & $r$\\
 $s=D_i(\rho)$ and $R=\rho$ & $\rho$ & $\rho_2$\\
\bottomrule
\end{tabular}
\end{center}
More precisely, as $k\to-\infty$ or $+\infty$, respectively,
\[
 \frac{Z_j(kL+x)}{(-1)^k b_k}\longrightarrow F^j_x(-R_*)
 \quad{\rm where}\quad R_*=R_L\ {\rm or}\ R_R
\]
uniformly on $[0,L]$, including at zeros of the limit. Indeed the
finite partial fractions in \eqref{eq:gridVid} give convergence of
the coefficients in the fixed finite span of exponentials on the
cell. The same holds for derivatives taken from within the cell.

\smallskip
\noindent{\bf A comparison after two backward steps.} We now use the factors retained in \eqref{eq:gridb}. Applied to a
one-sided Green kernel, the corresponding differences cut its
integration interval down to one cell. This gives a comparison of
the first two stages at the nodes even when neither stage is known
to have a prescribed sign there.

\begin{lemma}\label{lem:twonodes}
For $Z_j$ as above and also for $Z_j=F^j_{\cdot}(-R_*)$ with
$R_*\in\{\rho,1/\rho,\rho_2,1/\rho_2\}$,
\begin{equation}\label{eq:twonodes}
       (-1)^k\big[Z_1(kL)-\Lambda Z_2(kL)\big]>0
       \quad{\rm for all}\quad k\in\Z.
\end{equation}
\end{lemma}
\begin{proof}
It suffices to treat a single summand $J_\nu(x)=\e^{-\nu|x|}$,
$\nu\geqslant\beta$, of the initial mixture. All interchanges below are
absolutely convergent. Indeed $b_{k+j}\leqslant b_k d^{-|j|}$ by
\eqref{eq:gridb}, and likewise for $\widetilde b$ and for the
geometric coefficients. For this summand the kernels through the
first two backward steps decay at least at rate $c_2$ at both ends.
The sums are therefore dominated at each fixed $k$ by a constant
times $\sum_{j=-\infty}^{\infty}(u_2/d)^{|j|}$, with $d>2u_2$ by \eqref{eq:firstphase}.
For 
\[
 (\mathcal B_c f)(x)=\int_0^\infty \e^{-cs}f(x+s)\,\ud s,
\]
\[
 (\mathcal B_c f)(x)-\e^{-cL}(\mathcal B_c f)(x+L)
       =\int_0^L\e^{-cs}f(x+s)\,\ud s .
\]
Indeed, transferring $I+u\mathsf S$ from the coefficients to a
kernel replaces the kernel $f(x)$ by $f(x)-u f(x+L)$, by reindexing
the alternating sum. Thus the two factors in \eqref{eq:gridb} restrict
the two backward integrations in $Z_2$ to $[0,L]$. For $Z_1$ only
the first integration is present and the second difference remains.
Define
\begin{align*}
 A_j&=\int_0^L\e^{-c_1s}J_\nu(s-jL)\,\ud s,\\
 D_j&=\int_{[0,L]^2}\e^{-c_1s-c_2t}J_\nu(s+t-jL)\,\ud s\,\ud t,\\
 M_j&=A_j-u_2 A_{j-1}-\Lambda D_j .
\end{align*}
The contribution to the left side of \eqref{eq:twonodes} is exactly

\[
 \sum_{j=-\infty}^{\infty}(-1)^j\widetilde b_{k+j} M_j.
\]
We prove its positivity
by summing the two alternating tails separately.

Put $w_\nu=\e^{-\nu L}$. For $j\leqslant0$ direct integration gives
\[
 M_j=w_\nu^{-j} A_0(1-u_2w_\nu)
                \left(1-\frac{\Lambda}{\nu+c_2}\right)\geqslant0 .
\]
The alternating sum over $j\leqslant0$ is nonnegative since $w_\nu<d$.
For $j\geqslant2$ we have $M_j=w_\nu^{j-2}M_2$, where
\[
 M_2=(w_\nu-u_2)A_1-\Lambda D_2<0 .
\]
It remains to compare $M_2$ with $M_1$.

Write 
\[
 I_i=\int_0^L \e^{-(\nu-c_i)s}\,\ud s
\]
for $i=1,2$.
Then $A_1=u_1 I_1$ and $D_2=u_1u_2 I_1I_2\leqslant u_2 L A_1$.
For $D_1$ retain the triangle $s+t\leqslant L$ and put $r=L-s-t$.
Since $c_1-c_2=2$,
\[
 \frac{D_1}{A_1}\geqslant
 \frac1{I_1}\int_0^L\e^{-(\nu-c_1)r}
                \int_0^{L-r}\e^{2t}\,\ud t\,\ud r
 \geqslant \frac L2+\frac{L^2}4 .
\]
Indeed the inner integral is at least $(L-r)+(L-r)^2$.
The decreasing probability density $\e^{-(\nu-c_1)r}/I_1$ has
mean at most $L/2$, so the bound follows by convexity. Since
$\Lambda L^2\geqslant 2(a+m)L^2\geqslant\pi^2>6$, we obtain
\[
 -2M_1\geqslant(\Lambda L+\Lambda L^2/2-2)A_1
    >(1+\Lambda L)A_1\geqslant |M_2|/u_2 .
\]
Thus $M_1<0$ and $|M_2|/|M_1|<2u_2<d$. The first two terms
of the alternating sum for $j\geqslant1$ have strictly positive sum,
since $\widetilde b_{k+2}\leqslant\widetilde b_{k+1}/d$. Each subsequent
pair has positive sum since $w_\nu<d$.
Summing with the positive mixture weights proves the claim.
\end{proof}

\begin{lemma}\label{lem:gridweight}
Fix the mixture and $i,w,R,s$ as above. For sufficiently small fixed $\delta>0$ and all sufficiently large
integers $M$, the function $Z_{2m}$ has at most
$2M-\ind_{s=D_i(R)}$ zeros on $[-ML+\delta,ML+\delta]$,
counting nonsimple zeros twice. For $w>0$ the same bound holds
for $(\partial_x-\mu)Z_{2m}$, where $w=\e^{-\mu L}$.
\end{lemma}
\begin{proof}
For $Z_{2m}$ apply the proof of Lemma~\ref{lem:gridcount}
with \eqref{eq:gridb} for the alternating sums at stage zero
and the radii just computed. The initial convolution converges
since $q<d$. The subsequent stages satisfy the required first-order
equations by rational continuation, whether or not the pure mode
has a convergent convolution on the line. The change in the count
is bounded by $N_{2m}(R_L)-N_{2m}(R_R)=-\ind_{s=D_i(R)}$.

\emph{The differentiated count starts at stage two.}
Suppose $w>0$ and write $\mathcal Q_j=(\partial_x-\mu)Z_j$.
The key point is that one cell may contribute two zeros and its
neighbor none. We keep the endpoint terms until the final count.
In the cell $kL\leqslant x\leqslant(k+1)L$ use the reversed variable
$y=(k+1)L-x$ and set
\[
 F(y)=(-1)^{k+1}\e^{c_1 y}Z_1(x),\quad
 V(y)=(-1)^{k+1}\e^{c_2 y}Z_2(x).
\]
The two first-order equations give
\begin{align*}
 F'(y)&=(-1)^{k+1}\e^{c_1y}Z_0(x),\quad V'(y)=\e^{-2y}F(y),\\
 G(y)&:=(-1)^k\e^{c_2 y}\mathcal Q_2(x)
             =V'(y)+(\mu-c_2)V(y),\\
 G'(y)&=\e^{-2y}\big[F'(y)+(\mu-c_1)F(y)\big].
\end{align*}
We have $F'(0)>0>F'(L)$ and $F''<0$ in the open cell.
Indeed $d>2q$ gives the strict nodal signs at stage zero.
For each rate $\nu$, its contribution to $F'$ is
$A\e^{-(\nu-c_1)y}-B\e^{(\nu+c_1)y}$ with $A,B>0$ by alternating
summation on the two sides. At $x=(k+1)L$ and $x=kL$,
Lemma~\ref{lem:twonodes} gives $F(0)>\Lambda V(0)$ and
$F(L)<\Lambda\e^{2L}V(L)$, respectively. In particular,
\begin{equation}\label{eq:endimp}
 F(0)\leqslant0\ \Longrightarrow\ V(0)<0,\quad
 F(L)\geqslant0\ \Longrightarrow\ V(L)>0 .
\end{equation}

We claim that the number of zeros of $G$ on the closed cell, counting
nonsimple zeros twice, is at most the number of nonpositive endpoints
of $G$. On the increasing part of $F$ where $F\leqslant0$, the first
implication in \eqref{eq:endimp} gives $V<0$ by integration, so
$G<0$. While $F$ is increasing and positive we have $G'>0$.
On the decreasing part of $F$ we have
\[
  (\e^{2y}G')'=F''+(\mu-c_1)F'<0 .
\]
Thus $G$ can turn from increasing to decreasing at most once on
this last part. If $F$ is never positive, then $G$ stays negative.
Otherwise the positive set of $G$ is an interval, and its boundary
zeros are simple. A stationary zero can occur only at a strict
maximum with $G''<0$, in which case both endpoints are negative.
Finally, by \eqref{eq:endimp}, $G(0)=0$ forces $F(0)>0$, hence
$G'(0)>0$. Similarly $G(L)=0$ forces $F(L)<0$, hence $G'(L)<0$.
These possibilities give the claimed bound.

\emph{Summing the counts.}
Let $\epsilon_k$ be one if $(-1)^k\mathcal Q_2$ is positive
immediately to the right of $kL$, and zero otherwise. At a nodal
zero this sign is positive, by the preceding derivative test.
Assigning each nodal zero to the cell on its left gives on
$(kL,(k+1)L]$ the upper bound
\[
                   1-\epsilon_k+\epsilon_{k+1}.
\]
Indeed $G(L)$ has the sign of $(-1)^k\mathcal Q_2(kL)$ and
$G(0)$ the opposite of the corresponding sign at the next node.
At $kL$ we subtract a nodal zero from the closed-cell count,
so the left endpoint contributes $\ind_{G(L)<0}=1-\epsilon_k$.
The right endpoint contributes $\ind_{G(0)\leqslant0}=\epsilon_{k+1}$.
For a pure mode $Z_j=F^j_{\cdot}(-R_*)$, the translation
law forces at least one zero per half-open cell. Since $\epsilon_k$
is constant, there is exactly one and it is simple. Denote the
constant by $\epsilon(R_*)$.

Summing over $-M\leqslant k<M$ gives $2M-\epsilon_{-M}+\epsilon_M$
on $(-ML,ML]$. After moving both endpoints slightly to the right,
the bound on $[-ML+\delta,ML+\delta]$ becomes
\begin{equation}\label{eq:counttwo}
         2M-\epsilon(R_L)+\epsilon(R_R).
\end{equation}
Here is the detail concerning the displacement. At either end
$k=\pm M$, the functions $(-1)^k\mathcal Q_2(kL+\cdot)/b_k$
converge in $\mathcal C^1$ on a short right neighborhood of zero to the
corresponding pure mode after differentiation. This follows from
\eqref{eq:gridVid} and the two first-order equations, using also
the uniform convergence at stage zero. If the limiting value at
zero is nonzero the displacement changes no count or sign. If it
vanishes, the normalized derivative is strictly positive on a
short interval. For fixed small $\delta$ and large $M$ the sign
at $\delta$ is then positive and $(kL,kL+\delta]$ contains
$\epsilon(R_*)-\epsilon_k$ zeros. Subtract this correction on the
left and add it on the right to obtain \eqref{eq:counttwo}.

\emph{Cancellation with the remaining steps.}
For a boundary radius $R_*$ put
$P_j(x)=F^j_x(-R_*)$ and $Q_j=(\partial_x-\mu)P_j$.
At stage two $Q_2$ has one simple zero modulo $L$ by the count
just proved for a pure mode. This remains true for $Q_j$ at every
later stage. Indeed the $Q_j$ satisfy the same first-order equations
as the $P_j$ and have the same negative translation factor.
Two distinct zeros modulo $L$, or a nonsimple zero, would give at
least two zeros of $Q_{j-1}$ modulo $L$ by weighted Rolle, as in
Lemma~\ref{lem:gridroot}. Choose $\delta>0$ so small that all
relevant signs at $\delta$ are nonzero and fixed. Put $\lambda_j=1$
if $P_j(\delta)$ and $Q_j(\delta)$ have opposite signs, and zero
otherwise. Set $\Delta_j=N_j(R_*)-N_{j-1}(R_*)$.
Then $\lambda_{2m}=0$ since $P_{2m}(0)=0$ is simple.

At stage two the exact identity is
\begin{equation}\label{eq:countoffset}
      N_2(R_*)-\lambda_2+\epsilon(R_*)=1 .
\end{equation}
Indeed $P_1(\delta)-\Lambda P_2(\delta)>0$ by continuity from
\eqref{eq:twonodes}, so the signs $(-,+)$ are impossible.
Since $Q_2=-P_1-(\mu-c_2)P_2$, the two equal-sign cases also
determine the sign of $Q_2$.
As both steps are backward and $P_0(\delta)>0$, $N_2$ counts
agreements of successive signs. For $(+,+)$ we have $N_2=2$,
$Q_2<0$ and $\lambda_2=1$. For $(+,-)$ and $(-,-)$ we have
$N_2=1$ and $\lambda_2=\epsilon(R_*)$.

For $j\geqslant3$ we claim
\[
 \Delta_j=1\ \Longrightarrow\ \lambda_j=1,\quad
 \Delta_j=0,\ \lambda_{j-1}=0\ \Longrightarrow\ \lambda_j=0 .
\]
Both implications follow from the order of a maximum and a zero.
For a step of rate $c'$ put
\[
 f(x)=\e^{-\mu x}P_j(x),\quad
 g(x)=\pm\e^{-\mu x}P_{j-1}(x)=f'(x)+(\mu\pm c')f(x),
\]
with the upper signs in a forward step and the lower signs in a
backward step. In either case $\mu\pm c'>0$.
Change the signs of both functions, if necessary, so $f$ is positive
between the two consecutive zeros surrounding $\delta$. These zeros
are a distance $L$ apart. The functions $f,g$ and their derivatives
each have one simple zero modulo $L$.

Let $x_0$ be the maximum point of $f$ on this interval. At $x_0$
we have $g>0$ and $g'=f''<0$. At the right endpoint $g=f'<0$.
Thus the unique zero $x_1$ of $g$ in the interval lies to the
right of $x_0$. Moreover $g'(x_1)<0$, so $g'<0$ throughout
$[x_0,x_1]$, since two zeros of $g'$ there are impossible.
Now $\Delta_j=1$ means $g(\delta)<0$ by the sign rule in the proof of
Lemma~\ref{lem:gridcount}. Hence $\delta>x_1>x_0$ and
$\lambda_j=1$. If $\Delta_j=0$ and $\lambda_j=1$, then
$x_0<\delta<x_1$. Thus $g(\delta)>0>g'(\delta)$, giving
$\lambda_{j-1}=1$ as required.

Take the indicator of a sign difference of consecutive $Q$'s in
a forward step, and of agreement in a backward step. It is congruent
modulo two to $\Delta_j+\lambda_{j-1}-\lambda_j$. The two
implications show that the latter belongs to $\{0,1\}$, so equality
holds.
The sum from $j=3$ to $2m$ equals
\[
 N_{2m}(R_*)-N_2(R_*)+\lambda_2
       =N_{2m}(R_*)-1+\epsilon(R_*)
\]
by \eqref{eq:countoffset}. By the endpoint Rolle count of
Lemma~\ref{lem:gridcount}, we add this expression at the left
and subtract it at the right of \eqref{eq:counttwo}. Both endpoint
indicators cancel, leaving precisely

\[
 2M+N_{2m}(R_L)-N_{2m}(R_R)=2M-\ind_{s=D_i(R)}.
\]
\end{proof}

\smallskip
\noindent{\bf Monotonicity on either side of a cut.} Extend $A,C$ to the whole line by the formulas $-F_t(-r),F_t(-\rho)$. For $w>0$ put $E_i(t)=(-1)^i\e^{\mu(t-iL)}$. For $w=0$ use
$E_i=0$ when $t<iL$ only.
\begin{lemma}\label{lem:gridratios}
Away from the lattice, the following inequalities hold.
\begin{align}
 \frac{V_i(t)}{C(t)}&>D_i(\rho),&
 \left(\frac{V_i}{C}\right)'(t)&<0
 &&(t>iL),\label{eq:gridleft}\\
 \frac{E_i(t)-V_i(t)}{A(t)}&>D_i(r),&
 \left(\frac{E_i-V_i}{A}\right)'(t)&>0
 &&(t<(i+1)L,\ w>0).
 \label{eq:gridright}
\end{align}
For $w=0$ the second line holds on $t<iL$.
\end{lemma}
\begin{proof}
First let $w>0$. For either mode set
$G_s=V_i-sF_{\cdot}(-R)=-Z_{2m}$ and
$g_s(t)=G_s(t)/E_i(t)$. Its values at the nodes are $1$ through
$iL$ and $0$ thereafter. Every gap except the one starting at $iL$
therefore contains a critical point. In using
Lemma~\ref{lem:gridweight} for $g_s'$, these compulsory critical
points contribute at least $2M-1$ to the count. Indeed take the
gaps starting at $kL$, $-M\leqslant k<M$, except $k=i$. At the far
left the first $\delta$ of the first gap is free of critical
points, since the limiting boundary factor
$(\partial_x-\mu)F_x^{2m}(-R_L)$ is nonzero at $x=0$.
The convergence of the leading terms is uniform there by the
finite partial fractions in \eqref{eq:gridVid}.

At $s=D_i(R)$ the bound is saturated. Thus $g_s$ decreases
strictly with nonzero derivative from $1$ to $0$ in the exceptional
gap and each other gap contains just one simple critical point.
All nodal derivatives are nonzero. On the exceptional gap
$V_i-sC$ for $R=\rho$ and $E_i-V_i-sA$ for $R=r$ have sign
$(-1)^i$. Continuing to the right for the first function and to
the left for the second, these signs alternate at the simple grid
zeros and there are no other zeros, by the critical point count.
This proves both strict value bounds. At removable grid points in
the stated domains the quotients are strictly above the respective
thresholds as well, by simplicity.

For $s>D_i(R)$ there is room for at most one further critical
point, counted with the same weights. A level $s$ of the first
quotient in its domain corresponds to $g_s=0$, and a level $s$ of
the second to $g_s=1$. In either case a level point in an open
gap contributes at least one extra critical point by Rolle, since
the same level is taken at the adjacent endpoint on the relevant
side. More explicitly, $k$ level points in a nonexceptional gap give
$k+1$ Rolle intervals because both ends have that level. In the
exceptional gap they give $k$ intervals using its one matching end. A level at a removable grid point forces
$g_s'=0$ there and is also extra. An interior level with vanishing
derivative would give a second extra critical point at that point.
Consequently each quotient is injective after removal of its grid
singularities, and has nonvanishing derivative off the grid.
The first quotient tends to $+\infty$ as $t\downarrow iL$ and
the second as $t\uparrow(i+1)L$, fixing the directions.

For $w=0$, $G_s$ has grid values $(-1)^i\ind_{k=i}$.
Apply the undifferentiated count of Lemma~\ref{lem:gridweight}.
At equality the grid zeros other than $iL$ saturate the count, so
are simple and the only zeros. The sign at $iL$ yields the two
strict value inequalities by continuation in the indicated
directions. For $s>D_i(R)$ at most one extra zero is possible,
including double zeros at removable grid points. The same
injectivity argument applies, with both positive infinities now
at $iL$.
\end{proof}

\smallskip
\noindent{\bf One-sided exponential sums.} We return to the test itself and write $c_j$ for its lattice
coefficients. Fix $0<t<L$, $\eta\in\R$ and a Laurent
polynomial $S(z)=\sum_{k=-\infty}^{\infty} s_k z^k$ with $s_k\leqslant0$ for all $k$.
With $\mathcal D=\partial_t+\eta$, set
\[
 c_j=\sum_{k=-\infty}^{\infty} B_{j-k}s_k-\mathcal D U_j(t),\quad
 Y(x)=\mathcal D K_f(x-t)+\sum_{j=-\infty}^{\infty}(-1)^j c_j K_f(x-jL).
\]
Here $\mathcal D$ acts on the source coordinate $t$.
These coefficients decay exponentially, and direct convolution gives
$Y(kL)=(-1)^k s_k$. Define
\[
 M_R=\mathcal D A(t)+S(r),\quad M_L=-\mathcal D C(t)+S(\rho).
\]

\begin{lemma}\label{lem:gridprim}
If $M_R,M_L\geqslant0$, then all $c_j>0$. More precisely
\begin{align}
 c_j&\geqslant A(t)\left(\frac{U_j}{F_{\cdot}(-r)}\right)'(t)>0
 &&(j\geqslant1),\label{eq:gridanchorR}\\
 c_j&\geqslant -C(t)\left(\frac{U_j}{C}\right)'(t)>0
 &&(j\leqslant0).\label{eq:gridanchorL}
\end{align}
For every $\mu\geqslant\beta$ the following one-sided sums are strictly
positive at every integer $i$.
\begin{align}
 &\sum_{k=-\infty}^{i}(-1)^{i-k}c_k\e^{-\mu(i-k)L}
  +\ind_{i\geqslant1}(-1)^i(\mu+\eta)\e^{-\mu(iL-t)},\label{eq:gridP}\\
 &\sum_{k=i}^{\infty}(-1)^{i-k}c_k\e^{-\mu(k-i)L}
  +\ind_{i\leqslant0}(-1)^i(\eta-\mu)\e^{-\mu(t-iL)}.\label{eq:gridQ}
\end{align}
There are also strict inequalities immediately after crossing
the differentiated source from either side.
\begin{equation}\label{eq:gridPQ}
 \mu+\eta+\sum_{k=-\infty}^{0}(-1)^k c_k\e^{-\mu(t-kL)}>0,
 \quad
 \mu-\eta+\sum_{k=1}^{\infty}(-1)^{k+1}c_k\e^{-\mu(kL-t)}>0 .
\end{equation}
\end{lemma}
\begin{proof}
Use $w=\e^{-\mu L}$ or $w=0$ and let

\[
 P_i=\sum_{l=0}^{\infty}(-w)^l c_{i-l}.
\]
Then
\[
 P_i=\sum_{k=-\infty}^{\infty} T_{i-k}s_k-\mathcal D V_i(t).
\]
For either $R$, \eqref{eq:gridb} and $s_k\leqslant0$ give

\[
 \sum_{k=-\infty}^{\infty} T_{i-k}s_k\geqslant D_i(R) S(R).
\]
For $i\leqslant0$, use $R=\rho$ and
$H=V_i/C>D_i(\rho)$. Then
\[
 P_i\geqslant -C H'+H M_L+(D_i(\rho)-H)S(\rho)
 \geqslant -C H'>0
\]
by \eqref{eq:gridleft}. For $i\geqslant1$, and also $i=0$ when
$w>0$, take $R=r$ and $H=(E_i-V_i)/A>D_i(r)$. Thus
\[
 P_i+\mathcal D E_i(t)\geqslant
 A H'+H M_R+(D_i(r)-H)S(r)\geqslant A H'>0
\]
by \eqref{eq:gridright}. For $w=0$ these are the bounds on $c_i$.
For $w>0$ they give \eqref{eq:gridP} and, at $i=0$ after
multiplication by $\e^{-\mu t}$, the first part of
\eqref{eq:gridPQ}. For the other orientation replace $Y(x)$
by $-Y(L-x)$. The new parameters are $L-t,-\eta,c_{1-k},s_{1-k}$
and the new moments are $rM_L,\rho M_R$ since
$A(L-t)=r C(t)$ and $C(L-t)=\rho A(t)$. This gives the rest.
\end{proof}
\subsubsection{Moving the zeros with a derivative source}

Use the notation of Lemma~\ref{lem:gridprim}. We write $t$ for
the source location and $x$ for the test variable. Let
$\mathcal D_t=\partial_t+\eta$, where $\eta$ is held fixed in
this differentiation, and put
\[
 Y_j(x)=\mathcal D_t K_j(x-t)+\sum_{k=-\infty}^{\infty}(-1)^k c_kK_j(x-kL),
 \quad Y=Y_{2m}.
\]
The coefficients are chosen by the signed sample equations
$Y(kL)=(-1)^k s_k$. Equivalently,
\begin{equation}\label{eq:ysamples}
 \sum_{k=-\infty}^{\infty} c_k z^k=B(z)\big(S(z)-\mathcal D_t F_t(-z)\big)
\end{equation}
on the unit circle, by evenness of $K_f$. Take a finite Laurent
polynomial $S$, now with every coefficient nonpositive, and impose
\[
 M_R=S(r)+\mathcal D_t A\geqslant0,\quad
 M_L=S(\rho)-\mathcal D_t C\geqslant0 .
\]
These bounds imply
\begin{equation}\label{eq:boundedeta}
 -A'/A\leqslant\eta\leqslant-C'/C,\quad
 |s_k|\leqslant C_t\rho^{|k|}.
\end{equation}
In this subsection $d_L,d_R$ are the indicators of vanishing
of $M_L,M_R$, respectively.

\begin{lemma}\label{lem:ydercount}
On the displaced intervals in Lemma~\ref{lem:gridcount}, the
zero count for $Y$ is at most $2M+1-d_L-d_R$, counting nonsimple
zeros twice.
\end{lemma}
\begin{proof}
At stage zero count distinct zeros. From stage one onwards count
nonsimple zeros twice. The extra source contributes an upward jump at $t$ to $Y_0$.
On every open gap between successive sources the two parts from
the left and the right have opposite signs and are strictly
monotone in the same direction by Lemma~\ref{lem:gridprim}.
This includes each of the two subintervals of $(0,L)$.
Thus there is at most one zero per gap. A zero at a grid point
precludes zeros on either adjacent gap. In addition one sign
change is allowed at $t$.

For the boundary signs, the coefficient formula for $Y_j(kL+x)$,
with $0<x<t$, is
\[
 [z^{-k}]\left(
 \mathcal D_t F^j_{x-t}(z)+
 F^j_x(z)\frac{S(-1/z)-\mathcal D_t F_t(1/z)}{F_0(z)}
 \right).
\]
At each kernel pole of $F^j_x(z)$ the two singular contributions
cancel. Indeed the coefficient of the corresponding exponential
in the tail acquires the same translation factor in
$F^j_{x-t}(z)$ relative to $F^j_x(z)$ as in
$F_t(1/z)=F_{-t}(z)$ relative to $F_0(z)$. Differentiating this
factor gives the assertion for $\mathcal D_t$.

At the first right pole $-\rho$ the numerator in the quotient is
$M_R$. If it vanishes, at $-\rho_2$ the numerator is
$S(r_2)-\mathcal D_t A_2<0$ by Lemma~\ref{lem:gridmodes} and
\eqref{eq:boundedeta}. For the left end, denote the numerator by
$N(z)=S(-1/z)-\mathcal D_t F_t(1/z)$. Take
$\widetilde t=L-t$, $\widetilde\eta=-\eta$ and
$\widetilde S(z)=zS(1/z)$. Evenness of the final kernel gives
$F_{L-t}(1/z)=z^{-1}F_t(z)$, hence
\[
 \widetilde N(z)=-z^{-1}N(1/z).
\]
The right-end calculation for the reflected data proves the
left-end assertion for the original numerator. This calculation
uses no symmetry of the intermediate kernels $K_j$.
Thus the radii are precisely those used in
Lemma~\ref{lem:gridcount}. At stage zero the signs at both ends
are $(-1)^k$ for small positive displacement, since the leading
coefficients of $c_k$ at either end are positive by
Lemma~\ref{lem:gridprim} and the nonvanishing just proved.
Thus $(-1)^M Y_0$ is positive at $ML+\delta$ and decreasing
on the last partial gap, which has no zero. The other $2M$
lattice gaps include one split at $t$. They contribute at most
$2M+1$ distinct zeros, since a zero at a node uses an adjacent
gap. Allowing one more for the jump gives $2M+2$.

Use the same weighted Rolle argument. At the first step $Y_1$
is continuous and piecewise $\mathcal C^1$. Count $t$ as an available
preceding zero of $Y_0$ whether or not it changes sign there.
This accounts for a Rolle interval containing the corner.
If $Y_1(t)=0$, its second count uses the available zero at $t$,
which then lies in no open Rolle interval. The end corrections
are still valid, by integrating the
first-order equation on each end segment and allowing a sign
transition across the jump. Subsequent steps are classical.
The loss is $1+d_L+d_R$, as claimed.
\end{proof}

\begin{lemma}\label{lem:interiormove}
Fix an integer $P\geqslant1$. For $k=1,\ldots,P$ prescribe
$x_k\in(kL,(k+1)L)$, and for $k=0,-1,\ldots,1-P$
prescribe $x_k\in((k-1)L,kL)$. There are $\eta$ and coefficients
$s_k$ supported on these indices with the above signs and moments,
such that $Y$ vanishes at $t$ and all $x_k$. All these zeros and
the unchanged lattice zeros are simple, there are no others, and
$Y$ is positive immediately to the right of $t$.
\end{lemma}
\begin{proof}
Begin with $x_k=kL$ and $S=0$. Then $Y$ is affine in $\eta$.
At $\eta=-A'/A$ only the right moment vanishes and at
$\eta=-C'/C$ only the left one vanishes, by
Lemma~\ref{lem:gridmodes}. At either value the $2M$ lattice
zeros exhaust the count. At the lower value $Y$ is negative in
$(0,L)$ by the leading left mode $F_\delta(-r)<0$, propagated
through the simple grid zeros. At the upper value $Y$ is positive
there by the right mode $F_\delta(-\rho)>0$. Thus there is a
unique intermediate $\eta$ giving $Y(t)=0$, with both moments
strict. This also proves that the initial linear system is
nonsingular. The count is again saturated and the right mode
gives positivity to the right of $t$ within this cell.

Move the $x_k$ linearly from the lattice as in
Sec.~\ref{sec:valuemove}. At the initial configuration the sign
just beyond the $k$th point in the direction of motion is
$(-1)^k$, so each free $s_k$ starts decreasing. The weak
inequalities form a bounded polytope by \eqref{eq:boundedeta}.
At a positive time there are already $2M+1$ prescribed zeros.
Vanishing of any free coefficient would give an additional zero
and loss of a moment lowers the upper bound. Thus every solution
in the polytope lies in its interior, and the same null vector
argument gives invertibility. Continuation proves the assertion,
including the sign by simplicity.
\end{proof}
\subsubsection{The first two pairs of zeros for the full kernel}

Return to the original kernel $K$. With $\alpha=\sigma-m\in(0,1)$
and $\beta=a+2m$, iteration of \eqref{eq:factor} gives
\begin{equation}\label{eq:card-factor}
 K=G_{a_0}*\cdots*G_{a_{m-1}}*J,\quad
 J=\left(\prod_{i=0}^{m-1}a_i^2\right)K_{\beta,\alpha}
   =\sum_{k=0}^{\infty}d_k G_{\beta+2k},\quad d_k>0 .
\end{equation}
Indeed, for $t>0$ the autocorrelation formula in
Sec.~\ref{sec:basic} writes $K_{\beta,\alpha}(t)$ as a positive
constant times
\[
 \e^{-\beta t}\int_0^\infty \e^{-2\beta s}
 (1-\e^{-2s})^{\alpha-1}(1-\e^{-2(t+s)})^{\alpha-1}\,\ud s .
\]
Expand the last factor by the binomial series. Every coefficient
is positive and Tonelli's theorem gives convergence in $L^1(\R)$.
Use the same notation $F^j_t,F_t$ as in
Lemma~\ref{lem:gridroot} for the full mixture, and add the index
$N$ for its first $N$ terms. Write $q=\e^{-\beta L}$.
Let $\ell$ be the cardinal function at zero for $L\Z$,
defined by
\[
 \ell(t)=\sum_{k=-\infty}^{\infty}\ell_k K(t-kL),\quad
 \sum_{k=-\infty}^{\infty}\ell_k z^k=1/F_0(z)
\]
on an annulus about the unit circle. Such an annulus exists by
exponential decay and the strict positivity of $F_0$ on the circle,
which follows by Poisson summation from $\widehat K>0$.
Evenness gives $\ell_{-k}=\ell_k$.

\begin{lemma}\label{lem:gridlimit}
Assume \eqref{eq:latticerange} and $L\geqslant\pi/W$. The two largest moduli
of negative zeros inside the unit circle for the finite mixtures
converge to $\rho,\rho_2$, respectively, with
$1>\rho>\rho_2\geqslant\e^g u_2>3q$, with $g,u_2$ as in Lemma~\ref{lem:strongroot}.
The corresponding four zeros
$-\rho,-\rho_2,-r,-r_2$ of $F_0$, where $r=1/\rho$ and
$r_2=1/\rho_2$, are simple. The functions $F_t(-r)$ and
$F_t(-r_2)$ of $t$ vanish simply on the grid and nowhere else.
They are not proportional on $(0,L)$. There are $D,D_2>0$ and
$0<\vartheta<\rho_2$ such that, as $j\to+\infty$,
\[
 U_j(t):=(-1)^j\ell(t-jL)
 =D\rho^j F_t(-r)-D_2\rho_2^j F_t(-r_2)
   +O(\vartheta^j)
\]
in $\mathcal C^1([0,L])$.
\end{lemma}

\begin{proof}
Consider the annulus $\mathcal A=\{q<|z|<q^{-1}\}$. The
initial series 
\[
 F^0_t(z)=\sum_{k=-\infty}^{\infty} J(t-kL)z^k
\]
converges there
locally uniformly in $z$ with values in $L^1(0,L)$, and its
finite mixture approximants converge in the same sense. Indeed
the tails of $J$ are $O(\e^{-\beta|t|})$ outside $[-1,1]$,
and the truncations increase to $J$. This also gives analyticity
in $z$ with values in that space. At each first-order step, the
initial value formulas of Lemma~\ref{lem:gridroot}, with $-r$
replaced by $z$, and integration of the equation give a continuous
function of $t$ on $[0,L]$. From the second step on the function
is $\mathcal C^1$ across the grid by the translation relation. The only
possible new pole at a step of rate $c$ is the simple pole
$\e^{-cL}$ for a forward step or $\e^{cL}$ for a backward step.
Since these points are distinct, putting
\[
 A(z)=\prod_{i=0}^{m-1}(1-\e^{-a_iL}z)(1-\e^{-a_iL}/z)
\]
gives analytic functions $A(z)F_{t,N}(z)$ converging locally
uniformly on $\mathcal A$ to $A(z)F_t(z)$ with values in
$\mathcal C^1([0,L])$. This construction agrees with the lattice sums
near the unit circle, by the first-order equations and uniqueness
with boundary multiplier $z$. In particular $F_0(z)=F_0(1/z)$
by continuation.

We check the zero count in the spatial variable for $z=-s$,
$q<s<q^{-1}$. The initial function decreases strictly on
$(0,L)$ by the explicit formula in Lemma~\ref{lem:gridroot}
applied termwise. Its endpoint limits are positive and negative,
respectively, possibly infinite. This follows also from the
formula by monotone convergence of the differences from the
value at $L/2$. The series is continuous in the interior.
Denote its unique zero by $x_0$. Between $x_0$ and $x_0+L$
the initial function has one strict sign almost everywhere,
including on both sides of the intervening grid point.
After the first step the function multiplied by the exponential
integrating factor is absolutely continuous and strictly monotone
on this interval. Its endpoint values differ by a strictly negative
factor, so neither vanishes and it has exactly one zero there.
This argument allows that zero to occur at a grid point even when
the first derivative is unbounded there. At every subsequent
step the weighted Rolle argument of Lemma~\ref{lem:gridroot}
applies to a continuously differentiable function and gives
exactly one simple zero modulo $L$. In particular, if $F_0(-s)=0$,
then $F_t(-s)\ne0$ for $0<t<L$.

Write $H(z)=A(z)F_0(z)$ and similarly $H_N$ for the truncations.
For finite mixtures the step poles of $F_{0,N}$ are genuine,
as the zero count in Lemma~\ref{lem:gridroot} exhausts the degree
bound. Hence all zeros of $H_N$ in $\mathcal A$ are negative,
since the positive zeros of $F_{0,N}$ lie outside this annulus.
The same location holds for $H$ by local uniform convergence and
Rouch\'e's theorem, since $H(1)>0$.

No two such zeros can coalesce. Fix a zero $z_0$ of $H$ and
$0<t<L$. The quotient $F_t/F_0$ has a pole there of the full
multiplicity $k$ of the zero by the spatial assertion just proved.
Take a small circle centered at $z_0$ enclosing no other zero,
with closed disk in $\mathcal A$ and disjoint from the positive
axis. On the circle $F_{t,N}/F_{0,N}$ converges uniformly to
$F_t/F_0$. All enclosed poles of the approximants approach $z_0$
and have negative residues by Lemma~\ref{lem:gridroot}.
Their absolute residues thus have bounded sum by contour
integration. If $k>1$, the integral of
$(z-z_0)^{k-1}F_{t,N}/F_{0,N}$ around the circle tends to zero,
since every residue acquires a factor tending uniformly to zero.
The limiting integral is nonzero by the pole order, a contradiction.

By \eqref{eq:firstphase} we have
$\rho_{2,N}>\e^g u_2>3q$ independently of $N$.
Thus the first two inner negative zeros stay in a compact subset of
$\mathcal A$. They cannot approach $-1$ since $F_0(-1)>0$.
By simplicity and Rouch\'e's theorem their limits are distinct
and must be the two inner negative zeros of $H$ of largest
modulus, in order. Passing to the limit gives the stated weak
inequality, which still separates $\rho_2$ strictly from $3q$.
Reciprocity gives the two corresponding outer zeros. For each
$s=r,r_2$ the ratio of the spatial derivatives of $F_t(-s)$ at
$L$ and $0$ equals $-s$. Both derivatives are nonzero, proving
nonproportionality.

Finally, near the unit circle one has
\[
 \sum_{j=-\infty}^{\infty}\ell(t-jL)z^j=F_t(z)/F_0(z)
\]
by symmetry of the $\ell_k$. Move the coefficient contour out to
a radius $R_0$ strictly between $r_2$ and $q^{-1}$, sufficiently
close to $r_2$ that only the poles at $-r,-r_2$ are crossed.
The quotient equals $(AF_t)/H$ and is uniformly bounded there
in $\mathcal C^1([0,L])$. The outer contour contributes $O(R_0^{-j})$
in that norm. Subtracting the two residues and multiplying by
$(-1)^j$ gives the asserted expansion with
\[
 D=\frac{\rho}{F_0'(-r)},\quad
 D_2=-\frac{\rho_2}{F_0'(-r_2)},\quad \vartheta=R_0^{-1},
\]
where the primes denote complex derivatives. The two coefficients
are positive since $F_0(-1)>0$ and the two successive negative
zeros outward from $-1$ are simple.
\end{proof}
\subsubsection{Test functions for the original kernel}

\begin{theorem}\label{thm:latticetest}
Assume \eqref{eq:latticerange} and $L\geqslant\pi/W$. In each cell $[kL,(k+1)L]$ prescribe one
point, with the following conventions.
\begin{enumerate}
\item For the value test at zero omit the two cells meeting zero.
Use positive sign there.
\item For the derivative test prescribe $t\in(0,L)$ in the central cell.
\end{enumerate}
In each cell with a prescription take sign $(-1)^{k+1}$ before
the point and $(-1)^k$ after it, allowing either segment to be
empty in a boundary prescription. There is a real continuous
function $Y$ agreeing weakly with all these signs in the open
segments, with
\begin{equation}\label{eq:gridtest}
 Y(x)=\sum_{k=-\infty}^{\infty}(-1)^k c_k K(x-kL)
    +(\partial_t+\eta)K(x-t),\quad c_k\geqslant0 .
\end{equation}
Omit the final term in the value test. There $Y(0)=1$. For the
derivative test $Y(t)=0$. In both tests, for some $\delta,C>0$,
\[
 |Y(x)|\leqslant C\e^{-\delta|x|},\quad c_k\leqslant C\e^{-\delta|k|},
 \quad |\eta|\leqslant C .
\]
For the value tests, and for the derivative tests with $t$ in
a fixed compact subinterval of $(0,L)$, the estimates are uniform
in all prescriptions. Each such family is precompact for locally
uniform convergence. None of its limits, including a test itself,
vanishes identically on an open interval.
One can fix $t=y$ in $(0,L)$ such that in the derivative test
\begin{equation}\label{eq:anchorc}
 c_i\geqslant c\,\rho_2^{|i|}\quad{\rm for all}\quad |i|\geqslant i_0
\end{equation}
for the full-kernel root of Lemma~\ref{lem:gridlimit} and some
$c>0,i_0$ independent of the other prescriptions. In addition,
the exponential sums \eqref{eq:gridP}--\eqref{eq:gridPQ} are
nonnegative for every rate $\mu\geqslant\beta$ in the derivative test.
\end{theorem}

\begin{proof}
For the first $N$ terms of $J$ use Sec.~\ref{sec:valuemove}
or Lemma~\ref{lem:interiormove}. The signs follow from the order
and simplicity of the zeros. Let $N$ and the number of displaced
cells tend to infinity, approximating all endpoint prescriptions
from inside the cells with errors tending uniformly to zero.

Here are the uniform bounds justifying the limit. The truncated
kernels and their derivatives converge uniformly to $K,K'$ and
have a common exponential majorant, by convolution of the fixed
Green factors with the increasing $L^1$ truncations of $J$.
Thus the sampled symbols converge uniformly in a closed annulus
about the unit circle. Since $F_0$ is strictly positive on the
circle, on a smaller annulus the reciprocals are uniformly bounded
for large $N$. Hence the coefficients of $B$ decay uniformly
exponentially. By Lemma~\ref{lem:gridlimit}, $\rho_N\leqslant\theta<1$.
In the value test $|s_k|\leqslant\theta^{|k|}$. In the derivative test
\eqref{eq:boundedeta} gives $|\eta|\leqslant C$ and
$|s_k|\leqslant C\theta^{|k|}$, since the two modes converge in $\mathcal C^1$
and stay away from zero on compact subintervals of $(0,L)$.
Multiplying the Laurent series $BS$ in the first case and using
\eqref{eq:ysamples} in the second gives a common exponential bound
for $c_k$. Diagonal extraction now gives \eqref{eq:gridtest},
the asserted weak signs and the bounds. Absolute convergence
preserves the exponential sum inequalities at every fixed rate.

Subsequences can always be taken with convergent parameters and
coefficients, yielding local uniform convergence. Suppose a limit
vanishes on an open interval disjoint from all sources. Applying

\[
 \prod_{j=0}^{m-1}(-\partial_x^2+a_j^2)
\]
gives zero there for
the expression in \eqref{eq:gridtest} with $K$ replaced by $J$.
On the vertical strip over this interval it is an absolutely
convergent sum of exponentials with real exponents
$\pm(\beta+2k)$, locally uniformly in the real part. It vanishes
on the strip. Averaging along a vertical line against the
corresponding complex exponentials shows that each coefficient
is zero, by dominated convergence. For either side containing a
nonzero source this is impossible as the rate tends to infinity.
The closest nonzero source on that side dominates all farther ones
after the common positive mixture weight is removed, with a
nonzero constant or an affine polynomial of slope $\pm1$ as
prefactor. In the derivative case that source exists on at least
one side, and in the value case $Y(0)=1$ ensures it. This proves
the assertion about limits.

Finally the right-hand inequality \eqref{eq:gridanchorR}, with
a weak sign, passes to the full kernel for each $j\geqslant1$.
The quotient $A_2/A$ is nondecreasing by Lemma~\ref{lem:gridmodes}
and passage to the limit. It is analytic and nonconstant by
Lemma~\ref{lem:gridlimit}. Analyticity in the open cell follows
from the initial sum of exponentials on compact substrips and
the first-order equations. Choose $y$ so that its derivative is
strictly positive at both $y$ and $L-y$. The expansion in
Lemma~\ref{lem:gridlimit} gives
\[
 c_j\geqslant A(y)\left(D_2\rho_2^j(A_2/A)'(y)
                     +O(\vartheta^j)\right)
\]
on the right. Reflection gives the corresponding bound on the
left. This proves \eqref{eq:anchorc}.
\end{proof}

Write $I_k=(kL,(k+1)L)$. For $r\in[dL,(d+1)L)$ translate
the test by $dL$ and multiply it by $(-1)^d$. In each cell $I_k$
the sign starts at $(-1)^{k+1}$ and reverses at the prescribed
point, allowing either segment to be empty. If $r\in I_d$, use
$r$ as the prescription there. If $r=dL$, omit the two incident
prescriptions and use sign $(-1)^d$ on both cells.
For $f=K*Z$ with $Z$ of at most polynomial growth, evenness of
$K$ and absolute convergence give
\begin{equation}\label{eq:lattproj}
 \int_\R YZ=\sum_{k=-\infty}^{\infty}(-1)^k c_k f(kL)+
 \begin{cases}
 (-1)^d\big(f'(r)+\eta f(r)\big),&r\in I_d,\\
 0,&r=dL .
 \end{cases}
\end{equation}
For fixed $r$ the bounds of Theorem~\ref{thm:latticetest}
are uniform in the prescriptions, with constants depending on $r$.
For every bounded nonempty open interval $I$ we also have
\begin{equation}\label{eq:grid-hullstrict}
 \inf_Y\int_I |Y(t)|\,\ud t>0 ,
\end{equation}
since otherwise local compactness would give a limit vanishing on $I$.

Compare the orthogonality argument of \cite[Section~3.2]{Koe}.
There the centers are zeros of the difference, so each evaluation
vanishes. Here the coefficients $c_k$ are nonnegative, and the
extremal value bounds give a common sign to the summands in
\eqref{eq:lattproj}. This is enough for the same contradiction.

\begin{corollary}\label{cor:gridmatch}
Under the assumptions of Theorem~\ref{thm:latticetest}, a profile
attaining contact in Theorem~\ref{thm:phasecontact} equals the
matching translate of $U$.
\end{corollary}
\begin{proof}
Align the profiles at the contact $r$, keeping the maximum of
$U$ at zero. If $h=w-U\not\equiv0$, Theorem~\ref{thm:phasecontact}
gives $(-1)^k h(kL)\leqslant0$. Prescribe the crossings of $h$ in their
cells and each endpoint tangency in both adjacent cells. At a
contact $r=dL$ omit the two incident prescriptions, since $h$
has sign $(-1)^d$ on both cells. At an interior contact the
crossing is $r$ itself. Thus $Yh\geqslant0$. Write $h=K*(Q_h h)$ with
$Q_h$ the positive secant of the power. In \eqref{eq:lattproj}
with $f=h$ and $Z=Q_hh$ the left side is strictly positive by
\eqref{eq:grid-hullstrict}. The right side is nonpositive since
$h(r)=h'(r)=0$, a contradiction.
\end{proof}
We now use these tests to identify the solution with the periodic profile.

\subsection{From lattice comparison to equality on the line}
\label{sec:gridreturn}
In this subsection, we pass from the comparison on the lattice to equality on the whole line, and we prove Theorem~\ref{thm:latticeclosure}.
We assume \eqref{eq:latticerange} and $n=2(a+\sigma)\in\N$.
By \eqref{eq:oddperiod} the half-period of every $U=U_\varepsilon$
satisfies $L>\pi/W$. Thus Theorem~\ref{thm:latticetest} applies to
the entire family.

The remaining question is whether $v$ itself must be a translate of
$U$ when some limit of its translates is $U$. First we prove that
varying the minimum moves the phase curve strictly inwards and
changes the energy. Next we estimate the distance from the orbit
by a difference of slopes after matching the heights. This estimate
will prevent a normalized difference from converging to a pure
translation. We then apply the contact comparison to the limits
so obtained.

\subsubsection{Phase comparison for Jacobi fields}\label{sec:twist}
Write $T=2L$ for the least period of $U$ and set
\[
 \phi=U',\quad q=pU^{p-1},\quad
 W_h=\phi'h-\phi h',\quad H=\partial_\varepsilon U_\varepsilon .
\]
In this subsection a Jacobi field solves $h=K*(qh)$ with at most polynomial growth.

The next lemma is a comparison at a point of contact.

\begin{lemma}\label{lem:phasejac}
Let $F_j=K*Z_j$, where each $Z_j$ is continuous and of at most
polynomial growth. Suppose $F_j\to F$ in $\mathcal C^1_{\rm loc}$ and
$Z_j\to qF$ locally uniformly. Assume there is a common bound
$P(t)=C(1+|t|)^N$ such that
\begin{enumerate}
\item $(-1)^kF_j(kL)\leqslant P(kL)$ for all $j,k$,
\item in each $I_k$ one can choose a point of $\overline I_k$ so
that the sign $\chi$ starting at $(-1)^{k+1}$ and reversing there
satisfies $\chi Z_j\geqslant-P$ on both open segments. The choice may
depend on $j,k$.
\end{enumerate}
If $W_F\geqslant0$ and $F(r)=F'(r)=0$, then $F\equiv0$.
In particular, if a Jacobi field $h$ has $W_h\geqslant0$ with equality
at some point, then $h\in\R\phi$.
\end{lemma}
\begin{proof}
At the extrema, $W_F\geqslant0$ gives $(-1)^kF(kL)\leqslant0$. On $I_k$,
$(F/\phi)'=-W_F/\phi^2\leqslant0$. Thus the prescribed signs can agree
weakly with $F$ in each cell. Choose a zero of $F/\phi$ if present,
the right endpoint for a positive quotient and the left for a
negative one. In the cell containing an interior contact choose $r$.
If $r=dL$, the quotient extends continuously there with value zero
since $\phi'(r)\ne0$. Monotonicity gives the required sign
$(-1)^d$ on the two incident cells.

Suppose $F\not\equiv0$ and fix a bounded interval $I$ on which
$|qF|$ has a positive lower bound. For $M$ large use these choices
on $[-ML,ML]$ containing $I$ and $r$ in its interior. Outside,
use the choices in (2). Apply \eqref{eq:lattproj} to $F_j=K*Z_j$.
For fixed $M$, replacing the central samples by $F(kL)$ and the
central integrand $Z_j$ by $qF$ costs $o_j(1)$ uniformly in the tests.
The contact terms also tend to zero. The central sum is now
nonpositive, while the central integral is at least some $c_I>0$
by \eqref{eq:grid-hullstrict}. On the exterior, (1) bounds the sum
from above and (2) bounds the integral from below, with errors at
most $C_r\e^{-\delta_r M}$ by exponential decay. Thus
$c_I\leqslant o_j(1)+C_r\e^{-\delta_r M}$, impossible on letting $j$
and then $M$ tend to infinity.

For a Jacobi field with $W_h(r)=0$, choose $b$ so that
$F=h-b\phi$ satisfies $F(r)=F'(r)=0$. This is possible since
$(\phi,\phi')$ never vanishes as a pair. Use the constant sequences
$F_j=F$, $Z_j=qF$, for which both bounds follow from polynomial growth.
\end{proof}

\begin{proposition}\label{prop:latticetwist}
For the family of Theorem~\ref{thm:neck} one has
\[
 W_H>0,\quad \frac{d}{d\varepsilon}\mathcal E(U_\varepsilon)\ne0 .
\]
\end{proposition}
\begin{proof}
Write $\Delta f=f(\cdot+T)-f$ and $\tau=-\partial_\varepsilon T$.
Differentiating the profile equation and periodicity gives a Jacobi
field $H$ with $\Delta H=\tau\phi$ and $H(L)=1$.
In particular $H-(\tau/T)t\phi$ is periodic and so is $W_H$,
since $W_\phi=0$. For $\varepsilon$ close to one, the smooth
bifurcation expansion in Sec.~\ref{sec:neck}, centered at a
maximum, gives on a period
\[
 W_H=(1-\varepsilon)(2\pi/T)^2+O((1-\varepsilon)^2).
\]
At a first vanishing minimum as the neck decreases,
Lemma~\ref{lem:phasejac} contradicts $H(L)=1$. This proves
strict positivity everywhere.

For two polynomially growing functions put $z_f=qf$ and
\[
 B_t(f,g)=\int_{u<t<v} K(v-u)
 [z_f(u)z_g(v)-z_g(u)z_f(v)]\,du\,dv .
\]
For Jacobi fields this is constant, by differentiation. In fact
this is the pairing of Sec.~\ref{sec:topology} on fields of
polynomial growth. To see the normalization, split $K$ as in
\eqref{eq:tailweight}. For the leading exponential write
$B_f=C\e^{-a|\cdot|}*z_f$, and similarly for $B_g$. Splitting
both convolutions at $t$ gives
\[
 B_t(f,g)=\frac{B_f(t)B_g'(t)-B_f'(t)B_g(t)}{2aC}
 +\int_{u<t<v} R(v-u)
 [z_f(u)z_g(v)-z_g(u)z_f(v)]\,du\,dv .
\]
Thus $B_t(f,g)=\Omega_t(f,g)/(2aC)$, an identity that does not
use the weighted inverse estimates. For a Jacobi field $f$,
integration by parts with $q\phi=(U^p)'$ gives
$d\mathcal E_U(f)=-B_0(f,\phi)$, since the cut contribution to
$B_0$ is $-U(0)^p(K*z_f)(0)$.

We describe when a Jacobi field $f$, polynomial in $x$ with periodic
coefficients, admits a Jacobi field $g$ of this same type with
$\Delta g=f$. First choose any such polynomial primitive $F$
by discrete integration of monomials. The defect $F-K*(qF)$ is
periodic. It can be removed by subtracting a periodic function
precisely if
\[
 0=\int_0^T z_\psi (F-K*(qF))\,dx
 = B_T(F,\psi)-B_0(F,\psi)=B_0(f,\psi)
\]
for every periodic Jacobi field $\psi$. The first criterion is the
Fredholm alternative for the compact self-adjoint periodized operator
in $L^2(q\,dx)$. The identity follows by differentiating $B_t(F,\psi)$
and using periodicity of $\psi$. Smoothness follows from the equation.

If a Jacobi field $f$ satisfies $\Delta f\in\R\phi$, the quotient
$W_f/W_H$ is periodic. Subtracting its minimum times $H$ from $f$
and applying Lemma~\ref{lem:phasejac} shows that
$f\in\operatorname{span}\{H,\phi\}$. Hence the periodic kernel
is spanned by $\phi,H$ when $\tau=0$ and by $\phi$ otherwise.

Suppose $B_0(H,\phi)=0$. If $\tau=0$, the criterion gives $g$
with $\Delta g=\phi$. By the preceding argument $g$ is a linear
combination of two periodic fields, a contradiction.
If $\tau\ne0$, first obtain $g$ with
$\Delta g=H$. Constancy of $B_t(g,H)$ gives
\[
 B_0(g,H)=B_0(g+H,H+\tau\phi),
\]
so that $B_0(g,\phi)=0$. A second application gives $l$ with
$\Delta l=g$. But for $x\in[0,T]$ and $j\in\Z$,
\[
 \frac{W_l(x+jT)}{W_H(x+jT)}
 =\frac{W_l(x)+jW_g(x)}{W_H(x)}+\frac{j(j-1)}2 .
\]
This ratio tends uniformly to infinity at both ends. If $c$ is
its attained minimum, $W_{l-cH}\geqslant0$ and equality occurs at a
minimizer. Lemma~\ref{lem:phasejac} gives $l-cH\in\R\phi$. Applying $\Delta^2$ gives
$H=0$, since $\Delta^2 l=H$ and $\Delta^2H=\Delta\phi=0$.
This contradicts $H(L)=1$.
\end{proof}

\subsubsection{Compactness and the first variation of energy}\label{sec:anchor}

Put $m=\lfloor\sigma\rfloor$, $\alpha_j=a+2j$ for $0\leqslant j<m$,
$\beta=a+2m$, and
\[
 \mathcal D=\prod_{j=0}^{m-1}(-\partial_x^2+\alpha_j^2),
 \quad \mathcal D K=J.
\]
We absorb positive factors in $J$ in \eqref{eq:card-factor}. Thus
$J$ is an integrable exponential mixture with rates at least
$\beta$ and unbounded support in rate. We use
$\|f\|_\gamma=\sup_x \e^{-\gamma|x|}|f(x)|$.

\begin{lemma}\label{lem:energypass}
Let $0<\gamma<\beta$. For two solutions $v_i,\widetilde v_i$ with
uniform positive upper and lower bounds put
$h_i=(v_i-\widetilde v_i)/d_i$ for any $d_i>0$. If
$\|h_i\|_\gamma$ is bounded, the functions are locally precompact
in $\mathcal C^{2m-1}$ and their derivatives through that order have a
uniform bound in the same weighted norm. If both sequences tend
locally to $U$ and $h_i\to h$ locally, then
\[
 \mathcal D h=J*(qh).
\]
The limit is analytic. The normalized energy differences converge
to a linear functional $\mathfrak e(h)$, equal to
$d\mathcal E_U(h)$ for polynomially growing Jacobi fields.
For any polynomially growing limit the original Jacobi equation holds.
\end{lemma}

\begin{proof}
Write $q_i$ for the secants. The right-hand sides of
$\mathcal D h_i=J*(q_i h_i)$ are bounded in the weighted norm
by $\int J(x)\e^{\gamma|x|}\,dx<\infty$ and uniform boundedness
of $q_i$. On intervals of length two the suprema of the derivatives
through order $2m$ on the middle unit interval are bounded by a
constant times the sum of the suprema of the function and its image
under $\mathcal D$ on the larger interval. This follows by subtracting
the particular solution with zero initial data at the center and
using equivalence of norms on the homogeneous solution space.
Translation gives the asserted estimates, and dominated convergence
gives the equation. Iteration gives all derivatives of $h$ in the
weighted space. Applying the same interior estimate to $h^{(j)}$
gives
\[
 \|h^{(j+1)}\|_\gamma\leqslant C\big(\|h^{(j)}\|_\gamma+
 \|(qh)^{(j)}\|_\gamma\big).
\]
Since $q$ is analytic and periodic, $\|q^{(j)}\|_\infty/j!\leqslant AD^j$
for some $A,D>0$. The product rule bounds the series with coefficients
$\|h^{(j)}\|_\gamma/j!$ term by term by the analytic solution of
$Y'=C(1+A/(1-Dz))Y$, $Y(0)=\|h\|_\gamma$. This proves analyticity.
If $h$ grows polynomially, $h-K*(qh)$ is a polynomially growing
solution of the homogeneous equation, hence zero.

For the energy one must account for every pole below the weight.
Partial fractions of $\mathcal D^{-1}$ give
$K=\sum_j b_j G_{\alpha_j}*J$, where

\[
 b_j=\prod_{k\ne j}(\alpha_k^2-\alpha_j^2)^{-1}.
\]
Separate the slow exponential in each summand by writing
\[
 C_j=\frac{b_j}{2\alpha_j}\int_\R \e^{\alpha_j x}J(x)\,\ud x,\quad
 R_j=b_j G_{\alpha_j}*J-C_j\e^{-\alpha_j|\cdot|},\quad R=\sum_j R_j .
\]
For $x>0$, $R_j(x)$ is a constant times
$\int_x^\infty\sinh(\alpha_j(r-x))J(r)\,\ud r$.
Thus $R_j,R_j'$ are locally essentially bounded and decay as
$O(\e^{-\beta|x|})$ at infinity since $\alpha_j<\beta$.
For a solution $v=K*Y$, $Y=v^p$, we can recover the slow terms by
\[
 B_j:=C_j\e^{-\alpha_j|\cdot|}*Y
 =b_j\prod_{k\ne j}(-\partial_x^2+\alpha_k^2)v-R_j*Y .
\]
Indeed the product removes all Green factors of $K$ except
$G_{\alpha_j}$. This identity and its derivative use at most
$2m-1$ derivatives of $v$. In the convolutions the normalized
source differences $q_i h_i$ converge locally to $qh$ and are
bounded in the weighted norm. Since $\gamma<\beta$, dominated
convergence for $R_j,R_j'$ gives limits linear in $h$ for the
normalized differences of $B_j(0),B_j'(0)$.
As in \eqref{eq:weightenergy}, the energy is
\[
 \frac{v(0)^{p+1}}{p+1}
 -\sum_j\frac{\alpha_j}{4C_j}
    (B_j(0)^2-B_j'(0)^2/\alpha_j^2)
 -\int_{u<0<v_1} R'(u-v_1)Y(u)Y(v_1)\,du\,dv_1.
\]
The last term permits dominated convergence of the difference
quotient since $\gamma<\beta$. For a polynomially growing Jacobi
field the same reconstruction gives precisely the variation
$C_j\e^{-\alpha_j|\cdot|}*(qh)$, proving the stated agreement.
\end{proof}

\subsubsection{From the second pole to a bound on differences}

\begin{lemma}\label{lem:gridanchor}
Use the assumptions of Theorem~\ref{thm:latticetest} and choose
$y$ as in \eqref{eq:anchorc}. Take $\gamma$ with
\[
 -L^{-1}\log\rho_2<\gamma<\beta.
\]
Such a choice is possible by $\rho_2>3\e^{-\beta L}$ in
Lemma~\ref{lem:strongroot}.
For any solution $v$ with fixed positive lower and upper bounds,
strictly inside the phase curve of $U$ and with $v(y)=U(y)$,
\[
 \|v-U\|_\gamma\leqslant C|v'(y)-U'(y)|.
\]
\end{lemma}
\begin{proof}
For $h=v-U$ there is one crossing per cell, including $y$.
Use the derivative test with precisely these crossings and write
$h=K*(Q_v h)$ with $Q_v$ the positive secant. By
\eqref{eq:lattproj} and the grid signs,
\[
 0\leqslant\int_\R |Y|Q_v|h|\leqslant h'(y).
\]
The secants have a common positive lower bound.

We give a quantitative estimate for $Y$ on one of two neighboring
cells. Write $I_k=(kL,(k+1)L)$ and let $P_k(\mu)$ be the sum
in \eqref{eq:gridP}. For $|k|$ large,
$c_k=P_k(\beta)+\e^{-\beta L}P_{k-1}(\beta)$.
Indeed the two differentiated-source terms in this sum cancel
for $k\geqslant2$, and both are absent for $k\leqslant0$.
Thus by \eqref{eq:anchorc} one of $i=k,k-1$ satisfies
$P_i(\beta)\geqslant c'\rho_2^{|k|}$. On $I_i$ the function
\[
 (-1)^i\mathcal D Y,\quad
 \mathcal D=\prod_{j=0}^{m-1}(-\partial_x^2+a_j^2),
\]
is a positive mixture of differences
\[
 P_i(\mu)\e^{-\mu(x-iL)}-
 Q_{i+1}(\mu)\e^{-\mu((i+1)L-x)}
\]
where $Q_{i+1}$ denotes the sum in \eqref{eq:gridQ}.
By nonnegativity of both coefficients, and the positive mass at
$\beta$, its derivative is at most $-c''\rho_2^{|k|}$ throughout
the open cell. Differentiation is valid on compact subintervals.
Consequently for each fixed nonempty open interval $I\Subset(0,L)$
\begin{equation}\label{eq:gridlocal}
 \int_{iL+I}|Y|\geqslant c_I\rho_2^{|k|}.
\end{equation}
Indeed test the derivative against the translate of a fixed
nonnegative smooth bump in $I$ of integral one, and move the
differential operator onto the bump.

If the estimate fails, choose $h_j$ with
$h_j'(y)/d_j\to0$, $d_j=\|h_j\|_\gamma>0$.
Take a maximizer of the weighted norm in $[k_j L,(k_j+1)L]$,
and normalize $h_j(k_jL+\cdot)$ by
$D_j=d_j\exp(\gamma|k_j|L)$. The normalized functions are
bounded by $\exp(\gamma|\cdot|)$, with maximum modulus at least
$\exp(-\gamma L)$ on $[0,L]$. Also $D_j$ is bounded by the
unweighted supremum bound times $\exp(\gamma L)$.
Take a subsequence with fixed parity of $k_j$ and convergent
$D_j$. Lemma~\ref{lem:energypass}, applied to the corresponding
translate of $U$, gives local
compactness and an analytic nonzero limit if $D_j\to0$. For
positive limiting $D_j$ this follows directly from compactness
and analyticity of the two profiles. Hence on some fixed open
subinterval of each of $(-L,0)$ and $(0,L)$ the normalized
modulus is bounded below by a common positive constant.

If $|k_j|\to\infty$, \eqref{eq:gridlocal} on the selected cell
now yields
\[
 h_j'(y)/d_j\geqslant c_*\big(\rho_2\e^{\gamma L}\big)^{|k_j|},
\]
a contradiction. If $k_j$ is fixed along a subsequence, the
uniform positive lower bound for the integral of $|Y|$ on
any fixed open interval, by Theorem~\ref{thm:latticetest}
and compactness, gives the contradiction directly.
\end{proof}
\subsubsection{From a limit of translates to the original profile}
\label{sec:grid-hullclosure}

\begin{theorem}\label{thm:latticeclosure}
Assume \eqref{eq:latticerange} and $n=2(a+\sigma)\in\N$.
Every nonconstant profile $v$ of Theorem~\ref{thm:phasecontact}
is a translate of the periodic profile $U$ selected there.
\end{theorem}

Use the notation of Sec.~\ref{sec:twist} and the weight from
Lemma~\ref{lem:gridanchor}.
Theorem~\ref{thm:phasecontact} supplies a limit of translates
attaining contact. Corollary~\ref{cor:gridmatch} identifies it
with a translate of $U$, so $U\in\mathcal H(v)$.

Suppose henceforth that $v$ is not a translate of $U$.
The same argument applied to any contact shows that every phase
point of $v$ is strictly inside the phase curve of $U$. This
remains true after reflection. For every translate $w$ of $v$
the difference $w-U$ has a single crossing in every open cell,
going from the sign of $\phi$ there to its opposite. Indeed the
endpoint signs are strict and the phase bound gives the strict
derivative inequality at a crossing. Also
$\mathcal E(v)=\mathcal E(U)$ by continuity under convergence of translates.

Define the distance to the orbit by
\begin{equation}\label{eq:grid-orbitdist}
 d(t)=\min_{|\theta|\leqslant T/2}
 \|v(t+\cdot)-U(\theta+\cdot)\|_\gamma .
\end{equation}
It is positive and bounded. Since $U\in\mathcal H(v)$, a sequence
of translates converges to $U$ locally uniformly. Uniform boundedness
gives convergence in the weighted norm as well, so $\inf d=0$.
Translation gives
\begin{equation}\label{eq:grid-orbitlip}
 \e^{-\gamma|r|}d(t)\leqslant d(t+r)\leqslant\e^{\gamma|r|}d(t).
\end{equation}
We may reflect $v$ so that $\liminf_{t\to+\infty}d(t)=0$.

\smallskip
\noindent{\bf Limits of normalized differences.} We consider sequences
\begin{equation}\label{eq:grid-normdiff}
 w_j=v(t_j+\cdot),\quad h_j=\frac{w_j-U}{d_j},\quad
 d_j\to0^+,\quad \|h_j\|_\gamma\leqslant C,\quad d(t_j)\geqslant c d_j
\end{equation}
for some $C,c>0$. One choice, called a minimizing sequence here,
starts at any $s_j$ with $d_j=d(s_j)\to0$, takes a minimizing
$\theta_j$ in \eqref{eq:grid-orbitdist} at $s_j$, and sets
$t_j=s_j-\theta_j$. Indeed, \eqref{eq:grid-orbitlip} gives
$\e^{-\gamma T/2}\leqslant d(t_j)/d_j\leqslant\e^{\gamma T/2}$, and the
same translation costs at most a factor $\e^{\gamma T/2}$ in the
norm of the difference.

By Lemma~\ref{lem:energypass} there is a subsequence converging
in $\mathcal C^2_{\rm loc}$ to a limit $h$. We have
\begin{equation}\label{eq:grid-noenergycomponent}
 h\ne c_0 H+b_0\phi\quad{\rm for all}\quad c_0\ne0,
\end{equation}
since the limiting first variation vanishes, whereas
Proposition~\ref{prop:latticetwist} gives a nonzero variation for $H$
and translation gives zero for $\phi$.

For all such limits $W_h\geqslant0$. At an interior point linearize the
speed bound $|w_j'|\leqslant S(w_j)$ using
$S(U)=|\phi|$ and $S'(U)=\phi'/|\phi|$. At extrema the assertion
follows from the value bounds. Moreover $h$ cannot be a multiple
of $\phi$. Fix the point $y\in(0,L)$ in
\eqref{eq:anchorc} and choose $r_j=O(d_j)$ with
$w_j(y+r_j)=U(y)$, possible since $\phi(y)\ne0$. Then
$r_j/d_j\to-h(y)/\phi(y)$. By Lemma~\ref{lem:gridanchor},
\[
 c\e^{-\gamma|r_j|}d_j\leqslant d(t_j+r_j)
 \leqslant C|w_j'(y+r_j)-U'(y)|.
\]
Divide by $d_j$. The quotient on the right, apart from the factor
$C$, converges to
\[
 \left|h'(y)-\phi'(y)\frac{h(y)}{\phi(y)}\right|
 =\frac{W_h(y)}{|\phi(y)|}.
\]
The lower bound therefore gives $W_h(y)>0$.

\smallskip
\noindent{\bf A comparison for normalized limits.} The limit $h$ may grow too fast for convolution with $K$. We
apply the lattice identity only to approximants. In addition
to $f=h$ we will use $f=h+h(-\cdot)$ when
\begin{equation}\label{eq:grid-hullright}
 |h_j(t)|\leqslant C(1+t)\quad{\rm for all}\quad t\geqslant0
\end{equation}
uniformly in $j$. For either choice put
\[
 F=f-c_0H+b\phi,\quad c_0,b\in\R.
\]
We claim that
\begin{equation}\label{eq:grid-hullcomparison}
 W_F\geqslant0,\quad F(r)=F'(r)=0
 \quad\Longrightarrow\quad F\equiv0 .
\end{equation}

Let $Q_j$ be the positive secant between $w_j$ and $U$. Put
\[
 F_j=h_j-c_0 H+b\phi,\quad Z_j=Q_jh_j-c_0qH+bq\phi ,
\]
adding $h_j(-\cdot)$ and $(Q_jh_j)(-\cdot)$, respectively, in the
reflected case. By evenness of $K,q$ and the Jacobi equations we
have $F_j=K*Z_j$, $F_j\to F$ in $\mathcal C^1_{\rm loc}$ and $Z_j\to qF$
locally uniformly. For fixed $j$ the sources grow at most linearly.
The extremal value bounds give $(-1)^k h_j(\pm kL)\leqslant0$.
Since $H$ grows at most linearly, condition (1) of
Lemma~\ref{lem:phasejac} follows with $P(t)=C(1+|t|)$.
For (2) use the crossings of $h_j$, except on the right half-line
in the reflected case, where we use the crossings of $h_j(-\cdot)$.
Reflection sends $I_k$ to $I_{-k-1}$, so reversing the direction
of crossing preserves the required signs.
The unassigned summand then always evaluates $h_j$ at a nonnegative
argument and is bounded by \eqref{eq:grid-hullright} times a uniform
bound for $Q_j$. The terms involving $H,\phi$ also have a common
linear bound. Lemma~\ref{lem:phasejac} proves
\eqref{eq:grid-hullcomparison}.

\begin{lemma}\label{lem:grid-hullpositive}
Every limit $h$ from \eqref{eq:grid-normdiff} satisfies $W_h>0$ everywhere.
\end{lemma}
\begin{proof}
If $W_h(r)=0$, choose $b$ so that $h+b\phi$ and its derivative
vanish at $r$, using $(\phi(r),\phi'(r))\ne(0,0)$.
By \eqref{eq:grid-hullcomparison} with $c_0=0$, $h$ is a multiple
of $\phi$, contrary to the estimate from Lemma~\ref{lem:gridanchor}.
\end{proof}

\smallskip
\noindent{\bf Comparison over translated periods.} Set $R_h=W_h/W_H$, using Proposition~\ref{prop:latticetwist}.
By a diagonal subsequence let
\[
 a_n=\lim_j d(t_j+nT)/d_j\in(0,\infty)\quad{\rm for all}\quad n\in\Z,
\]
where \eqref{eq:grid-orbitlip} and \eqref{eq:grid-normdiff} give both bounds
for fixed $n$. Choose minimizing phases $\theta_{jn}$ at $t_j+nT$.
For fixed $n$ these tend to zero by local convergence and minimality
of the period. In fact $\theta_{jn}=O_n(d_j)$ by evaluation where
$\phi\ne0$, so we may take $\theta_{jn}/d_j\to b_n$. Centering
the minimizing sequences at $t_j+nT-\theta_{jn}$ gives the limits
\begin{equation}\label{eq:grid-hullshift}
 g_n(t)=\frac{h(t+nT)-b_n\phi(t)}{a_n},\quad
 R_{g_n}(t)=\frac{R_h(t+nT)}{a_n},
\end{equation}
where the second identity uses the periodicity of $W_H$.
All limits obtained from minimizing sequences form a compact family
in $\mathcal C^1_{\rm loc}$. Indeed the bounds are uniform and a diagonal
choice of approximants with scales tending to zero realizes any
subsequential limit by another minimizing sequence. Thus
Lemma~\ref{lem:grid-hullpositive} and compactness on a period give
\begin{equation}\label{eq:grid-hullsize}
 c_1 a_n\leqslant R_h(x+nT)\leqslant C_1 a_n\quad{\rm for all}\quad 0\leqslant x\leqslant T.
\end{equation}
In particular, if $a_{n_i}$ stay bounded above and away from zero,
a subsequence of $h(\cdot+n_iT)-b_{n_i}\phi$ converges locally in
$\mathcal C^1$ to a limit of type \eqref{eq:grid-normdiff}. This follows from
\eqref{eq:grid-hullshift} and compactness by allowing a fixed positive
factor in the normalization. Its ratio is the local limit of
$R_h(\cdot+n_iT)$.

\begin{lemma}\label{lem:grid-hullminimum}
For a limit $h$ from \eqref{eq:grid-normdiff}, the ratio $R_h$ cannot
have a positive attained global minimum. If \eqref{eq:grid-hullright}
holds, $R_h(t)+R_h(-t)$ cannot have a positive attained global
minimum unless it is constant.
\end{lemma}
\begin{proof}
Write $f=h$ in the first case and $f=h+h(-\cdot)$ in the second.
By the parity of $U,H$ the ratio in question is $W_f/W_H$.
If its minimum $c_0>0$ is attained at $r$, then
$W_{f-c_0H}\geqslant0$ with equality at $r$. Choose $b$ so that
$F=f-c_0H+b\phi$ and its derivative vanish at $r$.
By \eqref{eq:grid-hullcomparison}, $F\equiv0$. In the first case
this contradicts \eqref{eq:grid-noenergycomponent}, and in the second
it gives the claimed constancy.
\end{proof}

\begin{proof}[Proof of Theorem~\ref{thm:latticeclosure}]
First suppose the quotients $d(y)/d(x)$ for $0\leqslant x\leqslant y$ are
unbounded. Choose $x_j\leqslant y_j$ with quotient tending to infinity
and let $s_j$ minimize $d$ on $[0,y_j]$. Then $d(s_j)\to0$ and
both endpoints have distances to the orbit much larger than
$d(s_j)$, in the sense that the respective ratios tend to infinity.
By \eqref{eq:grid-orbitlip}, $s_j$ recedes from both endpoints. Take
a minimizing sequence based at $s_j$ and its limit $h$. Then
$a_n\geqslant1$ for every fixed $n$. Thus $\inf R_h>0$ by
\eqref{eq:grid-hullsize}. For points $n_iT+u_i$ approaching this
infimum, $u_i\in[0,T]$, the $a_{n_i}$ are bounded above and away
from zero. Extract a subsequence with $u_i\to u$ and use
\eqref{eq:grid-hullshift} to obtain another normalized limit whose
ratio achieves that same global infimum at $u$. This contradicts
Lemma~\ref{lem:grid-hullminimum}.

Suppose now that $d(y)\leqslant C d(x)$ for $0\leqslant x\leqslant y$. Then
$d(t)\to0$ as $t\to+\infty$. Take any minimizing sequence with
$s_j\to+\infty$. By \eqref{eq:grid-orbitlip} the bounded phase shifts give
$a_n\leqslant C'$ for $n\geqslant0$ and $a_n\geqslant1/C'$ for $n\leqslant0$.
For all $n\geqslant0$, $d(t_j+nT)\leqslant C'd_j$ uniformly for large $j$.
Thus $w_j(nT+\cdot)$ is within $O(d_j)$ of a translate of $U$
in supremum norm on $[-T,2T]$ by the definition of $d$. At $n=0$
use phase zero. Consecutive translates differ by $O(d_j)$ on the
overlap, hence everywhere by periodicity. Telescoping gives
\eqref{eq:grid-hullright}.

Put $\ell=\liminf_{x\to-\infty}R_h(x)>0$. If finite, realize it at
$n_iT+u_i\to-\infty$ with $u_i\to u$ in $[0,T]$. By
\eqref{eq:grid-hullsize} and \eqref{eq:grid-hullshift} the recentered limit has
ratio $\ell$ at $u$ and at least $\ell$ everywhere, since
$n_iT+x\to-\infty$ for every fixed $x$. Lemma~\ref{lem:grid-hullminimum}
excludes this. Thus $\ell=\infty$ and $R_h(x)+R_h(-x)$ tends to
infinity at both ends. Its positive minimum contradicts the second
assertion of that lemma.
\end{proof}

We can now recover the uniqueness property used at the outset of
the integer-order proofs \cite[Proposition~4]{FK},
\cite[Proposition~3.3]{Koe}. In our range it follows for the
nonlinear profiles from the strict nesting of the phase curves.

The next corollary gives uniqueness from two data.

\begin{corollary}\label{cor:twodata}
In the range \eqref{eq:latticerange}, two positive profiles bounded
above and away from zero that agree in value and first derivative
at a point coincide everywhere.
\end{corollary}
\begin{proof}
By Theorem~\ref{thm:latticeclosure} it suffices to show that the
periodic phase curves are strictly nested. Proposition~\ref{prop:latticetwist}
gives $W_H=U''H-U'H'>0$, with $H=\partial_\varepsilon U$.
At the maximum this implies $M_\varepsilon'=H(0)<0$. Thus the
height interval shrinks strictly as the minimum increases.

At a fixed interior height $y=U_\varepsilon(t)$ on the decreasing
branch, implicit differentiation gives $\partial_\varepsilon t=-H/U'$.
Hence the squared speed satisfies
\[
 \partial_\varepsilon\!\left(S_\varepsilon(y)^2\right)
      =2U'H'-2U''H=-2W_H<0 .
\]
The curves are therefore disjoint, including their endpoints, and
each encloses $(1,0)$. On a given curve the height and the sign of
the velocity determine the phase modulo the least period.
\end{proof}

We are now in a position to complete the proof of the main theorem.

\subsection{Completion of the proof}\label{sec:conclusion}

In this subsection, we collect the results of the previous sections and we prove Theorem~\ref{thm:main}.

\begin{proof}[Proof of Theorem~\ref{thm:main}]
Sec.~\ref{sec:basic} reduces the assertion to classifying the
solutions of \eqref{eq:cyl} bounded above and away from zero.
Every positive continuous periodic solution has these bounds.
Sec.~\ref{sec:known} proves the assertion for integer orders
and for $0<\sigma<1$ when $n\geqslant2$. For $n=1$ we necessarily have
$0<\sigma<1/2$. Lemmas~\ref{lem:smallmove} and \ref{lem:subone-shift}
verify the hypotheses of Proposition~\ref{prop:weightclass}.
Corollary~\ref{cor:singular-neck} gives the unique orbit for each
minimum. Lemma~\ref{lem:smallmove} gives strict radial decrease
upon reversing the transformation.

For noninteger $1<\sigma<4$, Lemmas~\ref{lem:lowthree} and
\ref{lem:three-four} give \eqref{eq:invert}, so
Proposition~\ref{prop:weightclass} gives periodicity and symmetry.
For noninteger $\sigma>4$ and $a\leqslant3$, Sec.~\ref{sec:small-a}
verifies \eqref{eq:phasebound}, so Lemma~\ref{lem:shift} and
Proposition~\ref{prop:weightclass} give the same conclusion.
For noninteger $\sigma>4$ and $a\geqslant3$,
Theorem~\ref{thm:phasecontact} supplies the periodic comparison
profile for every nonconstant solution, and
Theorem~\ref{thm:latticeclosure} identifies the solution with a
translate of this profile.
The only positive constant is $1$. For any nonconstant periodic
profile, strict positivity of the probability kernel at a minimum
gives $\varepsilon>\varepsilon^p$, hence $0<\varepsilon<1$.
For $\sigma\geqslant1$, Lemma~\ref{lem:shape} and Theorem~\ref{thm:neck}
now identify the orbit by its minimum. The unique minimum modulo
the least period fixes the phase. Conversely, the positive periodic
profiles and the constant $1$ give the solutions in
\eqref{eq:mainforms-hom} and \eqref{eq:mainforms} by Sec.~\ref{sec:basic}. Their positive
lower bounds make the singularity nonremovable.

Finally, integrating $|(\log v_\varepsilon)'|<a$ from the minimum
to the maximum, which exceeds $1$, gives
$T_\varepsilon\geqslant(2/a)\log(1/\varepsilon)$. This proves the limit
at zero. As $\varepsilon\uparrow1$, uniform convergence to $1$ and
the limit of the least period follow from the analysis near the
constant in the proof of Theorem~\ref{thm:neck} for $\sigma\geqslant1$,
from Sec.~\ref{sec:jlxcase} for $0<\sigma<1$ and $n\geqslant2$,
and from Proposition~\ref{prop:weightclass} and
Corollary~\ref{cor:singular-neck} for $n=1$.
\end{proof}

\appendix
\section{Notation}\label{sec:notation}
In this appendix, we collect the notation used throughout the paper. Symbols that serve a single proof are introduced where they appear.
\begin{itemize}[label=--,itemsep=1pt]
\item $n$, $\sigma$: the dimension and the order, with $n\geqslant1$ and $0<\sigma<n/2$;
\item $a=\frac n2-\sigma$, $b=\frac n2+\sigma$, $p=\frac ba$: the exponents of the cylindrical equation;
\item $m=\lfloor\sigma\rfloor$: the integer part of a noninteger order;
\item $U$, $u$: positive solutions of \eqref{eq:fractional-background} and of \eqref{eq:original};
\item $\kappa_{n,\sigma}$, $C_*$, $d_{n,\sigma}$: the constants in \eqref{eq:amplitude} and \eqref{eq:rieszconstant};
\item $v$: a profile, that is, a positive continuous solution of \eqref{eq:cyl};
\item $v_\varepsilon$, $T_\varepsilon$: the periodic profile with minimum $\varepsilon$ at zero, and its least period;
\item $U_\varepsilon$, $L_\varepsilon$, $M_\varepsilon$: the same profile with its maximum at zero, its half-period and its maximum;
\item $S_\varepsilon$, $D_\varepsilon$: the speed along the phase curve of $U_\varepsilon$ and the region it bounds, see Sec.~\ref{sec:phasecontact};
\item $K$, $k=\widehat K$: the kernel \eqref{eq:kernel} and its Fourier transform \eqref{eq:product};
\item $K_{a,\sigma}$: the probability kernel with transform \eqref{eq:product}, for real $a,\sigma>0$;
\item $G_c(t)=\e^{-c|t|}/(2c)$: the exponential kernel of rate $c>0$;
\item $\omega_*$, $T_*=2\pi/\omega_*$: the frequency and the period in \eqref{eq:linearperiod};
\item $q$: the coefficient $pv^{p-1}$, or the secant slope between two profiles as in Lemma~\ref{lem:Q};
\item $Q$: the upper bound for $q$ in \eqref{eq:Q};
\item $h$: a solution of $h=K*(qh)$, either a variation or a difference of profiles;
\item $\cE(v)$, $\cE_c$: the energy \eqref{eq:energy} and its value at the constant profile;
\item $L$, $a_i=a+2i$, $\beta=a+2m$: the lattice spacing and the rates in Sec.~\ref{sec:lattice};
\item $c_1=\beta-2$, $c_2=\beta-4$, $u_j=\e^{-c_jL}$, $\Lambda=\beta+c_2$, $W=\sqrt{2(a+m)}$: the constants in Sec.~\ref{sec:lattice};
\item $\ind_E$, $r_+=\max(r,0)$, $\mathbb T=\R/\Z$: the indicator of $E$, the positive part and the circle.
\end{itemize}

\section*{Declarations}

\noindent{\bf Funding.} J.H.A.\ was partially supported by FAPESP (Brazil) grant No. 2023/15567-8; and by CNPq (Brazil) grants No. 409764/2023-0, 443594/2023-6, 441922/2023-6 and 306014/2025-4. A.D.\ was partially supported by MICINN (Spain) grants No. CEX2020-001105-M, PID2023-150166NB-I00 and PID2024-155314NB-I00; by Fondi Ateneo -- Sapienza Universit\`a di Roma; by PRIN (Italy) grant No. 2026P3T2LW; and by INdAM-GNAMPA (Italy).
T.K.\ is supported by the Deutsche Forschungsgemeinschaft (DFG, German Research Foundation) -- project number 555837013. Moreover, T.K.\ gratefully acknowledges support by the Controlware Foundation, the Johanna Quandt Young Academy and the Alfons und Gertrud Kassel Foundation.
J.R.\ was partially supported by DFG (Germany) grant No. 561401741.
J.W.\ was partially supported by National Key R\&D Program of China grant No. 2022YFA1005602 and GRF (Hong Kong) grant No. 14303125. H.Y.\ was partially supported by NSFC (China) grant No. 12671139 and 12301140.

\smallskip
\noindent{\bf Use of AI tools.} We developed this proof in conversation
with ChatGPT Astra 6.3 and Claude Fable 5.2. In particular, ChatGPT suggested
that we study the first contact with a Delaunay solution in the phase plane,
as described in Section~\ref{sec:phase}, and the recentering of the test
function at the extrema of the Delaunay solution achieving first contact,
leading to the lattice constructed in Section~\ref{sec:lattice}.

\smallskip
\noindent{\bf Conflict of interest.} The authors declare that they have no conflict of interest.

\smallskip
\noindent{\bf Data availability.} No datasets were generated or analysed in this work.

\end{document}